\documentclass[11pt]{amsart}
\usepackage[foot]{amsaddr}
\usepackage[a4paper,margin=2.65cm]{geometry}
\usepackage[english]{babel}
\usepackage[T1]{fontenc}
\usepackage[utf8]{inputenc}
\usepackage{textcomp}
\usepackage{amsmath,amssymb,amsthm,mathtools}
\usepackage{nicematrix}
\usepackage{newtxtext,newtxmath}
\providecommand{\coloneq}{\coloneqq}
\usepackage[bb=boondox,cal=boondoxo,scr=boondoxo]{mathalfa}
\usepackage{microtype,booktabs}
\usepackage{needspace}
\usepackage{etoolbox}
\makeatletter
\patchcmd{\deferred@thm@head}{\addpenalty\@beginparpenalty}{\addpenalty\@M}{}{\PackageError{mixedtype}{Result heading hook failed}{}}
\makeatother
\usepackage[hidelinks]{hyperref}
\usepackage{orcidlink}
\allowdisplaybreaks
\hypersetup{pdftitle={Multiple skew orthogonality of mixed type and the multicomponent Pfaff--Toda hierarchy},pdfauthor={Manuel Mañas}}
\newcommand{\dd}{\,\mathrm{d}}
\newcommand{\ee}{\mathrm{e}}
\newcommand{\RR}{\mathbb R}
\newcommand{\CC}{\mathbb C}
\newcommand{\NN}{\mathbb N_0}
\newcommand{\trans}{\mathsf T}
\newcommand{\eps}{\varepsilon}
\DeclareMathOperator{\Pf}{Pf}
\DeclareMathOperator{\Vdm}{Vdm}
\DeclareMathOperator{\diag}{diag}
\DeclareMathOperator{\rank}{rank}
\DeclareMathOperator{\tr}{tr}
\DeclareMathOperator{\spanop}{span}
\DeclareMathOperator{\res}{res}
\newtheorem{theorem}{Theorem}[section]
\newtheorem{proposition}[theorem]{Proposition}
\newtheorem{corollary}[theorem]{Corollary}
\newtheorem{lemma}[theorem]{Lemma}
\theoremstyle{definition}

\newtheorem*{definition*}{Definition}
\newtheoremstyle{remarkstyle}
{6pt}{12pt}{\normalfont}{}{\itshape}{.}{0.5em}{}
\theoremstyle{remarkstyle}
\newtheorem{remark}[theorem]{Remark}
\numberwithin{equation}{section}
\title[Multiple skew orthogonality of mixed type]
{Multiple Skew Orthogonality of Mixed Type\\
and the Multicomponent Pfaff--Toda Hierarchy}
\author{Manuel Ma\~nas\,\orcidlink{0000-0003-3764-5737}}
\address{Department of Theoretical Physics, Faculty of Physical Sciences,
Complutense University of Madrid, 28040 Madrid, Spain}
\email{manuel.manas@ucm.es}
\date{}
\begin{document}
\begin{abstract}
Multiple skew orthogonality of mixed type is constructed from a rectangular
matrix of measures and two internal alternating forms. With zero right
internal form, a natural sign kernel gives common-support normality
through positive left evaluation determinants and right derivative
determinants. Explicit families have independent component counts and
normality at every admissible component multi-index.
For real or complex matrix measures with all absolute moments and zero left
polynomial radical, a one-parameter family of integral forms gives
simultaneous normality exactly at admissible pairs of full cross column
rank, outside a countable exceptional set.

The spectral Favard theorem for positive bidiagonal factorizations (PBF)
yields triangular skew recurrences with arbitrary finite bands and
independent component counts. The weighted internal forms give strict
Pfaffian bounds and controlled finite-section approximations.
A shifted Cauchy kernel gives simultaneous normality exactly at admissible
multi-index pairs of full cross column rank, outside a countable set of
shifts, also on nonnegative unbounded supports with all absolute moments.
Its Sylvester relation produces a finite-band spectral operator acting
with opposite signs on the two modules and a bounded inverse criterion
for the triangular coupling.

Residual Pfaffians give positive two-species Wronskian partition functions,
correlations and a scalar inverse recurrence criterion. The integrable
deformations realize the known multicomponent Pfaff--Toda hierarchy on
these data. Explicit equations transport a triangular skew field over
the mixed-type Toda recurrence, while opposite times give a multiplication
correction of rank at most the total number of components.
\end{abstract}

\maketitle
\begingroup
\small
\tableofcontents
\endgroup

\section{Introduction}

Multiple orthogonality of mixed type pairs two polynomial modules through
a rectangular matrix of measures. Their separate component degree bounds
determine the biorthogonal forms. Gauss--Borel factorization gives their
recurrences, spectral kernels and multicomponent Toda evolution
\cite{AFM,BFM}; scalar product weights occur in non-intersecting Brownian
paths with prescribed starting and ending points \cite{Daems}.
An alternating extension equips each module with an internal form, giving
$\Omega=\bigl[\begin{smallmatrix}A&M\\-M^{\trans}&B\end{smallmatrix}\bigr]$.
The cross block $M$ comes from the matrix measure, while $A$ and $B$
record the internal forms. Skew--Borel factorization constructs paired
polynomial vectors. With $B=0$, balanced Pfaffians remain determinants;
an even excess of left conditions brings the restriction of $A$ to
the kernel of the cross pairing into the normality problem.

The principal contributions concern natural common-support normality,
simultaneous existence for general matrix measures, and spectral
realizations with quantitative control.

\emph{A natural sign form for all component multi-indices.}
Theorem~\ref{thm:signcone} expresses the alternating right evaluation sum
as a positive interlacing integral. Corollary~\ref{cor:JacobiSign} applies
it to a Jacobi family of mixed type with arbitrary independent component
counts. Its left weights have the Chebyshev property at every component
multi-index: a totally nonnegative coefficient matrix and generalized
Vandermonde determinants give a positive evaluation determinant.
The sign form built from
$\dd\lambda_f\coloneq f^{\trans}\dd\Sigma\,e_1^R$ is fixed for all
indices, and every admissible pair is normal, including pairs omitting
the reference right component. The parameters also belong to the positive
cyclic factorization region of the Jacobi recurrence.

\emph{Simultaneous existence for general matrix measures.}
Theorem~\ref{pbf:thm:genericmulti} applies to matrix-measure pairings with
all absolute moments and a separating family of right polynomials,
including complex measures on contours. It constructs an integral alternating form whose normal pairs are
exactly the admissible pairs with full cross column rank. One choice of weights
$w_j=\bar w_jt^j$ works simultaneously outside a countable subset of
$(0,1)$. A zero left polynomial radical makes the right labelled
monomials a separating family. On compact supports, their geometric
weights give an explicit rational kernel using every column of
$\Sigma$. The $2\times3$ example exhibits exceptional fixed weights,
and hence the role of the generic parameter in this existence result.
Proposition~\ref{prop:Besselskew} applies the rational kernel to the Bessel
matrix of contour measures, whose generic rank is $\min\{p,q\}$.
Rational reconstruction proves full cross rank for every near-diagonal
left multi-index and arbitrary right multi-index. One internal form
therefore gives simultaneous normality for all such admissible pairs.

\emph{Spectral Favard and integral internal forms.}
A positive bidiagonal factorization (PBF) is a product of lower and
upper unit bidiagonal matrices with positive off-diagonal entries and
a positive diagonal matrix. The spectral construction of
Branquinho, Foulqui\'e-Moreno and Ma\~nas
\cite[Theorems~7.11 and~9.1, Proposition~9.4]{BFM} supplies the
mixed-type measure and its biorthonormal families.
Corollary~\ref{favard:thm:spectral} gives its skew consequence:
a triangular extension of the recurrence has a spectral realization
with the same rectangular measure, and a finite-band internal coupling
gives a finite-band skew recurrence. The form also has a single-integral
representation through a linear map between the two polynomial modules.
Theorem~\ref{pbf:thm:normality} uses its first right contraction to
construct an internal integral form and proves
$\Pf(A_w)_I\ge\prod_{i\in I}w_i\delta_i>0$ for every even finite
index set $I$, with explicit $\delta_i$ from the bidiagonal factors.
Interval Pfaffians give normality along the fixed step-lines;
Corollary~\ref{pbf:cor:spectraltruncation} supplies monotone finite-section
approximations and a tail bound. Moment-adapted weights cover unbounded
recurrences. A complete $2\times3$ spectral realization exhibits
components that remain coupled under constant basis changes.

Theorem~\ref{chang:thm:cauchy} uses the shifted Cauchy kernel
$(y-x)/(2\rho+x+y)$ with these spectral data. Outside a countable set
of $\rho>0$, all even principal Gram Pfaffians are nonzero, and an
admissible multi-index pair is normal if and only if its cross matrix
has full column rank. The finite asymptotic expansion uses the first
independent moment columns, as in Theorem~\ref{pbf:thm:genericmulti},
and requires only absolute moments on a nonnegative support.
Corollary~\ref{chang:cor:allcolumns} incorporates every right component.
Proposition~\ref{chang:prop:signed} gives a finite-band recurrence for
multiplication with opposite signs on the two modules and recovers its
bounded triangular coupling. The Cauchy kernel and its rank-two relation
occur in the Bures construction of Li and Yu \cite{LY}; the scalar
inverse spectral theory is developed in \cite{HLS,Chang2022}.
The results here combine these structures with the rectangular measures
and arbitrary recurrence bands supplied by BFM.
For the Jacobi data in the positive region of the prescribed cyclic
factorization, Corollary~\ref{cor:JacobiCauchy} proves normality at every
admissible component multi-index outside one countable set of shifts.
Here the Jacobi moment matrix is strictly totally positive, which
supplies full cross rank beyond the step-lines. This moment property
and the recurrence factorization have separate roles in the conclusion.

The Wronskian and integrable constructions give applications of this
framework. For a scalar pairing, Theorem~\ref{thm:WronskianNormal}
gives a positive two-species partition function with residual-Pfaffian
normalization and correlations. Its Gaussian normalization follows from
Forrester's integral at unit coupling \cite[\S\S3.1--3.3]{Forrester1995}
and from K\'arolyi, Nagy, Petrov and Volkov's constant-term identity
\cite[Theorem~6.2]{KNPP}; the position law belongs to the Bose--Fermi
Calogero state of Piguet, Wang and Gruber \cite{PiguetWangGruber}.
Theorem~\ref{thm:WronskianFavard} gives a scalar recurrence converse.
For the known multicomponent Pfaff--Toda hierarchy,
Proposition~\ref{thm:mixedconstraint} expresses the matrix-measure
constraint in dressed coordinates. Theorem~\ref{thm:shearflows}
determines the linear transport of the triangular skew field by its
Toda recurrence, preserving its upper and lower bandwidths.
Corollary~\ref{cor:oppositeconstraint} identifies the degree-zero
endpoint correction under opposite times and its rank bound $p+q$.

The scalar Pfaff lattice and its skew-orthogonal polynomials originate
with Adler, Horozov and van Moerbeke \cite{AHvM}; its Toda relation was
developed by Adler and van Moerbeke \cite{AvM}. Li, Shen, Xiang and Yu
\cite{Li} treat multiple skew-orthogonal polynomials and the
two-component hierarchy. Yao and Li \cite[Theorem~4.3 and Section~4.2]{Yao} give the full
two-family block Pfaffian, including both internal blocks.
Their cross block in Eq.~(4.16) is a double integral with the sign
kernel. Here the cross block is the local matrix-measure pairing,
which intertwines multiplication on the two polynomial modules;
the measure density may have arbitrary pointwise rank.
The singly bordered constructions of Chang, He, Hu and Li
\cite{CHHL} and Li and Yu \cite{LYPSOP}, and the multiple partial-skew
forms of Yao and Li \cite[Proposition~4.5]{Yao}, are interpreted below
through linear functionals and their extension to two paired modules.

Pfaffian integration and path formulas are provided by Stembridge,
Kieburg, and Yao and Li \cite{Stembridge,Kieburg,Yao}.
Kieburg \cite[Appendix A.1 and Section 3.1]{Kieburg} includes alternating
double-integral blocks, simple-integral cross blocks and interval
Pfaffians in an orthogonal basis. Proposition~\ref{prop:interval}
uses the two biorthonormal bases of the mixed-type pairing.
The positive sign bound adds common-support normality for the indicated
function systems. For the spectral forms, the bidiagonal factors and
Cauchy--Binet supply the minors in the Pfaffian expansion
\cite{IW,Ishikawa1995}. Their spectral measure is the Favard measure
of \cite{BFM,BFMunbounded}; the added integral form supplies its
unbalanced skew extension. 
Deformations of the measures and internal forms realize the known
multicomponent Pfaff--Toda hierarchy on these skew systems of mixed type.
Takasaki \cite{Takasaki} developed the one-component linear problem
and Fay identities;
Savchenko and Zabrodin \cite{SZPT,SZDKP,SZDouble} give the multicomponent
bilinear formulation, the fixed-vacuum DKP reduction and the doubling
relation. The $p+q$ polynomial labels supply each of the two charge
vectors. The Miwa and Cauchy formulas identify the Baker components;
Theorem~\ref{thm:shearflows} evolves the triangular skew coupling with
its Toda recurrence. The canonical Laurent extension, using generalized
Wick factorization \cite{BB1969,MOCS2013}, yields the endpoint correction
of Corollary~\ref{cor:oppositeconstraint}. The matrix dressing of
Carpentier and Dell'Atti \cite{CD} contains the commuting flows together
with further matrix directions.

Section~\ref{sec:moments} develops moments, residual reduction,
common-support normality and projection kernels.
Section~\ref{sec:PBF} treats Wronskian and spectral internal forms,
their normality and their recurrence equations.
Section~\ref{sec:hierarchy} describes the integrable deformations,
Baker functions and the extension to opposite times.
The final section records the conclusions and remaining questions.

\section{Mixed-type skew orthogonality}\label{sec:moments}

The construction starts from two labelled polynomial modules and their
matrix-measure pairing. Skew factorization gives a normalized pair at
each step of a flag. The resulting Pfaffians provide both the
determinantal reductions and the normality criteria developed below.

\subsection{Moments, factorization and mixed-type reductions}\label{subsec:factorization}
Let $p,q\ge1$ be the dimensions of the two polynomial modules; the boundary case $q=0$ describes the one-module specializations. Over $\RR$, set $\mathcal V_L\coloneq\bigoplus_{a=1}^p\RR[x]e_a^L$, $\mathcal V_R\coloneq\bigoplus_{b=1}^q\RR[x]e_b^R$ and $\mathcal V\coloneq\mathcal V_L\oplus\mathcal V_R$. Let $\Sigma=[\Sigma_{a,b}]_{a\in\{1,\ldots,p\},\,b\in\{1,\ldots,q\}}$ be a rectangular matrix of real measures with the required moments. Define
\begin{equation}\label{eq:C}
C(f,g)\coloneq C_\Sigma(f,g)
\coloneq\sum_{a=1}^p\sum_{b=1}^q\int f_a(x)g_b(x)\dd\Sigma_{a,b}(x)
=\int f(x)^{\trans}\dd\Sigma(x)g(x).
\end{equation}
The entries have the moments used below. For contour data, the modules
are taken over $\CC$ and $\Sigma$ is a matrix of complex measures on the
contour; the pairing remains bilinear. The component labels are retained
throughout. Positivity assertions use their stated real-data hypotheses.

Choose a positive measure $\nu$ dominating the total variation of the entries and write $\dd\Sigma=\varrho_\Sigma\dd\nu$. The density $\varrho_\Sigma(x)$ is a general rectangular matrix whose pointwise rank may vary with $x$.

Let $\mathcal A$ and $\mathcal B$ be independent alternating forms on the left and right modules. A possible left realization is
$\mathcal A(f,\widehat f)=\sum_{a,c=1}^p\iint f_a(x)\eps^L_{a,c}(x,y)\widehat f_c(y)\dd\nu_L(x)\dd\nu_L(y), \qquad \eps^L_{a,c}(x,y)=-\eps^L_{c,a}(y,x)$,
with an analogous right realization; the internal measures and kernels may differ. The total alternating form is
\begin{equation}\label{eq:omega}
\omega((f,g),(\widehat f,\widehat g))\coloneq
\mathcal A(f,\widehat f)+C(f,\widehat g)-C(\widehat f,g)+\mathcal B(g,\widehat g).
\end{equation}
For $l\in\mathcal V_L$ and $r\in\mathcal V_R$, orthogonality of $(f,g)$ to $(l,0)$ and $(0,r)$ is equivalent to $\mathcal A(f,l)-C(l,g)=0$ and $C(f,r)+\mathcal B(g,r)=0$. These are the coupled mixed-type skew conditions for the general matrix measure.

A rank-one weight matrix is obtained from scalar weights $w_1,\ldots,w_p$ and $v_1,\ldots,v_q$ by setting
\begin{equation}\label{eq:scalarweights}
\dd\Sigma_{a,b}(x)=w_a(x)v_b(x)\dd\mu(x),\qquad
F(x)\coloneq\sum_a f_a(x)w_a(x),\quad G(x)\coloneq\sum_b g_b(x)v_b(x).
\end{equation}
Then $C(f,g)=\int F G\dd\mu$, and the density $[w_a v_b]$ has rank at most one at each point. This specialization supplies the ordered-integral examples of Section~\ref{subsec:normality}. The scalar internal kernel $F(x)\eps_L(x,y)\widehat F(y)$ is obtained by choosing $\eps^L_{a,c}(x,y)=w_a(x)\eps_L(x,y)w_c(y)$.

For multi-indices $\boldsymbol n\in\NN^p$, $\boldsymbol m\in\NN^q$, let $L_{\boldsymbol n}\coloneq\spanop\{x^ke_a^L:0\le k<n_a\}$ and $R_{\boldsymbol m}\coloneq\spanop\{x^ke_b^R:0\le k<m_b\}$. Put $m\coloneq|\boldsymbol n|$, $s\coloneq|\boldsymbol m|$. Order the left labels first, then the right labels, and within each family by component and increasing degree. The Gram matrix is
\begin{equation}\label{eq:K}
K_{\boldsymbol n,\boldsymbol m}\coloneq
\begin{bmatrix}A_{\boldsymbol n}&M_{\boldsymbol n,\boldsymbol m}\\
-M_{\boldsymbol n,\boldsymbol m}^{\trans}&B_{\boldsymbol m}\end{bmatrix},
\qquad M_{(a,k),(b,l)}\coloneq\int x^{k+l}\dd\Sigma_{a,b}(x).
\end{equation}
When $m+s$ is even, define $\tau_{\boldsymbol n,\boldsymbol m}\coloneq\Pf K_{\boldsymbol n,\boldsymbol m}$.\footnote{The Pfaffian is
$\Pf K\coloneq(2^N N!)^{-1}\sum_{\sigma\in S_{2N}}
\operatorname{sgn}(\sigma)\prod_{j=1}^{N}k_{\sigma(2j-1),\sigma(2j)}$,
where $K=[k_{i,j}]$ is a $2N\times2N$ skew-symmetric matrix and
$S_{2N}$ is the permutation group of $\{1,\ldots,2N\}$.
The empty-matrix convention is $\Pf(\varnothing)=1$, and
$(\Pf K)^2=\det K$.} 

\begin{definition*}[Normal pair]
A pair $(\boldsymbol n,\boldsymbol m)$ with $m+s$ even is
\emph{normal} if $\tau_{\boldsymbol n,\boldsymbol m}\ne0$.
Equivalently, the restriction of $\omega$ to
$L_{\boldsymbol n}\oplus R_{\boldsymbol m}$ is nondegenerate.
\end{definition*}

The skew pairs are constructed two monomials at a time in a prescribed order.
Choose a list $\chi_0,\chi_1,\ldots$ containing every monomial
$x^k e_a^L$ and $x^k e_b^R$ exactly once. Within each fixed component,
the powers occur in increasing degree: $e_a^L,xe_a^L,x^2e_a^L,\ldots$,
and similarly on the right. Monomials from different components may be
interlaced. For example, when $p=q=1$, one possible order is
$e_1^L,e_1^R,xe_1^L,xe_1^R,x^2e_1^L,x^2e_1^R,\ldots$.
Set $V_0\coloneq\{0\}$ and
$V_j\coloneq\spanop\{\chi_0,\ldots,\chi_{j-1}\}$ for $j\ge1$.
These spaces form the \emph{flag} $V_0\subset V_1\subset\cdots$.
The step from $V_{2N}$ to $V_{2N+2}$ adds the two monomials
$\chi_{2N}$ and $\chi_{2N+1}$ from which the next skew pair is constructed. Let $\Omega$ denote the Gram matrix in flag order, and set $\tau_N=\Pf\Omega_{[2N]}$ and $\tau_0=1$. The grouped and flag orders may differ. Their Pfaffians are related by $\Pf(PKP^{\trans})=\det(P)\Pf K$ for the relevant permutation matrix $P$.

\begingroup
\flushbottom
\skip\footins=7pt
\Needspace*{5\baselineskip}
\endgroup
Nondegeneracy along the flag determines a unique pair at each step and expresses its skew norm as a ratio of principal Pfaffians.

\nopagebreak[4]
\begin{lemma}\label{thm:factor}
Suppose $\tau_N\ne0$ for every $N$. There is a unique lower block triangular matrix $S$, with diagonal blocks $I_2$, such that
\begin{equation}\label{eq:factor}
S\Omega S^{\trans}=H=\diag(\mathfrak h_0J,\mathfrak h_1J,\ldots),\qquad
J=\begin{bmatrix}0&1\\-1&0\end{bmatrix},\qquad \mathfrak h_n=\frac{\tau_{n+1}}{\tau_n}.
\end{equation}
The forms $\varphi=S\chi$ satisfy $\varphi_{2n}-\chi_{2n}\in V_{2n}$, $\varphi_{2n+1}-\chi_{2n+1}\in V_{2n}$ and $\omega(\varphi_{2n},\varphi_{2m+1})=\mathfrak h_n\delta_{n,m}$, and all even--even and odd--odd pairings vanish.
\end{lemma}
\begin{proof}
For each $u\in\{\chi_{2n},\chi_{2n+1}\}$, orthogonality of
$u+c[\chi_0,\ldots,\chi_{2n-1}]^{\trans}$ to $V_{2n}$ requires
$c\Omega_{[2n]}=-[\omega(u,\chi_j)]_{j\in\{0,\ldots,2n-1\}}$.
Since $\tau_n\ne0$, this system has a unique solution.
Both corrections lie in $V_{2n}$, giving diagonal block $I_2$
and orthogonality to all earlier pairs. Alternation leaves the block
$\mathfrak h_nJ$, where
$\mathfrak h_n=\omega(\varphi_{2n},\varphi_{2n+1})$.
Each finite change of basis has determinant one, so Pfaffian
congruence gives $\tau_N=\prod_{n=0}^{N-1}\mathfrak h_n$.
Consecutive ratios yield~\eqref{eq:factor} and make every new pair
nondegenerate. Induction from the empty space proves existence;
the unique correction rows prove uniqueness.
\end{proof}

For an ordered list $I=(i_0,\ldots,i_{2n})$, define
$U_I\coloneq\sum_{j=0}^{2n}(-1)^j\Pf\Omega_{I\setminus i_j}\,\chi_{i_j}$.
Expansion of a Pfaffian with repeated rows and columns shows that its
coefficient vector lies in $\ker\Omega_I$. Thus $U_I$ is orthogonal to
every label in $I$. Division by the Pfaffian on the first $2n$ labels
makes the last coefficient one. The list $(0,\ldots,2n)$ gives $\varphi_{2n}$;
replacing its last entry by $2n+1$ gives $\varphi_{2n+1}$.

Fix degree-ordered left and right monomial lists $(l_n)$ and $(r_n)$,
and take the alternating flag $l_0,r_0,l_1,r_1,\ldots$.
Write $M_{(n)}\coloneq[C(l_i,r_j)]_{i,j\in\{0,\ldots,n-1\}}$ and
assume $\Delta_n\coloneq\det M_{(n)}\ne0$ for every $n$.
The monic forms $P_n\in l_n+\spanop\{l_0,\ldots,l_{n-1}\}$ and
$\widetilde P_n\in r_n+\spanop\{r_0,\ldots,r_{n-1}\}$ are determined
by $C(P_n,r_k)=C(l_k,\widetilde P_n)=0$ for
$k\in\{0,\ldots,n-1\}$.
\Needspace{5\baselineskip}
Vanishing of either internal block makes these balanced Pfaffians determinantal and gives the skew forms explicitly.

\nopagebreak[4]
\begin{proposition}\label{prop:reductions}
If $A=B=0$, then $\varphi_{2n}=(P_n,0)$ and $\varphi_{2n+1}=(0,\widetilde P_n)$. If $B=0$, then $\varphi_{2n}=(P_n,\textstyle\sum_{j<n}b_jr_j)$, $b=M_{(n)}^{-1}[\mathcal A(P_n,l_k)]_{k<n}$ and $\varphi_{2n+1}=(0,\widetilde P_n)$. If $A=0$, then $\varphi_{2n}=(P_n,0)$, $\varphi_{2n+1}=(\textstyle\sum_{j<n}c_jl_j,\widetilde P_n)$ and $c=-M_{(n)}^{-\trans}[\mathcal B(\widetilde P_n,r_k)]_{k<n}$. In all three cases $\tau_n=\Delta_n$ and $\mathfrak h_n=\Delta_{n+1}/\Delta_n$.
\end{proposition}
\begin{proof}
Suppose first that $B=0$. Write the even form as $\varphi_{2n}=(f,g)$,
where $f$ is monic in $l_n$ and $g=\sum_{j<n}b_jr_j$.
Orthogonality to $r_k$, $k\in\{0,\ldots,n-1\}$, gives
$C(f,r_k)=0$. Invertibility of $M_{(n)}$ identifies $f=P_n$.
The remaining equations, obtained by pairing with $l_k$, are $0=\mathcal A(P_n,l_k)-C(l_k,g) =\mathcal A(P_n,l_k)-(M_{(n)}b)_k$. Their unique solution is the stated vector $b$.
For the odd form, write its left part as
$\sum_{j<n}c_jl_j$ and its right part as a monic combination
with leading term $r_n$. Its pairings with the first $n$ right
vectors give $M_{(n)}^{\trans}c=0$, hence $c=0$.
The pairings with the left vectors then identify the right
part as $\widetilde P_n$.

If $A=0$, the left equations for the even form first give
$M_{(n)}b=0$, so its right correction vanishes. The right equations
identify its left part as $P_n$. For the odd form, the left
equations identify the right part as $\widetilde P_n$; the
remaining equations are
$M_{(n)}^{\trans}c+
 [\mathcal B(\widetilde P_n,r_k)]_{k<n}=0$.
This gives the displayed negative sign. Taking both internal
forms zero gives the two pure mixed-type forms.

In a balanced Pfaffian with $B=0$, all $n$ right labels must
pair with distinct left labels. They use all the left labels,
so the internal block $A$ contributes no entry. The cross
matchings sum to $(-1)^{n(n-1)/2}\det M_{(n)}$ in grouped
order. The permutation to alternating order has the same sign,
giving $\tau_n=\Delta_n$. With $A=0$, the same argument starts
from the left labels. The pair-norm formula of
Lemma~\ref{thm:factor} completes the proof.
\end{proof}
With both internal blocks present,
\begin{equation}\label{eq:four}
\Pf\Omega_{(l_0,r_0,l_1,r_1)}=\det M_{(2)}-A_{0,1}B_{0,1}.
\end{equation}
If $A$ is invertible, a triangular congruence of determinant one also gives
\[
\Pf\begin{bmatrix}A&M\\-M^{\trans}&B\end{bmatrix}
=\Pf(A)\Pf(B+M^{\trans}A^{-1}M).
\]
This formula requires an even size for $A$. The residual reduction below also covers odd left sizes.

For an excess of left conditions, the remaining alternating pairing acts on the kernel of the mixed-type conditions.

\begin{definition*}[Residual forms]
For finite polynomial subspaces $L\subset\mathcal V_L$ and
$R\subset\mathcal V_R$, a left form $F\in L$ is \emph{residual}
relative to $R$ if $C_\Sigma(F,g)=0$ for every $g\in R$.
The restriction of $\mathcal A$ to this kernel is the
\emph{residual alternating form}.
\end{definition*}

Let $B=0$, $m=s+2d$, and assume the first $s$ rows of the cross block form an invertible matrix $M_0$. Define
\begin{equation}\label{eq:residual}
F_i\coloneq l_{s+i}-\sum_{k<s}c_{i,k}l_k,\qquad
[c_{i,0},\ldots,c_{i,s-1}]=[M_{s+i,0},\ldots,M_{s+i,s-1}]M_0^{-1},
\end{equation}
for $0\le i<2d$. Then $C(F_i,r_j)=0$ for $j<s$.
\Needspace{5\baselineskip}
Eliminating the mixed-type conditions leaves the alternating form on their kernel.

\nopagebreak[4]
\begin{proposition}\label{thm:residual}
In grouped order,
\begin{equation}\label{eq:residualpf}
\Pf\begin{bmatrix}A&M\\-M^{\trans}&0\end{bmatrix}
=(-1)^{s(s-1)/2}\det M_0\,\Pf[\mathcal A(F_i,F_j)]_{i,j\in\{0,\ldots,2d-1\}}.
\end{equation}
\end{proposition}
\begin{proof}
Replace the last $2d$ left vectors by the residual forms $F_i$ in
\eqref{eq:residual}. This is a unit lower triangular change among
the left vectors, so it preserves the Pfaffian. The equations
defining its coefficients give $C(F_i,r_j)=0$ for every
$j\in\{0,\ldots,s-1\}$. In the resulting order
$(l_0,\ldots,l_{s-1},F_0,\ldots,F_{2d-1},r_0,\ldots,r_{s-1})$,
the Gram matrix is
\[
\begin{bNiceMatrix}[cell-space-limits=3pt]
A_{00}&A_{0F}&M_0\\
-A_{0F}^{\trans}&A_F&0\\
-M_0^{\trans}&0&0
\end{bNiceMatrix},
\qquad
A_F=[\mathcal A(F_i,F_j)]_{i,j\in\{0,\ldots,2d-1\}}.
\]
Each right label in a nonzero Pfaffian matching must pair with one
of the first $s$ left labels: its pairing with a residual label or
another right label is zero. There are exactly $s$ such left
labels, so all of them are used by these cross pairings. It follows
that neither $A_{00}$ nor $A_{0F}$ contributes. The residual labels
pair only among themselves and contribute $\operatorname{Pf}A_F$.

Move the residual list after the right list. The permutation has
$2ds$ inversions, hence positive sign. In this order the cross
matchings have the usual bipartite Pfaffian
$(-1)^{s(s-1)/2}\det M_0$. Multiplication by the residual Pfaffian
gives \eqref{eq:residualpf}. The same argument includes an empty
right list or an empty residual list under the stated conventions.
\end{proof}
\Needspace{5\baselineskip}
This reduction has an intrinsic formulation in terms of the rank of the mixed-type block and the restricted alternating form.

\nopagebreak[4]
\begin{lemma}\label{prop:kernel}
For $M\in\RR^{m\times s}$ and $A=-A^{\trans}$, the matrix $[A\ M;-M^{\trans}\ 0]$ is invertible precisely when $\rank M=s$ and $z^{\trans}Az'$ is nondegenerate on $\ker M^{\trans}$.
\end{lemma}
\begin{proof}
If $My=0$, the vector $[0,y]^{\trans}$ belongs to the kernel of
the full alternating matrix. Its invertibility therefore requires
full column rank of $M$. Assume that rank condition from now on.
A kernel vector $[z,y]^{\trans}$ must satisfy $M^{\trans}z=0$ and $Az+My=0$. For every $z'\in\ker M^{\trans}$, the second equation gives
$(z')^{\trans}Az=0$. Thus $z$ belongs to the radical of the
restricted alternating form. If that form is nondegenerate, then
$z=0$, and the full column rank gives $y=0$. This proves
invertibility under the two stated conditions.

Conversely, suppose the restricted form is degenerate and choose
a nonzero vector $z$ in its radical. Then
$Az\in(\ker M^{\trans})^\perp=\operatorname{im}M$.
There is consequently a vector $y$ with $My=-Az$.
The vector $[z,y]^{\trans}$ is nonzero and satisfies both kernel
equations, proving singularity. Together with the first rank
argument, this proves the equivalence.
\end{proof}
The rank criterion gives the dimension condition used throughout the normality results.

\begin{definition*}[Admissible pair]
For $\mathcal B=0$, the pair $(\boldsymbol n,\boldsymbol m)$
is \emph{admissible} if $m\ge s$ and $m-s$ is even.
A flag is admissible if every even prefix has an admissible pair
of component multi-indices.
\end{definition*}
For $s=1$ and $m=2d+1$, set $\beta_i=M_{i,0}$. The grouped matrix
$[A\ \beta;-\beta^{\trans}\ 0]$ has Pfaffian
$\operatorname{Pf}(\mathfrak d,0,\ldots,2d)$ with
$\operatorname{Pf}(\mathfrak d,i)=\beta_i$ and
$\operatorname{Pf}(i,j)=A_{i,j}$. Indeed, moving the final border to the
front contributes $(-1)^{2d+1}$ and changing that border's sign contributes
another minus sign. This is the odd normalization of the partial-skew
polynomials of \cite{CHHL,LYPSOP}. Several mixed-type columns provide the
corresponding system of simultaneous border conditions. Empty determinants
and Pfaffians are one, so \eqref{eq:residualpf} includes $s=0$ and $d=0$.
A different nonzero cross minor can be used after recording its permutation sign.

Functional borders also describe partial-skew orthogonality on the
two polynomial modules. Let $V=L\oplus R$ be finite-dimensional and
let $\ell=\ell_L\oplus\ell_R$ be a nonzero linear functional on $V$.

\begin{definition*}[Partial-skew form of mixed type]
A vector $P\in V$ is a \emph{partial-skew form of mixed type}
relative to $\ell$ if $\omega(P,h)=\kappa\ell(h)$ for every $h\in V$,
with a nonzero scalar $\kappa$. A prescribed nonzero coefficient of
$P$ fixes its normalization.
\end{definition*}

For an ordered basis $\chi_0,\ldots,\chi_{2N-1}$ of $V$, put
$K\coloneq[\omega(\chi_i,\chi_j)]_{i,j\in\{0,\ldots,2N-1\}}$
and $b\coloneq[\ell(\chi_i)]_{i\in\{0,\ldots,2N-1\}}$.
Append an auxiliary label $\mathfrak d$ with
$\omega(\chi_i,\mathfrak d)=b_i$, giving
$\widehat K\coloneq[\begin{smallmatrix}K&b\\-b^{\trans}&0\end{smallmatrix}]$.
If $\tau\coloneq\Pf K\ne0$, the coefficients
$c_i\coloneq(-1)^i\Pf(\widehat K_{\widehat i})$ define the nonzero
form $\widetilde P\coloneq\sum_{i=0}^{2N-1}c_i\chi_i$.
Here $\widehat K_{\widehat i}$ denotes deletion of row and column $i$,
with the remaining order retained. Pfaffian cofactor expansion gives
$Kc+\tau b=0$, hence
$\omega(\widetilde P,h)=\tau\ell(h)$ and
$\ell(\widetilde P)=0$. If $c_j\ne0$, dividing by $c_j$ gives the
normalization with coefficient one at $\chi_j$. Thus a specified
monic normalization requires the corresponding bordered minor to be
nonzero.

Writing $\widetilde P=(F,G)$ makes the conditions explicit:
$\mathcal A(F,f)-C_\Sigma(f,G)=\tau\ell_L(f)$ for $f\in L$, and
$C_\Sigma(F,g)+\mathcal B(G,g)=\tau\ell_R(g)$ for $g\in R$.
For fixed polynomial vectors $f_*,g_*$, one may take
$\ell_L(f)=C_\Sigma(f,g_*)$ and $\ell_R(g)=C_\Sigma(f_*,g)$.
Thus the functional borders themselves can come from the matrix measure.
Yao and Li's forms are recovered, up to the normalization fixed by the
border order, by taking $V=L\oplus\{0\}$ with both weighted families
in $L$. For their weights $w_1,w_2$, take the ambient measure
$\dd\Sigma=\diag(w_1,w_2)\dd x$ and choose $\ell(f)=C_\Sigma(f,e_a^R)
=\int f_aw_a\dd x$. The left internal form is their common sign-kernel
form, including their double-integral cross block. The weighted left
projection gives their partial-skew form. Allowing both summands of
$V$ and the displayed functionals gives its extension to independently
prescribed left and right modules.

\subsection{Ordered integrals and normality}\label{subsec:normality}
This subsection uses scalar evaluation functions, as in the specialization \eqref{eq:scalarweights}. Let $J<I$ be disjoint real intervals: every point of $J$ is less than every point of $I$. Let $\mu,\nu$ be positive measures supported on $J,I$. For $m=s+2d$, take real functions $l_0,\ldots,l_{m-1}$ and $r_0,\ldots,r_{s-1}$ and define
\begin{align}
M_{i,j}&=\int_J l_i(z)r_j(z)\dd\mu(z),\label{eq:intM}\\
A_{i,j}&=\int_{x<y,\ x,y\in I}[l_i(x)l_j(y)-l_j(x)l_i(y)]\dd\nu(x)\dd\nu(y).
\end{align}
All integrals in this subsection are assumed absolutely convergent. Set
\begin{align*}
\mathcal V_l(z,x)&\coloneq
\det[l_i(z_1)\ \cdots\ l_i(z_s)\ l_i(x_1)\ \cdots\ l_i(x_{2d})]_{i\in\{0,\ldots,m-1\}},\\
\mathcal V_r(z)&\coloneq
\det[r_j(z_k)]_{j\in\{0,\ldots,s-1\},\ k\in\{1,\ldots,s\}}.
\end{align*}
\Needspace{5\baselineskip}
The ordered integration region fixes the sign of the bordered Pfaffian and turns positivity of evaluation determinants into normality.

\nopagebreak[4]
\begin{proposition}\label{thm:integral}
The exact identity
\begin{equation}\label{eq:integral}
\begin{split}
(-1)^{s(s-1)/2}\Pf\begin{bmatrix}A&M\\-M^{\trans}&0\end{bmatrix}
={}&\int_{z_1<\cdots<z_s\in J}\int_{x_1<\cdots<x_{2d}\in I}
\mathcal V_l(z,x)\mathcal V_r(z)
\prod_a\dd\mu(z_a)\prod_b\dd\nu(x_b)
\end{split}
\end{equation}
holds, with empty lists interpreted as one. If both determinants are positive on the ordered regions and these regions have positive product measure, the left-hand side is positive.
\end{proposition}
\begin{proof}
Put $L(x)\coloneq[l_0(x),\ldots,l_{m-1}(x)]^{\trans}$. The notation $[L(z_1)\ \cdots\ L(z_s)]$ denotes the $m\times s$ matrix with these evaluation vectors as columns. The exterior expansion of the two-form with matrix $A$ gives the bordered de Bruijn identity
\begin{equation}\label{eq:bordered}
\begin{split}
\Pf\begin{bmatrix}A&[L(z_1)\ \cdots\ L(z_s)]\\
-[L(z_1)\ \cdots\ L(z_s)]^{\trans}&0_{s\times s}\end{bmatrix}
={}&(-1)^{s(s-1)/2}
\int_{x_1<\cdots<x_{2d}\in I}\mathcal V_l(z,x)\prod_b\dd\nu(x_b).
\end{split}
\end{equation}
Indeed, each entry of $A$ is the ordered integral of the corresponding coefficient of $L(x)\wedge L(y)$. In its $d$th exterior power, the coefficient for $2d$ ordered variables is the Pfaffian of the matrix with ones above the diagonal. That Pfaffian is one, by expansion along the first row and induction. The bordered vectors contribute $(-1)^{s(s-1)/2}$, as also seen at $d=0$. Passing $s$ bordered vectors past $2d$ free vectors contributes the positive sign.

Integrate the $a$th bordered column against $r_{a-1}(z_a)\dd\mu(z_a)$. By multilinearity these columns become $M$. Antisymmetrization in $z_1,\ldots,z_s$ replaces
$\prod_a r_{a-1}(z_a)$ by $\mathcal V_r(z)/s!$ inside the integral,
since $\mathcal V_l(z,x)$ is alternating in these variables.
The product of determinants is symmetric, so restriction to the ordered region cancels $s!$. Repeated points contribute zero, including for atomic measures. This proves \eqref{eq:integral}, and positivity follows by integration.
\end{proof}

\Needspace{5\baselineskip}
Applying the integral identity to every pair of multi-indices gives a normality criterion for the whole admissible index set.

\nopagebreak[4]
\begin{corollary}\label{cor:normal}
Suppose each left multi-index gives positive evaluation determinants on increasing points of $J\cup I$, and each right multi-index gives positive evaluation determinants on increasing points of $J$. Then every index pair in the admissible index set is normal whenever the corresponding ordered regions have positive product measure.
\end{corollary}
Finite measures with positive densities on nondegenerate compact intervals meet the measure condition in every order. The role of support separation is to put the combined left evaluation points in increasing order. Bordered integral identities and their path interpretations have the antecedents discussed in \cite{Kieburg,Stembridge,Yao}.

The classical Chebyshev property of exponential-polynomial systems
\cite{KarlinStudden} verifies the positivity hypothesis uniformly.
The argument below also fixes the determinant orientation used here.
Take real exponents $\alpha_1<\cdots<\alpha_p$ and $\beta_1<\cdots<\beta_q$, with independent lists, and set
\begin{equation}\label{eq:expweights}
w_a(x)=\ee^{\alpha_a x},\qquad v_b(x)=\ee^{\beta_b x}.
\end{equation}
\Needspace{5\baselineskip}
The evaluation determinants of these weights have a fixed positive sign in every order.

\nopagebreak[4]
\begin{lemma}\label{lem:ECT}
For every multi-index $\boldsymbol n$, the component-ordered list $x^k\ee^{\alpha_a x}$, $0\le k<n_a$, has positive evaluation determinant at any $|\boldsymbol n|$ strictly increasing real points.
\end{lemma}
\begin{proof}
A nonzero function $f=\sum_a P_a(x)\ee^{\alpha_a x}$, $\deg P_a<n_a$, has at most $m-1$ distinct real zeros, where $m=|\boldsymbol n|$. Induct on $m$, omitting empty blocks. Divide by the exponential with smallest active exponent and differentiate. The dimension of that polynomial block decreases by one; the degree bounds of the remaining blocks are unchanged. A nonzero derivative has at most $m-2$ zeros by induction, so Rolle's theorem precludes $m$ zeros of $f$. A zero derivative makes $f$ a nonzero exponential multiple of a constant.

The evaluation determinant is therefore nonzero on the connected domain of ordered points. Its sign is determined by coalescence. With functions in rows and derivatives in columns, the confluent Vandermonde formula is $\mathscr W(x)=\ee^{x\sum_a n_a\alpha_a} \left(\prod_a\prod_{k=0}^{n_a-1}k!\right) \prod_{a<b}(\alpha_b-\alpha_a)^{n_an_b}>0$. Coalescence multiplies this Wronskian by a positive Vandermonde factor and positive reciprocal factorials. The sign is consequently positive everywhere.
\end{proof}
\Needspace{5\baselineskip}
Together with support separation, this sign property gives a normal mixed-type skew system throughout the admissible index set.

\nopagebreak[4]
\begin{theorem}\label{thm:perfect}
For \eqref{eq:expweights}, finite measures with positive densities almost everywhere on nondegenerate compact intervals $J<I$, and $B=0$, every pair with $|\boldsymbol n|\ge|\boldsymbol m|$ and $|\boldsymbol n|+|\boldsymbol m|\ \text{even}$ is normal. In grouped order, $(-1)^{s(s-1)/2}\tau_{\boldsymbol n,\boldsymbol m}>0$. Any flag whose even prefixes lie in this set admits the factorization of Lemma~\ref{thm:factor}.
\end{theorem}
\begin{proof}
Fix an admissible pair and write
$m=|\boldsymbol n|$, $s=|\boldsymbol m|$ and
$2d=m-s$. Lemma~\ref{lem:ECT} makes the right evaluation
determinant positive at every strictly increasing list in $J$.
It gives the same conclusion for the left determinant whenever
its $m$ arguments are increasing. Here that list consists first
of the $s$ points in $J$ and then of the $2d$ points in $I$;
the separation $J<I$ puts the combined list in increasing order.
Thus both determinants in \eqref{eq:integral} are positive on
the entire ordered integration region.

Each interval has positive length and its density is positive
almost everywhere. For any finite number of required points,
there are disjoint subintervals in the prescribed order, each of
positive measure. Their product has positive measure and is
contained in the ordered region. The continuous evaluation
functions are bounded on the compact supports, so the integral
is finite and strictly positive. Equation \eqref{eq:integral}
therefore proves the asserted signed inequality. This argument
also applies when one list is empty. Finally, changing from grouped
order to any flag order only multiplies a Pfaffian by a permutation
sign. Every admissible even prefix remains nonzero, and
Lemma~\ref{thm:factor} applies.
\end{proof}

The residual reduction can also be evaluated explicitly for constant weights.
Let $p=q=1$, $w=v=1$, $J=[-2,-1]$, $I=[1,2]$, and use Lebesgue measures. For the prefix $(l_0,l_1,l_2,r_0)$,
\[
M=\begin{bmatrix}1\\-3/2\\7/3\end{bmatrix},\qquad
A=\begin{bmatrix}0&1/6&1/2\\-1/6&0&11/30\\-1/2&-11/30&0\end{bmatrix},\qquad
\tau_{3,1}=\frac{271}{180}.
\]
The residual forms $F_0=l_1+\frac32l_0$ and $F_1=l_2-\frac73l_0$ satisfy $C(F_i,r_0)=0$ and $\mathcal A(F_0,F_1)=271/180$. The normalized flag forms are $\varphi_0=l_0$, $\varphi_1=l_1$, $\varphi_2=l_2-3l_1+\frac{11}{5}l_0$ and $\varphi_3=r_0-9l_0-6l_1$, with Gram matrix $\diag(\frac16J,\frac{271}{30}J)$. The left and right labels remain distinct even though their initial scalar weights coincide.

When the two measures have common support, the ordered integral
separates the left evaluation determinant from the signs contributed by
the right conditions. Take scalar left evaluation functions $l_i$,
right monomials $r_j(x)=x^j$, and a common positive measure $\mu$.
Here $\mathcal A(f,g)=\int_{x<y}[f(x)g(y)-g(x)f(y)]\dd\mu(x)\dd\mu(y)$ acts on the
left evaluations, and $M_{i,j}=\int l_i(x)x^j\dd\mu(x)$.
For $m=s+2d$ and $y_0<\cdots<y_{m-1}$, define
\begin{equation}\label{eq:alternatingsum}
 H_{m,s}(y)\coloneq
 \sum_{\substack{J\subset\{0,\ldots,m-1\}\\|J|=s}}
 (-1)^{\sum_{j\in J}j-s(s-1)/2}\Vdm(y_J).
\end{equation}
Here $\Vdm(z)\coloneq\prod_{i<j}(z_j-z_i)$ uses the increasing order
of $J$, and empty products equal one. The polynomial $H_{m,s}$ is the
Cullis--Radi\'c determinant of the rectangular Vandermonde matrix
$[y_j^i]_{i\in\{0,\ldots,s-1\},\,j\in\{0,\ldots,m-1\}}$
\cite[Definition~1.1]{MPS2014}. Guterman and Yurkov
\cite{GutermanYurkov} give a Pfaffian representation of the general
Cullis determinant. Reassembling the integration variables into one
ordered list gives the following formula.

\begin{proposition}[A common-support integral]\label{prop:assembled}
Assume absolute convergence of the integrals. Then
\begin{equation}\label{eq:assembled}
 (-1)^{s(s-1)/2}\tau_{m,s}
 =\int_{y_0<\cdots<y_{m-1}}
     \det[l_i(y_j)]_{i,j\in\{0,\ldots,m-1\}}
     H_{m,s}(y)\prod_{j=0}^{m-1}\dd\mu(y_j).
\end{equation}
In particular, $H_{2d,0}=H_{2d+1,1}=1$ and
$H_{2d+2,2}=\sum_{j=0}^d(y_{2j+1}-y_{2j})$.
\end{proposition}
\begin{proof}
The multilinear proof of \eqref{eq:integral} remains valid when both
measures are $\mu$. Partition the product of its two ordered regions
according to the $s$ positions $J$ occupied by the right variables
in the combined increasing list $y$. Moving those variables to the
first $s$ columns of the left determinant has sign
$(-1)^{\sum_{j\in J}j-s(s-1)/2}$. The right determinant is
$\Vdm(y_J)$, and all variables have the same measure. Summing the
regions proves \eqref{eq:assembled}. Repeated variables give zero
in the left determinant, so the formula also holds for atomic
measures. For $s=0$ the single term equals one, and for $s=1$ the
alternating sum of $2d+1$ ones equals one. For $s=2$ the coefficient
of $y_j$ is $(-1)^{j+1}$, giving the stated sum of gaps.
\end{proof}

Interlacing applies to a larger class of right functions. For an ordered
list $R=[r_0,\ldots,r_{s-1}]^{\trans}$, write
$\Delta_R(x_1,\ldots,x_s)\coloneq\det[R(x_1)\ \cdots\ R(x_s)]$
and
$H_R(y)\coloneq\sum_{\substack{J\subset\{0,\ldots,m-1\}\\|J|=s}}
(-1)^{\sum J-s(s-1)/2}\Delta_R(y_J)$.
For right monomials these are the Vandermonde and
$H_{m,s}$ in \eqref{eq:alternatingsum}. The proof of
Proposition~\ref{prop:assembled} gives the same ordered integral with
$H_R$ for arbitrary right evaluation functions.

\begin{theorem}[Common-support normality for the sign form]
\label{thm:signcone}
Let $m=s+2d$, with $s,d\in\NN$, and let $R$ consist of $C^1$ functions on
$I=(a,b)$, allowing infinite endpoints. When $s>0$, suppose either that
$r_0=1$ and $r'_1,\ldots,r'_{s-1}$ have positive evaluation
determinants on increasing lists in $I$, or that
$r_i(x)=\int_a^x r'_i(t)\mathrm dt$ with absolute convergence for
every $i$, and $r'_0,\ldots,r'_{s-1}$ have positive evaluation
determinants there. Then
$H_R(y)\ge\Delta_R(y_0,\ldots,y_{s-1})>0$ for every increasing
$m$-node list in $I$. In particular,
$H_{m,s}(y)\ge\Vdm(y_0,\ldots,y_{s-1})>0$ for every increasing
real list. Empty determinants equal one.

Let $l_0,\ldots,l_{m-1}$ be a continuous Chebyshev system on $I$
with positive evaluation determinant. Pair it with the right list
$R$ using a positive measure $\mu$ supported in $I$, and use the
same measure in the left sign form. If its support has at least
$m$ points and the required integrals converge absolutely, then
$(-1)^{s(s-1)/2}\tau_{m,s}>0$.
\end{theorem}
\begin{proof}
The empty right list gives $H_R=1$.
In the first case, subtract each preceding evaluation column from
its successor, starting at the right, and expand along the constant
row. This represents $\Delta_R(x)$ as the integral of the positive
derivative determinant over
$x_1<t_1<x_2<\cdots<t_{s-1}<x_s$.
For monomials the integrand is $(s-1)!\Vdm(t)$, giving the
Vandermonde interlacing formula
\cite[Proposition~3.1]{Olshanski}.
In the second case the same column subtractions give integrals
of $R'$ over $(a,x_1)$ and $(x_{j-1},x_j)$,
$j\in\{2,\ldots,s\}$. Thus $\Delta_R(x)$ is the integral of
the positive derivative determinant over
$a<t_1<x_1<t_2<x_2<\cdots<t_s<x_s$.
These integrations follow from multilinearity; the stated absolute
convergence justifies them at an infinite endpoint.

Insert the corresponding integral into $H_R$. For fixed cuts, an
interlacing selection chooses one index from each of $s$ consecutive
node blocks $B_1,\ldots,B_s$. In the first case these blocks contain
all the nodes. In the second case an initial block $B_0$, consisting
of the nodes below $t_1$, is omitted. The signs of all selections
sum to
$(-1)^{s(s-1)/2}\prod_{h=1}^s\sum_{j\in B_h}(-1)^j$.
A selected block of even size, including zero, makes this product
zero. If all selected sizes are odd, the omitted initial size is
even because $m-s$ is even; it is zero in the first case.
The first index of $B_h$ consequently has parity $h-1$, and the
product equals one. This is the repeated-column cancellation of
\cite[Theorem~3.2]{MP2020} for the indicated node blocks.

It follows that $H_R$ is the integral of a positive determinant over
the cuts with odd selected blocks. This region contains the box
giving $\Delta_R(y_0,\ldots,y_{s-1})$: its selected block sizes
are $1,\ldots,1,2d+1$, and its initial omitted block is empty.
The box is nonempty, so its contribution is strictly positive.
This proves the lower bound in both cases.

The assembled integral now has positive left and right factors
on increasing lists. Disjoint ordered neighbourhoods of $m$ support
points give a set of positive product measure. Absolute convergence
therefore proves the signed Pfaffian inequality.
\end{proof}

For a fixed pair the left Chebyshev hypothesis concerns its finite
prefix. An infinite left family with every prefix Chebyshev, an
infinite-support measure and the required absolute moments gives
normality throughout the admissible index set of prefixes. The following
Jacobi family permits arbitrary component multi-indices on both sides.

Jacobi systems of mixed type give an application with arbitrary numbers
of components on both sides. In the notation used here, their data are
$a_1<\cdots<a_p$, $b_1<\cdots<b_p$, $a_j\le b_j$,
$a_1>-1$, $\alpha_1<\cdots<\alpha_q<\alpha_1+1$ and
$a_1+\alpha_1>-1$. The positive weights of \cite{MJacobi} are determined by
\begin{equation}\label{eq:JacobiSkewData}
 \int_0^1x^{z-1}w_j(x)\dd x
 =\frac{1}{z+b_j}\prod_{h=1}^{p}
       \frac{\Gamma(z+a_h)}{\Gamma(z+b_h)},
 \qquad \dd\Sigma_{j,i}(x)=w_j(x)x^{\alpha_i}\dd x,
\end{equation}
for $\operatorname{Re}z>-a_1$, with common Gamma factors canceled.
An explicit parameter family has the Chebyshev property for every
component multi-index and hence gives normality for the fixed sign form.

\begin{corollary}[Jacobi data and the sign form]\label{cor:JacobiSign}
In \eqref{eq:JacobiSkewData}, take
$a_j=\eta+(j-1)/p$ and $b_j=a_j+1$, with $\eta>-1$ and
$\eta+\alpha_1>-1$. Define
$\dd\lambda_f\coloneq f^{\trans}\dd\Sigma\,e_1^R$ and
$\mathcal A^{\mathrm{sgn}}(f,g)\coloneq
\int_{x<y}[\dd\lambda_f(x)\dd\lambda_g(y)
-\dd\lambda_g(x)\dd\lambda_f(y)]$, and take $\mathcal B=0$.
Every admissible pair of component multi-indices is normal.
More precisely, put
$\iota(\boldsymbol v)\coloneq
\sum_{i<j}\sum_{k=0}^{v_i-1}\min(k,v_j)$.
For $s=|\boldsymbol m|$ and
$|\boldsymbol n|=s+2d$, the component order of \eqref{eq:K} gives
$(-1)^{s(s-1)/2+\iota(\boldsymbol n)+\iota(\boldsymbol m)}
\tau_{\boldsymbol n,\boldsymbol m}>0$.
\end{corollary}
\begin{proof}
Put $t=x^{1/p}$,
$c_j\coloneq p^p(j-1)!/(p+j-1)!$ and
$\pi_r(t)\coloneq\sum_{h=0}^{r}\binom{p+r-h-1}{p-1}t^h$.
The weights have the explicit form
$w_j(x)=c_jx^\eta(1-t)^p\pi_{j-1}(t)$.
To verify it, set $F_j(t)\coloneq(1-t)^p\pi_{j-1}(t)$.
Polynomial differentiation gives
$F_j^{(p)}(t)=(-1)^p(p+j-1)!t^{j-1}/(j-1)!$ and
$F_j^{(h)}(1)=0$ for $h\in\{0,\ldots,p-1\}$.
For $\operatorname{Re}u>0$, integration by parts $p$ times therefore yields
$\int_0^1t^{u-1}F_j(t)\dd t
=(p+j-1)!/[(j-1)!(u)_p(u+p+j-1)]$.
Here $(u)_p\coloneq\prod_{h=0}^{p-1}(u+h)$.
The substitution $u=p(z+\eta)$ and $x=t^p$ proves
\eqref{eq:JacobiSkewData} with its stated normalization.

The coefficient matrix of
$\pi_0,\ldots,\pi_{p-1}$ is
$\mathsf H_p=(I-\mathsf N_p)^{-p}$, where
$\mathsf N_p=[\delta_{i,j+1}]_{i,j\in\{0,\ldots,p-1\}}$.
Indeed, its $(i,j)$ entry is
$\binom{p+i-j-1}{p-1}$ for $j\le i$ and zero otherwise.
The matrix $(I-\mathsf N_p)^{-1}$ is the lower triangular matrix
of ones, a product of elementary lower bidiagonal matrices with
nonnegative entries. Consequently $\mathsf H_p$ is totally
nonnegative and has diagonal entries one.

Fix any left multi-index $\boldsymbol n$. Order the functions
$c_jt^{pk}\pi_{j-1}(t)$ first by $k$ and then by $j$.
Their coefficients occupy the disjoint exponent blocks
$\{pk,\ldots,pk+p-1\}$. Within each block the coefficient
matrix consists of the active rows of $\mathsf H_p$, multiplied
by the positive constants $c_j$. All maximal minors of the complete
coefficient matrix are therefore nonnegative. Selecting column
$pk+j-1$ for every active row $(k,j)$ gives a positive minor:
each block is a principal submatrix of $\mathsf H_p$, with
determinant one before the row scaling.
At increasing positive nodes, every generalized Vandermonde
determinant on increasing distinct monomial exponents is positive.
Its quotient by the ordinary Vandermonde is a Schur polynomial
with nonnegative coefficients and positive value at these nodes.
Cauchy--Binet now makes the evaluation determinant of the left
functions strictly positive for every $\boldsymbol n$.

Set $\gamma_i\coloneq\alpha_i-\alpha_1\in[0,1)$ and take
$\dd\mu(x)=x^{\eta+\alpha_1}(1-x^{1/p})^p\dd x$ on $(0,1)$.
The pairing has left functions $c_jx^k\pi_{j-1}(x^{1/p})$ and
right functions $x^{\ell+\gamma_i}$. Their left evaluations against
$\mu$ are exactly the fixed measures $\lambda_f$.
The right exponents are distinct, and their increasing order is the
order by degree followed by component. If the first right component
is active, the first function is $1$; differentiating the others
preserves the order of their exponents and gives positive factors.
If it is absent, every right exponent is positive, and each power
is the absolutely convergent integral of its derivative from zero.
Generalized Vandermonde positivity supplies the derivative
determinants in both cases. Empty lists use the empty determinant.
All integrals converge because $\eta+\alpha_1>-1$, so
Theorem~\ref{thm:signcone} gives the asserted positivity in degree order.
The permutation from component order to degree order has
$\iota(\boldsymbol v)$ inversions on each side, which gives the stated sign.
\end{proof}

The same parameters belong to the positive cyclic Christoffel region
of the Jacobi recurrence: $a_p<b_1+1$ and, when $p\ge2$,
$a_{p-1}<b_1$. Thus this family combines the sign-form conclusion
with the spectral factorization considered below.

\begin{remark}[Exponential weights on a common support]
\label{rem:exponentialcommonsupport}
For the exponents in \eqref{eq:expweights}, take
$\dd\Sigma_{a,b}=\ee^{(\alpha_a+\beta_b)x}\dd\mu$ and the sign form
of Corollary~\ref{cor:JacobiSign}, with this $\Sigma$ and $\mathcal B=0$.
For every admissible pair, Theorem~\ref{thm:signcone} gives
$(-1)^{s(s-1)/2}\tau_{\boldsymbol n,\boldsymbol m}>0$, where
$s=|\boldsymbol m|$, provided the positive measure $\mu$ has at least
$|\boldsymbol n|$ support points and the required integrals converge
absolutely. Indeed, the left weights become
$\ee^{(\alpha_a+\beta_1)x}$ and the right exponents are
$\gamma_b\coloneq\beta_b-\beta_1\ge0$.
Lemma~\ref{lem:ECT} gives the positive left evaluation determinants.
Differentiation on each positive-exponent right block is triangular
with positive diagonal $\gamma_b$; its functions vanish at $-\infty$.
If the zero-exponent block is active, removing its constant and
differentiating shortens that polynomial block by one, with positive
factors. These are the two alternatives of Theorem~\ref{thm:signcone},
including indices omitting the reference right component.
A Gaussian measure on $\RR$ supplies all required moments and hence
normality at every admissible pair for arbitrary real exponent lists.
\end{remark}

The choice of right functions matters already for $s=1$. With left
monomials $1,x,x^2$, unit masses at $-1,0,1$ and the positive right
weight $r_0(x)=2-x^2$ on $[-1,1]$, the alternating right sum is
$1-2+1=0$, giving $\tau_{3,1}=0$.

\subsection{Projection kernels and multiplication}\label{subsec:kernels}
Evaluate $(f,g)$ as the $(p+q)$-component column $[f(x)^{\trans},g(x)^{\trans}]^{\trans}$. Let $E_N(x)$ be the $(p+q)\times2N$ matrix whose columns are the first $2N$ polynomial flag labels evaluated componentwise, and put $Q_N(x)\coloneq E_N(x)S_{[2N]}^{\trans}$. Denote its columns by $\Phi_j(x)$. Define
\begin{equation}\label{eq:prekernel}
\mathcal K_N(x,y)\coloneq\sum_{n<N}
\frac{\Phi_{2n}(x)\Phi_{2n+1}(y)^{\trans}-\Phi_{2n+1}(x)\Phi_{2n}(y)^{\trans}}{\mathfrak h_n}.
\end{equation}
\Needspace{5\baselineskip}
The inverse moment matrix represents the prekernel and the associated projection onto the flag prefix.

\nopagebreak[4]
\begin{proposition}\label{prop:ABC}
The prekernel and the formal projection satisfy
\begin{align}
\mathcal K_N(x,y)&=-E_N(x)\Omega_{[2N]}^{-1}E_N(y)^{\trans},\label{eq:ABC}\\
\mathcal P_Nu&=\sum_{n<N}\frac{\omega(u,\varphi_{2n+1})\varphi_{2n}-\omega(u,\varphi_{2n})\varphi_{2n+1}}{\mathfrak h_n}.
\end{align}
Here $\mathcal P_N$ projects onto $V_{2N}$ along its $\omega$-orthogonal complement, and $\mathcal K_N(y,x)^{\trans}=-\mathcal K_N(x,y)$.
\end{proposition}
\begin{proof}
Collect the first $2N$ skew forms as columns of $Q_N(x)$.
Since the inverse of $\mathfrak h_nJ$ is $-J/\mathfrak h_n$, expansion by pairs gives $\mathcal K_N(x,y)=-Q_N(x)H_{[2N]}^{-1}Q_N(y)^{\trans}$. The polynomial coefficient relation is
$Q_N(x)=E_N(x)S_{[2N]}^{\trans}$.
Inverting the finite factorization gives
$\Omega_{[2N]}^{-1}
=S_{[2N]}^{\trans}H_{[2N]}^{-1}S_{[2N]}$,
which proves \eqref{eq:ABC}.
Transposition and interchange of $x,y$ give the stated
alternation, because the inverse moment matrix is alternating.

For the projection, pairing the displayed expression for
$\mathcal P_Nu$ with $\varphi_{2m}$ gives $\omega(u,\varphi_{2m})$:
only its coefficient at $\varphi_{2m+1}$ contributes, and
$\omega(\varphi_{2m+1},\varphi_{2m})=-\mathfrak h_m$. Pairing with $\varphi_{2m+1}$
similarly gives $\omega(u,\varphi_{2m+1})$. Hence
$u-\mathcal P_Nu$ is orthogonal to the prefix.
If $u$ is one of its basis forms, the same formula returns $u$.
Linearity proves that it fixes $V_{2N}$ and is the stated projection.
\end{proof}
In the alternating mixed-type reduction $A=B=0$,
\[
\mathcal K_N(x,y)=\begin{bmatrix}0&K_N^{\mathrm{mix}}(x,y)\\-K_N^{\mathrm{mix}}(y,x)^{\trans}&0\end{bmatrix},\qquad
K_N^{\mathrm{mix}}(x,y)=\sum_{n<N}\frac{P_n(x)\widetilde P_n(y)^{\trans}}{\mathfrak h_n}.
\]
Here $K_N^{\mathrm{mix}}$ has size $p\times q$. In the scalar-weight specialization \eqref{eq:scalarweights}, put
\[
\mathcal W(x)=\begin{bmatrix}w(x)^{\trans}&0\\0&v(x)^{\trans}\end{bmatrix}.
\]
Then $\mathcal W(x)\mathcal K_N(x,y)\mathcal W(y)^{\trans}$ is the corresponding two-channel weighted prekernel. For the scalar Wronskian model of Section~\ref{subsec:Wronskian}, this prekernel is the first-species block of the Pfaffian correlation kernel \eqref{eq:WronskianCorrelation}.

Multiplication by the spectral variable relates the prekernel to the recurrence matrix.
Write $x\chi=X\chi$. For a regular flag assume $X_{i,j}=0$ when $j>i+b$, for a fixed $b$. Then $\mathcal L=SXS^{-1}$ has the same upper bandwidth and $x\varphi=\mathcal L\varphi$. Define
\begin{equation}\label{eq:defect}
\mathcal D\coloneq X\Omega-\Omega X^{\trans},\qquad
\widehat{\mathcal D}\coloneq S\mathcal D S^{\trans}=\mathcal LH-H\mathcal L^{\trans}.
\end{equation}
Thus $\mathcal D$ represents the bilinear difference
$\omega(xu,v)-\omega(u,xv)$, called the \emph{multiplication difference}.
It measures the compatibility of multiplication with the alternating
form. The matrix $\mathcal D$ is symmetric. Its cross blocks vanish because \eqref{eq:C} intertwines multiplication on the two sides. Its left internal block has entries $\mathcal A(xl_i,l_j)-\mathcal A(l_i,xl_j)$. In the scalar-weight internal realization these become $\iint(x-y)l_i(x)\eps_L(x,y)l_j(y)\dd\nu_L(x)\dd\nu_L(y)$, where $l_i(x)$ denotes the weighted scalar evaluation in that specialization.
\Needspace{5\baselineskip}
The multiplication difference and the terms at the end of the flag prefix account for the complete Christoffel--Darboux identity.

\nopagebreak[4]
\begin{theorem}\label{thm:CD}
Let $P$ project onto the first $2N$ labels, and let $Q(x)$ collect all columns $\Phi_j(x)$. Then
\begin{equation}\label{eq:CD}
(x-y)\mathcal K_N(x,y)=Q(x)\big[PH^{-1}\widehat{\mathcal D}H^{-1}P
+PH^{-1}\mathcal L(I-P)-(I-P)\mathcal L^{\trans}H^{-1}P\big]Q(y)^{\trans}.
\end{equation}
The last two terms have combined rank at most $2b$. If $\mathcal D$ has finite rank $r_0$, the total coefficient matrix has rank at most $r_0+2b$.
\end{theorem}
\begin{proof}
The recurrence and the inverse-moment formula give
$xQ(x)=Q(x)\mathcal L^{\trans}$ and
$\mathcal K_N=-Q(x)PH^{-1}PQ(y)^{\trans}$.
Thus multiplication by $x-y$ produces the coefficient matrix $PH^{-1}P\mathcal L-\mathcal L^{\trans}PH^{-1}P$. The projection $P$ cuts complete pairs, so it commutes with the
block diagonal matrices $H$ and $H^{-1}$. Insert
$I=P+(I-P)$ next to each occurrence of $\mathcal L$. The
coefficient becomes $P(H^{-1}\mathcal L-\mathcal L^{\trans}H^{-1})P +PH^{-1}\mathcal L(I-P) -(I-P)\mathcal L^{\trans}H^{-1}P$. Multiplying
$\widehat{\mathcal D}=\mathcal LH-H\mathcal L^{\trans}$
by $H^{-1}$ on both sides identifies the first term as
$PH^{-1}\widehat{\mathcal D}H^{-1}P$.
This proves the complete identity.

The upper bandwidth assumption implies that
$P\mathcal L(I-P)$ has at most $b$ nonzero rows adjacent to
the truncation. Its rank is therefore at most $b$, and the
transposed term has the same bound. Multiplication by
$H^{-1}$ does not increase either rank.
If $\mathcal D$ has rank $r_0$, its congruence
$\widehat{\mathcal D}$ and the projected first term have rank
at most $r_0$. Adding the three bounds proves both assertions.
\end{proof}
When $\mathcal D=0$, the identity consists of boundary terms, and $\mathcal LH=H\mathcal L^{\trans}$ turns an upper block bandwidth bound into a lower one. More generally, a finite-rank multiplication difference gives the uniformly finite-term kernel identity with the rank bound stated in Theorem~\ref{thm:CD}.

The difference in \eqref{eq:defect} admits direct realizations by
polynomial divided differences. Let $\Xi_L$ be a $p\times p$ matrix of
signed measures with $\Xi_L^{\trans}=-\Xi_L$. For
$\rho\in\{1,\ldots,r_L\}$, choose a component
$a_\rho\in\{1,\ldots,p\}$, a finite positive measure $\nu_\rho$ with all
moments, and a real coefficient $c_\rho$. Define
\begin{align}
\mathcal A(f,g)&\coloneq\int f(x)^{\trans}\dd\Xi_L(x)g(x)
 +\sum_{\rho=1}^{r_L}\frac{c_\rho}{2}
 \iint\frac{f_{a_\rho}(x)g_{a_\rho}(y)
 -f_{a_\rho}(y)g_{a_\rho}(x)}{x-y}
 \dd\nu_\rho(x)\dd\nu_\rho(y),\label{eq:dividedform}\\
\ell_\rho(f)&\coloneq\int f_{a_\rho}(x)\dd\nu_\rho(x).
\label{eq:dividedfunctional}
\end{align}
The quotient in \eqref{eq:dividedform} is a polynomial in $x,y$.
Its value on the diagonal is
$f_{a_\rho}'(x)g_{a_\rho}(x)-f_{a_\rho}(x)g_{a_\rho}'(x)$,
which also specifies the formula for atomic measures.

\Needspace{5\baselineskip}
These forms prescribe the rank of the multiplication difference while
leaving the rectangular mixed-type measure as an independent datum.

\nopagebreak[4]
\begin{proposition}[Divided-difference realization]\label{prop:dividedrank}
Let $\mathcal A$ be the alternating form in \eqref{eq:dividedform},
with $r_L$ divided-difference terms, and let
$\ell_\rho(f)=\int f_{a_\rho}(x)\dd\nu_\rho(x)$ be the corresponding
linear functionals. For all $f,g\in\mathcal V_L$, its multiplication
difference is
\begin{equation}\label{eq:dividedrank}
\mathcal A(xf,g)-\mathcal A(f,xg)
=\sum_{\rho=1}^{r_L}c_\rho\ell_\rho(f)\ell_\rho(g).
\end{equation}
In particular, this bilinear form has rank at most $r_L$.

Suppose that the right alternating form $\mathcal B$ has the same
construction with $r_R$ divided-difference terms on $\mathcal V_R$.
For every mixed-type matrix measure $\Sigma$ with the required moments,
the full multiplication difference
$\mathcal D=X\Omega-\Omega X^{\trans}$ satisfies
$\rank\mathcal D\le r_L+r_R$; the mixed-type pairing contributes zero
to its left--right blocks. The rank is exactly $r_L+r_R$ when
all coefficients of the divided-difference terms are nonzero and
each family of functionals is linearly independent on its own module.
When both internal forms consist only of their local alternating
matrix-measure terms, $\mathcal D=0$.
\end{proposition}
\begin{proof}
The scalar factor $x$ commutes with the local matrix measure, so its
contribution to the difference is zero. In each double integral,
subtracting the two numerators and dividing by $x-y$ gives $f_{a_\rho}(x)g_{a_\rho}(y) +f_{a_\rho}(y)g_{a_\rho}(x)$. Symmetry of the product measure proves \eqref{eq:dividedrank},
including its diagonal values. The cross blocks of $\mathcal D$
vanish by the mixed-type Hankel relation. Its internal blocks are the
Gram matrices of the displayed finite families of functionals with
diagonal coefficient matrices. Independence makes each evaluation
map onto its finite-dimensional coefficient space, proving the
rank assertion.
\end{proof}

For one scalar measure with coefficient $c$ and no local term, write
$\mu_k\coloneq\int x^k\dd\nu(x)$. The monomial entries are
\begin{equation}\label{eq:dividedmoments}
A_{i,j}=-\frac c2\sum_{k=0}^{j-i-1}\mu_{i+k}\mu_{j-1-k}
\quad(i<j),\qquad
A_{i+1,j}-A_{i,j+1}=c\mu_i\mu_j.
\end{equation}
Alternation determines the remaining entries. These identities give
exact moment data for the rank-one realization and its polynomial
transformations.

A decomposable change of the alternating form gives an explicit update of the Pfaffian and its kernel.
For an invertible even truncation $\Omega_N$, set $\Omega_N'=\Omega_N+\lambda(uv^{\trans}-vu^{\trans})$ and $c=v^{\trans}\Omega_N^{-1}u$. Then
\begin{align}
\Pf\Omega_N'&=\Pf\Omega_N(1+\lambda c),\label{eq:updatepf}\\
(\Omega_N')^{-1}&=\Omega_N^{-1}-\frac{\lambda}{1+\lambda c}
\Omega_N^{-1}(uv^{\trans}-vu^{\trans})\Omega_N^{-1},\label{eq:updateinv}
\end{align}
the second equality assuming $1+\lambda c\ne0$. The perturbing two-form is decomposable, so the Pfaffian is affine in $\lambda$. Its derivative at zero is $\frac12\Pf\Omega_N\tr(\Omega_N^{-1}(uv^{\trans}-vu^{\trans}))=\Pf\Omega_Nc$. Alternation gives $u^{\trans}\Omega_N^{-1}u=v^{\trans}\Omega_N^{-1}v=0$ and $u^{\trans}\Omega_N^{-1}v=-c$, which verify \eqref{eq:updateinv} by multiplication. Inserting it in \eqref{eq:ABC} gives the prekernel update.

\section{Normality and spectral constructions}\label{sec:PBF}

The Wronskian class has $p=q=1$ and gives a positive confluent integral, a two-species partition function and a scalar recurrence converse. For general matrix measures with all absolute moments and zero left polynomial radical, Theorem~\ref{pbf:thm:genericmulti} gives simultaneous generic normality exactly at admissible pairs of full cross column rank; on compact supports, its all-component kernel is rational. Under the PBF spectral hypotheses, weighted kernels give strict principal-Pfaffian bounds and controlled finite-section approximations. Theorem~\ref{chang:thm:cauchy} obtains the same normality criterion from the bounded shifted Cauchy kernel on shifted nonnegative supports, including unbounded supports with all absolute moments. Its Sylvester identity yields finite-band multiplication with opposite signs.

The scalar shift is $\Lambda\coloneq[\delta_{i+1,j}]_{i,j\in\NN}$;
thus $(\Lambda f)_i=f_{i+1}$. The symbols $F_+$, $F_-$ and $F_0$
denote the strictly upper, strictly lower and diagonal parts of a matrix.

For the triangular construction, work with the general pairing $C=C_\Sigma$ in \eqref{eq:C}, with biorthonormal step-line bases $u_n,v_n$ and multiplication matrices in duality. With positive norms, one such choice divides both monic forms by the square root of their common norm. Thus
\begin{equation}\label{eq:bandedbio}
C(u_i,v_j)=\delta_{i,j},\qquad xu=Tu,\qquad xv=T^{\trans}v.
\end{equation}
The last equality follows from $C(xu_i,v_j)=C(u_i,xv_j)$. Positive diagonal similarities preserve a PBF by conjugating each bidiagonal factor. Assume that $T$ has $p_0$ lower and $q_0$ upper diagonals. The spectral statements below specify the shift and initial-data hypotheses.

\Needspace{5\baselineskip}
A strictly lower triangular choice of the skew field gives explicit paired forms and controls both bands of their recurrence.

\nopagebreak[4]
\begin{proposition}[Triangular banded mixed-type extension]\label{thm:bandedshear}
Let $\Gamma$ be strictly lower triangular. Define $\mathcal A(u_i,u_j)\coloneq\Gamma_{i,j}-\Gamma_{j,i}$ and $\mathcal B=0$. Then the normalized mixed-type skew forms are $\widehat\varphi_{2n}=\left(u_n,\sum_{j<n}\Gamma_{n,j}v_j\right)$ and $\widehat\varphi_{2n+1}=(0,v_n)$. Their recurrence, in grouped notation, is
\begin{equation}\label{eq:shearrec}
x\widehat\varphi=\mathcal T\widehat\varphi,\qquad
\mathcal T=
\begin{bmatrix}T&Z\\0&T^{\trans}\end{bmatrix},
\qquad Z=\Gamma T^{\trans}-T\Gamma.
\end{equation}
If $\Gamma$ has at most $b_\Gamma$ lower diagonals, put
$b_T\coloneq\max(p_0,q_0)$. Then $Z$ has at most $b_\Gamma+b_T$
lower diagonals and $\max\{b_T-1,0\}$ upper diagonals, and
$\mathcal T$ has finite bandwidth in the interlaced order.
Multiplication by $x$ on the odd subspace has recurrence $T^{\trans}$, and the induced recurrence on the quotient is $T$.
\end{proposition}
\begin{proof}
The even--even pairing equals
$\mathcal A(u_i,u_j)+\Gamma_{j,i}-\Gamma_{i,j}=0$.
The even--odd pairing is $\delta_{i,j}$, and the odd--odd pairing is zero. Since $\Gamma$ is strictly lower triangular, these forms have the prescribed leading terms and odd gauge. The identity even--odd block fixes their paired normalization.

Equivalently, put
\[
F_\Gamma=\begin{bmatrix}I&\Gamma\\0&I\end{bmatrix},
\qquad
\Omega_{u,v}=\begin{bmatrix}\Gamma-\Gamma^{\trans}&I\\-I&0\end{bmatrix}.
\]
Direct multiplication gives
\[
F_\Gamma\Omega_{u,v}F_\Gamma^{\trans}
=\begin{bmatrix}0&I\\-I&0\end{bmatrix},
\qquad
\mathcal T=F_\Gamma
\begin{bmatrix}T&0\\0&T^{\trans}\end{bmatrix}F_\Gamma^{-1}.
\]
This proves \eqref{eq:shearrec}. If $\Gamma$ has lower bandwidth
at most $b_\Gamma$, the lower bandwidths of $\Gamma T^{\trans}$ and
$T\Gamma$ are at most $b_\Gamma+q_0$ and $b_\Gamma+p_0$.
Their entries vanish for $j-i>p_0-1$ and $j-i>q_0-1$, respectively,
because every nonzero entry of $\Gamma$ lies strictly below its diagonal.
This gives the stated upper bound. Interlacing gives finite bounds for
the scalar entries as well.

The recurrence of the odd forms involves only odd forms. Modulo their span, the even recurrence is $T$. Transposing a positive bidiagonal factorization of $T+\sigma I$ reverses its factors and interchanges lower and upper bidiagonals, giving a PBF of $T^{\trans}+\sigma I$.
\end{proof}

The construction allows a general rectangular matrix measure and different numbers of components in the two polynomial modules: the indices $i,j$ in $\Gamma$ enumerate the two step-line bases. The finite-band condition is imposed on the alternating form in these biorthonormal bases. The choice of $\Gamma$ therefore specifies the internal form $\mathcal A$ used in this construction.

The spectral Favard theorem of Branquinho, Foulqui\'e-Moreno and Ma\~nas \cite{BFM,BFMunbounded}, combined with this triangular construction, gives the following corollary. The same rectangular matrix measure realizes both the cross pairing and the internal form.
In the notation of \cite{BFM}, the present left and right families are $B$ and $A$, respectively, with $(p_{\mathrm{BFM}},q_{\mathrm{BFM}})=(q,p)$ and $\Sigma=\Psi$.

\begin{corollary}[Spectral skew-Favard realization]
\label{favard:thm:spectral}
Let $T$ be a banded recurrence with $p$ left and $q$ right components
and fixed admissible initial matrices. Assume the spectral Favard
hypotheses of \cite[Theorem~9.1]{BFM} in the bounded case, or of
\cite[Theorem~2.2]{BFMunbounded} in the unbounded case. In the latter
case the shifts giving positive bidiagonal factorizations of the
finite principal truncations may depend on their size; the fixed
initial matrices satisfy the factorization compatibility required
there. Let $\Gamma$ be strictly lower triangular with lower bandwidth
at most $b_\Gamma$. Then there exist a $p\times q$ matrix of positive
measures $\Sigma$ and biorthonormal step-line bases $u,v$ satisfying
\eqref{eq:bandedbio}. The polynomial map
$\mathfrak D_\Gamma:\mathcal V_L\to\mathcal V_R$ defined by
$\mathfrak D_\Gamma u_j\coloneq
\sum_{i=j+1}^{j+b_\Gamma}\Gamma_{i,j}v_i$ gives the internal form
$\mathcal A_\Gamma(f,h)\coloneq
\int[f^{\trans}\dd\Sigma\,(\mathfrak D_\Gamma h)
-h^{\trans}\dd\Sigma\,(\mathfrak D_\Gamma f)]$.
Together with $\mathcal B=0$, this form gives a polynomial spectral
realization of the normalized skew bases and the finite-band
recurrence \eqref{eq:shearrec}. Every balanced prefix of the
prescribed step-lines is normal. The component counts may differ
and the recurrence bands are arbitrary within these hypotheses.

The map $\mathfrak D_\Gamma$ increases the step-line label by at most
$b_\Gamma$, and $Z$ in \eqref{eq:shearrec} is the coefficient matrix
of $[\mathfrak D_\Gamma,x]\coloneq
\mathfrak D_\Gamma x-x\mathfrak D_\Gamma$ from $u$ to $v$.
For fixed initial data, the measure has the uniqueness of the
underlying moment problem; compact spectral support gives uniqueness
among measures on that support. The alternating form is uniquely
specified by $\Gamma$ and the normalized bases.
\end{corollary}
\begin{proof}
The applicable spectral Favard theorem supplies $\Sigma$ and the
normalized bases, including the identities
$C_\Sigma(u_i,v_j)=\delta_{i,j}$, $xu=Tu$ and $xv=T^{\trans}v$.
Each defining sum for $\mathfrak D_\Gamma u_j$ is finite, so the map
takes polynomial vectors to polynomial vectors. The moment hypotheses
make the displayed integral finite for every $f,h\in\mathcal V_L$.

Biorthonormality gives
$C_\Sigma(u_i,\mathfrak D_\Gamma u_j)=\Gamma_{i,j}$.
Consequently
$\mathcal A_\Gamma(u_i,u_j)=\Gamma_{i,j}-\Gamma_{j,i}$.
This identifies the integral form with the internal form of
Proposition~\ref{thm:bandedshear}, which supplies the normalized skew
bases, their recurrence and its bandwidth bounds. On the first $n$
members of each biorthonormal family, the grouped Gram matrix is
$\bigl[\begin{smallmatrix}
(\Gamma-\Gamma^{\trans})_{[n]}&I_n\\-I_n&0
\end{smallmatrix}\bigr]$; its Pfaffian is
$(-1)^{n(n-1)/2}$. The triangular changes back to the labelled
monomials have nonzero determinants, proving balanced normality.

Multiplication compatibility gives
$C_\Sigma(u_i,\mathfrak D_\Gamma(xu_j))
=(\Gamma T^{\trans})_{i,j}$ and
$C_\Sigma(u_i,x\mathfrak D_\Gamma u_j)=(T\Gamma)_{i,j}$.
Their difference proves the commutator assertion. In particular,
$\mathcal A_\Gamma(xf,h)-\mathcal A_\Gamma(f,xh)
=-C_\Sigma(f,[\mathfrak D_\Gamma,x]h)
-C_\Sigma(h,[\mathfrak D_\Gamma,x]f)$.
The products in \eqref{eq:shearrec} are finite in each row because
$T$ and $\Gamma$ are banded. Thus the recurrence and its integral
pairings act on the two polynomial modules.

The fixed recurrence and initial data determine every matrix moment.
On a fixed compact support, polynomial approximation therefore
identifies each entry of $\Sigma$ uniquely. The same conclusion holds
whenever the corresponding moment problem is determinate.
Finally, the values $\Gamma_{i,j}-\Gamma_{j,i}$ specify an alternating
form uniquely because the $u_i$ form a basis of $\mathcal V_L$.
\end{proof}

\subsection{Positive Wronskian data and an inverse recurrence criterion}\label{subsec:Wronskian}
Wronskian pairings occur in the symplectic ensembles
\cite{AFNvM} and in the Toda-to-Pfaff construction of Adler and
van Moerbeke \cite{AvM}. Coupling such a pairing to scalar mixed-type
moments gives normality for every admissible unbalanced index on
a common support. The resulting partition function defines a coupled
matrix ensemble, and its recurrence admits a converse characterization.

Let $\mu$ be a positive probability measure of infinite support with all
moments finite, and let $h$ be a nonzero real polynomial, nonnegative on
$\operatorname{supp}\mu$. On two labelled scalar polynomial modules, take
\begin{equation}\label{eq:WronskianData}
 C(f,g)\coloneq\int fg\dd\mu,\qquad
 \mathcal A_h(f,g)\coloneq\frac12\int h(f'g-fg')\dd\mu,
 \qquad \mathcal B=0.
\end{equation}
The two integrations defining $C$ and $\mathcal A_h$ use the same support.
For $m=n+2d$, write $M_{i,j}=\int x^{i+j}\dd\mu$ and
$A_{i,j}=\mathcal A_h(x^i,x^j)$, with left indices in
$\{0,\ldots,m-1\}$ and right indices in $\{0,\ldots,n-1\}$.
The confluent form of de Bruijn integration
\cite{deBruijn}, combined with the mixed-type determinant, gives a positive
partition function.

\Needspace{12\baselineskip}
\begin{theorem}[Common-support normality for scalar Wronskian data]\label{thm:WronskianNormal}
For the data \eqref{eq:WronskianData} and $n,d\in\NN$,
\begin{multline}\label{eq:WronskianPartition}
(-1)^{n(n-1)/2+d}\Pf
\begin{bmatrix}A&M\\-M^{\trans}&0\end{bmatrix}
=\frac{1}{2^d d!n!}\int_{\RR^{n+d}}\Vdm(z)^2\Vdm(x)^4\\
{}\times\prod_{j=1}^n\prod_{k=1}^d(x_k-z_j)^2
\prod_{j=1}^n\dd\mu(z_j)
\prod_{k=1}^d h(x_k)\dd\mu(x_k)>0.
\end{multline}
Empty products and the empty Pfaffian equal one. Hence every interlacing of the degree-ordered left and right monomials
whose even prefixes have $m\ge n$ and $m+n$ even is normal.
\end{theorem}
\begin{proof}
Put $v(y)=[1,y,\ldots,y^{m-1}]^{\trans}$. In exterior algebra, the
alternating block is represented by
$-\frac12\int h(y)v(y)\wedge v'(y)\dd\mu(y)$, and the $j$th mixed-type
column is $\int v(z)z^j\dd\mu(z)$. Expansion of the bordered Pfaffian
selects $d$ alternating pairs and all $n$ mixed-type columns. Integrating
these columns and antisymmetrizing their variables gives
$\frac{(-1)^{n(n-1)/2+d}}{2^d d!n!} \int\det\mathcal C(z,x)\,\Vdm(z) \prod_j\dd\mu(z_j)\prod_k h(x_k)\dd\mu(x_k)$,
where $\mathcal C(z,x)\coloneq [v(z_1),\ldots,v(z_n),v(x_1),v'(x_1),\ldots,v(x_d),v'(x_d)]$. The confluent Vandermonde determinant equals
$\Vdm(z)\Vdm(x)^4\prod_{j,k}(x_k-z_j)^2$,
which proves the identity and its sign. The integrand is nonnegative.
A nonzero polynomial has finitely many roots, so the infinite support of
$\mu$ contains $n+d$ distinct points, with $h>0$ at the $d$ points chosen
for $x$. Disjoint neighborhoods of these points have positive measure and
make the integrand strictly positive. The moment assumptions give
finiteness. Each even prefix has the stated nonzero Pfaffian, up to the
sign of its label ordering.
\end{proof}

Divide the integrand of \eqref{eq:WronskianPartition} by its integral.
The resulting two-species probability density, relative to
$\mu^{\otimes(n+d)}$, is proportional to
$\Vdm(z,x)^2\Vdm(x)^2\prod_{k=1}^dh(x_k)$, where $(z,x)$ denotes the
concatenated tuple. The two single-species cases have Vandermonde powers
two and four. The charge-one/charge-two model of \cite{LScharge} has
first-species power one.

The powers two, four and two occur in the generalized circular plasma
of Forrester and Jancovici \cite{ForresterJancovici}.
Forrester and Sinclair \cite[\S1.3]{ForresterSinclair} obtained its
Pfaffian correlations and posed the corresponding Gaussian correlation
problem. For fixed populations, the residual-Pfaffian formulas below give
position correlations and recover the Gaussian normalization of
\cite{Forrester1995,KNPP}.
The circular ensemble is also related to the inverse-square
supersymmetric $t$--$J$ model; see \cite{KuramotoKato}.
Gaussian data instead give the harmonically confined Bose--Fermi
Calogero state of Piguet, Wang and Gruber \cite{PiguetWangGruber}.

Take $\dd\mu_\varpi(t)=(\varpi/\pi)^{1/2}
\mathrm{e}^{-\varpi t^2}\dd t$, $\varpi>0$, and $h=1$.
Put $Q\coloneq n+d$ and
$y\coloneq(z_1,\ldots,z_n,x_1,\ldots,x_d)$.

\Needspace{6\baselineskip}
In units $\hbar=m_{\mathrm{particle}}=1$, the coupling-one
exchange Hamiltonian is
\begin{equation}\label{eq:calogerohamiltonian}
 \mathcal H_{\mathrm C}\coloneq
 -\frac12\sum_{a=1}^{Q}\partial_{y_a}^2
 +\frac{\varpi^2}{2}\sum_{a=1}^{Q}y_a^2
 +\sum_{a<b}\frac{1-Y_{a,b}}{(y_a-y_b)^2}.
\end{equation}
Here $Y_{a,b}$ exchanges coordinate arguments with the species labels
fixed. Take its Dirichlet (Friedrichs) realization on the collision-free
configuration space, with bosonic symmetry in $z$ and fermionic
antisymmetry in $x$.
For a boson--boson pair, $Y_{a,b}=1$, so its inverse-square coefficient
vanishes at $\lambda=1$. The Dirichlet condition at collisions selects
the impenetrable realization.
The operator is the Friedrichs extension from smooth functions
compactly supported away from the collision hyperplanes.
The eigenstate of \cite{PiguetWangGruber},
with one flavour of each species and $\lambda=1$, is
$\Psi_{n,d}(z,x)=\mathcal Z_{n,d}^{-1/2}
\mathrm{e}^{-\varpi\sum_a y_a^2/2}|\Vdm(z,x)|\Vdm(x)$,
with energy $\varpi[(n+d)^2+d(d-1)]/2$.
The normalization is on the full labelled space $\RR^{n+d}$.
The full absolute Vandermonde is invariant under coordinate exchange;
$\Vdm(x)$ provides fermionic antisymmetry. In particular, the
cross-species action satisfies
$(Y_{z_j,x_k}\Psi_{n,d})/\Psi_{n,d}
=\prod_{\ell\ne k}(x_\ell-z_j)/(x_\ell-x_k)$ away from collisions.

This state is the ground state in the stated symmetry sector.
Put $g_0(y)\coloneq
\mathrm e^{-\varpi\sum_a y_a^2/2}|\Vdm(y)|$.
The generalized Hermite construction of Baker and Forrester
\cite[\S3]{BakerForresterSymmetry} gives polynomial eigenfunctions
with leading total degree $k$ and energy
$\varpi Q^2/2+\varpi k$ after multiplication by $g_0$.
These functions belong to the Friedrichs domain. On a compact set,
$g_0P$ vanishes at least linearly at each collision hyperplane.
Choose permutation-invariant cutoffs $\chi_\epsilon$ away from their
$\epsilon$-neighbourhoods. The cutoff derivative term satisfies
$\int|\nabla\chi_\epsilon|^2|g_0P|^2\dd y=\mathrm O(\epsilon)$
as $\epsilon\to0^+$, since the gradient is of order $\epsilon^{-1}$
on a layer of width $\epsilon$. The cutoffs commute with every
$Y_{a,b}$, so dominated convergence also applies to the exchange form.
Gaussian decay handles the cutoff at infinity. Hence the approximants
converge in the quadratic-form norm. Testing the formal eigen-equation
on this core and passing to its form closure gives the operator-domain
condition.

The Hermite polynomials span the polynomial algebra, which is dense
in $L^2(g_0^2\dd y)$ by its Gaussian tails. Multiplication by $g_0$
is unitary onto $L^2(\dd y)$, so projection onto the prescribed
symmetry sector gives a complete eigenfamily there.
Antisymmetry in $x$ forces divisibility by $\Vdm(x)$ and hence
$k\ge d(d-1)/2$. The polynomial $\Vdm(x)$ attains this minimum;
the degree-lowering part of the Hermite operator annihilates it
because it preserves the symmetry.

Squaring the state gives exactly the Wronskian density
\eqref{eq:WronskianPartition}. Its normalization evaluates to
\begin{equation}\label{eq:gaussianmixedpartition}
 \mathcal Z_{n,d}
 =\left(\frac{\pi}{\varpi}\right)^{(n+d)/2}
 \frac{n!\,d!\displaystyle\prod_{j=0}^{n-1}j!
       \displaystyle\prod_{r=0}^{d-1}(n+2r+1)!}
 {(2\varpi)^{n(n-1)/2+nd+d(d-1)}}.
\end{equation}
Indeed, let $P_j$ be the monic Hermite polynomials and put
$\kappa_j\coloneq\int P_j^2\dd\mu_\varpi=j!/(2\varpi)^j$.
Their derivative identity $P'_j=jP_{j-1}$ gives
$\mathcal A_1(P_j,P_{j+1})=-(j+1)\kappa_j/2$;
all entries above the first superdiagonal vanish by orthogonality.
Thus the residual Pfaffian is
$(-1)^d2^{-d}\prod_{r=0}^{d-1}(n+2r+1)\kappa_{n+2r}$.
The cross determinant is $\prod_{j=0}^{n-1}\kappa_j$.
Substitution into~\eqref{eq:WronskianPartition}, followed by conversion
from $\mu_\varpi^{\otimes Q}$ to Lebesgue measure, gives
\eqref{eq:gaussianmixedpartition}.

Formula~\eqref{eq:gaussianmixedpartition} follows from Forrester's
circular integral at $\lambda=1$ \cite{Forrester1995}
by its Gaussian limit. The more general constant-term evaluation of
K\'arolyi, Nagy, Petrov and Volkov \cite[Theorem~6.2]{KNPP} gives the
same product. In their notation, take total size $Q=n+d$,
$m=Q$, $n_0=n$, $k=1$, $a=A-1$ and $b=A$, with an integer $A\ge1$,
and let $q\to1$. The circular one-particle weight is
$|1-\mathrm e^{\mathrm i\theta}|^{2A}$. The scaling
$\theta=\pi+u/\sqrt A$ as $A\to\infty$ gives the Gaussian integral
with $\varpi=1/4$; dilation gives the formula for every $\varpi>0$.
The residual Pfaffian calculation above recovers this product directly
and places the normalization in the same construction as the
correlation kernel and the gap probabilities.

Consequently, \eqref{eq:WronskianCorrelation} and
\eqref{eq:matrixgap} compute the equal-time position correlations
and gap probabilities of this state. The matrix law below realizes
the same position density as a joint eigenvalue density.

Suppose $\dd\mu=w\dd x$ with $w$ a probability density and $n,d\ge1$.
Take independent invariant laws on complex Hermitian matrices
$\mathsf H_{\mathrm u}$ of size $n$ and quaternion Hermitian matrices
$\mathsf H_{\mathrm s}$ of size $d$, with eigenvalue weights $w$ and $hw$,
respectively. Write $\widehat{\mathsf H}_{\mathrm s}$ for the complex
representation of the latter, and $\mathbb P_0$ for the product law.
Define the coupling by
\begin{equation}\label{eq:coupledmatrixlaw}
 \dd\mathbb P^{\mathrm{mix}}_{n,d}\coloneq
 \frac{\mathfrak R_{n,d}}{\mathbb E_0\mathfrak R_{n,d}}\dd\mathbb P_0,
 \qquad \mathfrak R_{n,d}\coloneq
 \det[\mathsf H_{\mathrm u}\otimes I_{2d}
             -I_n\otimes\widehat{\mathsf H}_{\mathrm s}].
\end{equation}
Diagonalization gives $\mathfrak R_{n,d}=\prod_{j,k}(z_j-x_k)^2$,
since each quaternion eigenvalue occurs twice. The standard Jacobians
\cite[Chapter~1]{Forrester} give the factors $\Vdm(z)^2$ and
$\Vdm(x)^4$. Thus the joint density relative to Lebesgue measure is
$\Vdm(z,x)^2\Vdm(x)^2\prod_j w(z_j)\prod_k h(x_k)w(x_k)/Z^{\mathrm{eig}}_{n,d}$.
By Theorem~\ref{thm:WronskianNormal} its normalizing constant is
\begin{equation}\label{eq:matrixnormalizer}
 Z^{\mathrm{eig}}_{n,d}=2^d d!\,n!(-1)^{n(n-1)/2+d}\Pf\Omega>0 .
\end{equation}
In particular $\mathbb E_0\mathfrak R_{n,d}
=Z^{\mathrm{eig}}_{n,d}/(Z^{\mathrm{eig}}_{n,0}Z^{\mathrm{eig}}_{0,d})$
is finite and positive. Conditional on the two spectra, the angular
laws are the invariant laws on the two conjugacy orbits.

Integrating the complex Hermitian matrix expresses the remaining law
through averages of characteristic polynomials. Let $P_j$ be the monic
orthogonal polynomials of $\mu$, and put $\kappa_j\coloneq\int P_j(x)^2\dd\mu(x)$ and $p_j\coloneq\kappa_j^{-1/2}P_j$. For $i\in\{0,\ldots,2d-1\}$ and $k\in\{1,\ldots,d\}$, define the
$2d\times2d$ confluent evaluation matrix by $[\mathsf C_{n,d}(x)]_{i,2k-2}\coloneq P_{n+i}(x_k)$, $[\mathsf C_{n,d}(x)]_{i,2k-1}\coloneq P'_{n+i}(x_k)$ and $D_{n,d}(x)\coloneq\det\mathsf C_{n,d}(x)$. The product formula of Br\'ezin and Hikami \cite{BH}, in the form proved
by Baik, Deift and Strahov \cite[Theorem 2.3]{BDS}, identifies the
conditional average of the interaction. Its confluent limit also
identifies the residual alternating form.

\Needspace{18\baselineskip}
\begin{proposition}[Symplectic marginal and residual Pfaffian]\label{prop:matrixmarginal}
For pairwise distinct $x_1,\ldots,x_d$,
\begin{equation}\label{eq:confluentaverage}
 \mathbb E^{(2)}_{n,w}\left[
   \prod_{k=1}^d\det[x_kI_n-\mathsf H_{\mathrm u}]^2\right]
 =\frac{D_{n,d}(x)}{\Vdm(x)^4}.
\end{equation}
The quotient extends polynomially to coinciding points. Under
\eqref{eq:coupledmatrixlaw}, the symmetrically labelled quaternion
eigenvalues have density
\begin{equation}\label{eq:symplecticmarginal}
 \frac{D_{n,d}(x)}{Z^{\mathrm s}_{n,d}}
       \prod_{k=1}^dh(x_k)w(x_k),\qquad
 Z^{\mathrm s}_{n,d}
 \coloneq 2^d d!(-1)^d
   \Pf[\mathcal A_h(P_{n+i},P_{n+j})]_{i,j\in\{0,\ldots,2d-1\}}>0.
\end{equation}
For $d=1$ the marginal density relative to Lebesgue measure is
\begin{equation}\label{eq:singlequaterniondensity}
 \frac{h(x)w(x)\displaystyle\sum_{k=0}^np_k(x)^2}
      {\displaystyle\int h(t)\sum_{k=0}^np_k(t)^2\dd\mu(t)}.
\end{equation}
\end{proposition}
\begin{proof}
First take $2d$ distinct real parameters $y_1,\ldots,y_{2d}$. The
characteristic-polynomial product formula reads
\begin{equation}\label{eq:characteristicaverage}
 \mathbb E^{(2)}_{n,w}\left[
  \prod_{a=1}^{2d}\det[y_aI_n-\mathsf H_{\mathrm u}]\right]
 =\frac{\det[P_{n+i}(y_a)]_{\substack{i\in\{0,\ldots,2d-1\}\\
                  a\in\{1,\ldots,2d\}}}}{\Vdm(y)}.
\end{equation}
Its normalization follows directly from orthogonality. Indeed,
$\Vdm(z)^2\prod_{j=1}^n\prod_{a=1}^{2d}(y_a-z_j) =\frac{\Vdm(z)}{\Vdm(y)} \det\bigl[P_i(z_1),\ldots,P_i(z_n), P_i(y_1),\ldots,P_i(y_{2d})\bigr]_{i\in\{0,\ldots,n+2d-1\}}$.
Expand the determinant along its first $n$ columns. Integration against
$\Vdm(z)\prod_j\dd\mu(z_j)$ eliminates every row selection except
$\{0,\ldots,n-1\}$: the integral of each selected determinant is a
Gram determinant against $P_0,\ldots,P_{n-1}$. For that selection the
integral is $n!\prod_{j=0}^{n-1}\kappa_j$, exactly
$Z^{\mathrm{eig}}_{n,0}$. The remaining determinant contains
$P_n,\ldots,P_{n+2d-1}$, proving \eqref{eq:characteristicaverage}.

Now take $y_{2k-1}=x_k$ and $y_{2k}=x_k+\varepsilon_k$.
Subtract each evaluation column at $x_k$ from its partner and divide
that column by $\varepsilon_k$. As all $\varepsilon_k$ tend to zero,
the numerator divided by $\prod_k\varepsilon_k$ tends to
$D_{n,d}(x)$, and the Vandermonde divided by the same product tends
to $\Vdm(x)^4$. This proves \eqref{eq:confluentaverage}. The left
side is a polynomial in $x$, so it supplies the extension at collisions.

Integration in $z$ gives the expectation in \eqref{eq:confluentaverage}
times $Z^{\mathrm{eig}}_{n,0}$. Its denominator cancels $\Vdm(x)^4$
in the joint density, leaving the numerator of \eqref{eq:symplecticmarginal}. Its integral is $Z^{\mathrm s}_{n,d} =\frac{Z^{\mathrm{eig}}_{n,d}}{Z^{\mathrm{eig}}_{n,0}}$. To evaluate it, replace the left monomials by
$P_0,\ldots,P_{n+2d-1}$ and the right monomials by
$P_0,\ldots,P_{n-1}$. Both changes are unit lower triangular and
preserve the grouped Pfaffian. The first $n$ mixed-type rows form
$\diag(\kappa_0,\ldots,\kappa_{n-1})$, and the remaining mixed-type rows
vanish. Thus the residual forms in Proposition~\ref{thm:residual}, in
these coordinates, are $F_i=P_{n+i}$. It follows that $\Pf\Omega=(-1)^{n(n-1)/2} \left(\prod_{j=0}^{n-1}\kappa_j\right) \Pf[\mathcal A_h(P_{n+i},P_{n+j})]_{i,j\in\{0,\ldots,2d-1\}}$. Substitution in \eqref{eq:matrixnormalizer} and division by
$n!\prod_{j=0}^{n-1}\kappa_j$ give the constant in
\eqref{eq:symplecticmarginal}. Its positivity and finiteness also
follow from this ratio of partition functions.

When $d=1$, the diagonal Christoffel--Darboux identity gives $D_{n,1}(x)=P_n(x)P'_{n+1}(x)-P'_n(x)P_{n+1}(x) =\kappa_n\sum_{k=0}^np_k(x)^2$. The factor $\kappa_n$ cancels between the numerator and its integral,
which proves \eqref{eq:singlequaterniondensity}. In particular, for
$h=1$ the denominator is $n+1$.
\end{proof}

There is also a description in terms of one unitary ensemble. Put
$N_\ast\coloneq n+d$ and $K_{N_\ast-1}(u,v)\coloneq\sum_{j=0}^{N_\ast-1}p_j(u)p_j(v)$. For distinct $x_1,\ldots,x_d$ write
$\mathsf G_x\coloneq[K_{N_\ast-1}(x_i,x_j)]_{i,j\in\{1,\ldots,d\}}$ and
$k_x(u)\coloneq[K_{N_\ast-1}(x_i,u)]_{i\in\{1,\ldots,d\}}$ as a column. Then
\begin{equation}\label{eq:conditionalprojection}
 D_{n,d}(x)=\left(\prod_{j=n}^{N_\ast-1}\kappa_j\right)
      \Vdm(x)^2\det \mathsf G_x,\qquad
 K^x(u,v)\coloneq K_{N_\ast-1}(u,v)-k_x(u)^\trans \mathsf G_x^{-1}k_x(v).
\end{equation}
The conditional density of the $n$ labelled unitary eigenvalues given
$x$, relative to $\mu^{\otimes n}$, is $\det[K^x(z_i,z_j)]/n!$.
Thus the symplectic marginal is the $d$-point correlation measure of
the $N_\ast$-particle unitary ensemble, reweighted by
$\Vdm(x)^2\prod_k h(x_k)$ and normalized. For $d=1$ its density
relative to $\mu$ is proportional to $h(x)K_{N_\ast-1}(x,x)$, the weight times
the reciprocal Christoffel function.

Indeed, the evaluation matrix of $p_0,\ldots,p_{N_\ast-1}$ on the
tuple $(z,x)$ has squared determinant
$\Vdm(z,x)^2/\prod_{j=0}^{N_\ast-1}\kappa_j$. Its Gram determinant
factors as $\det \mathsf G_x\det[K^x(z_i,z_j)]$ by the Schur complement.
Interpolation makes the $d$ evaluations independent, hence $\mathsf G_x$ is
invertible. Subtracting the projection onto their representing
polynomials $K_{N_\ast-1}(\cdot,x_i)$ gives $K^x$, the orthogonal projection
onto the $n$-dimensional space of polynomials of degree $<N_\ast$
vanishing at every $x_i$. In an orthonormal basis of that space,
integration of the squared evaluation determinant gives $n!$.
This proves the conditional density. Multiplying by $\Vdm(x)^2$,
integrating in $z$ and using
$Z^{\mathrm{eig}}_{n,0}=n!\prod_{j<n}\kappa_j$ in
\eqref{eq:confluentaverage} gives the first identity in
\eqref{eq:conditionalprojection}. This conditional kernel is the
finite-rank reduced Palm projection \cite{ShiraiTakahashi}.

The corresponding two-species point process is Pfaffian. To describe its correlation
kernel, put $v_j(y)=[1,y,\ldots,y^{j-1}]^{\trans}$ for $j\ge1$,
with $v_0$ empty, and let $\Omega$ be
the grouped moment matrix in \eqref{eq:WronskianPartition}. On the
disjoint union of the two species, introduce the $(m+n)\times2$ matrices
\begin{equation}\label{eq:WronskianFrames}
 \mathsf Y_1(y)\coloneq\begin{bmatrix}v_m(y)&0\\0&v_n(y)\end{bmatrix},
 \qquad
 \mathsf Y_2(y)\coloneq\begin{bmatrix}v_m(y)&-h(y)v_m'(y)/2\\0&0\end{bmatrix}.
\end{equation}
With $J_2=\begin{bmatrix}0&1\\-1&0\end{bmatrix}$, the moment matrix is
$\Omega=\sum_{\alpha=1}^2\int \mathsf Y_\alpha J_2\mathsf Y_\alpha^{\trans}\dd\mu$.
Its $2\times2$ matrix kernel is
\begin{equation}\label{eq:WronskianCorrelation}
 \mathbf K_{\alpha,\beta}(x,y)\coloneq
 -\mathsf Y_\alpha(x)^{\trans}\Omega^{-1}\mathsf Y_\beta(y),\qquad
 \alpha,\beta\in\{1,2\}.
\end{equation}
The correlation construction uses Pfaffian integration, as in the
Pfaffian analogues of Eynard--Mehta developed by Borodin and Rains
\cite{BR}. Here its two species are represented by the evaluation and
derivative columns displayed above. For bounded test functions $f_1,f_2$,
the same bordered integral gives the generating functional:
\begin{equation}\label{eq:WronskianGenerating}
 \mathbb E\!\left[\prod_{j=1}^n(1+f_1(z_j))
                   \prod_{k=1}^d(1+f_2(x_k))\right]
 =\frac{\Pf\!\left[\Omega+\sum_{\alpha=1}^2
       \int f_\alpha \mathsf Y_\alpha J_2\mathsf Y_\alpha^{\trans}\dd\mu\right]}{\Pf\Omega}.
\end{equation}
In the Pfaffian expansion, the coefficient of any prescribed set of
rank-two insertions is the Pfaffian of their pairings through
$-\Omega^{-1}$. Comparing coefficients in
\eqref{eq:WronskianGenerating} therefore gives the factorial correlation
density, relative to the product of the measures $\mu$ on the labelled
species, as
$\rho_\ell((\alpha_1,y_1),\ldots,(\alpha_\ell,y_\ell)) =\Pf[\mathbf K_{\alpha_i,\alpha_j}(y_i,y_j)]_ {i,j\in\{1,\ldots,\ell\}}$.
For the first species, $\mathsf Y_1(y)^{\trans}=E_N(y)$ in the grouped polynomial
basis, where $N=n+d$. Thus $\mathbf K_{1,1}=\mathcal K_N$ from
\eqref{eq:ABC}; the other blocks use the displayed derivative columns.
This identifies the projection prekernel as an actual correlation block
of a positive mixed-type model.

For the matrix law \eqref{eq:coupledmatrixlaw}, these are the
correlations of the two spectra. Their one-point densities satisfy $\int\rho_1((1,y))\dd\mu(y)=n$ and $\int\rho_1((2,y))\dd\mu(y)=d$. The second count uses the $d$ quaternion eigenvalues, each counted once.
The probability that the first spectrum avoids a Borel set $E_1$ and
the second avoids a Borel set $E_2$ is
\begin{equation}\label{eq:matrixgap}
 \frac{\displaystyle\Pf\left[
 \Omega-\sum_{\alpha=1}^2\int_{E_\alpha}
 \mathsf Y_\alpha(y)J_2\mathsf Y_\alpha(y)^{\trans}\dd\mu(y)\right]}
 {\Pf\Omega}.
\end{equation}
Indeed, taking $f_\alpha=-\mathbf1_{E_\alpha}$ in
\eqref{eq:WronskianGenerating} makes the product of test factors the
indicator of the joint gap event. Constant test functions give the
two particle counts.

The normalized skew forms give a finite-rank Fredholm expression for
the same event. Put $N=n+d$ and let $\Pi_N$ send the grouped basis to
an admissible flag. Lemma~\ref{thm:factor} gives
$S_N\Pi_N\Omega\Pi_N^{\trans}S_N^{\trans}
=\diag(\mathfrak h_0J_2,\ldots,\mathfrak h_{N-1}J_2)$.
Choose square roots of the nonzero $\mathfrak h_j$ and define $Q_N\coloneq\diag(\mathfrak h_0^{-1/2}I_2,\ldots,\mathfrak h_{N-1}^{-1/2}I_2)S_N\Pi_N$ and $\mathbb J_N\coloneq\diag(J_2,\ldots,J_2)$. Then $Q_N\Omega Q_N^{\trans}=\mathbb J_N$ and
$\Pf\mathbb J_N=1$. Set $\Psi_\alpha(y)\coloneq Q_N\mathsf Y_\alpha(y)$.
Their columns contain the left and right evaluations of the normalized
mixed-type skew forms and their weighted left derivatives. Congruence by
$Q_N$ in the numerator and denominator of \eqref{eq:matrixgap} gives
\begin{equation}\label{eq:normalizedgap}
 \mathbb P^{\mathrm{mix}}_{n,d}(\text{both spectra avoid }E_1,E_2)
 =\Pf\left[\mathbb J_N-\sum_{\alpha=1}^2\int_{E_\alpha}
       \Psi_\alpha(y)J_2\Psi_\alpha(y)^{\trans}\dd\mu(y)\right].
\end{equation}
The congruence determinant cancels because
$1=\det(Q_N)\Pf\Omega$. Moreover,
$\Omega^{-1}=-Q_N^{\trans}\mathbb J_NQ_N$, so the correlation kernel is $\mathbf K_{\alpha,\beta}(x,y) =\Psi_\alpha(x)^{\trans}\mathbb J_N\Psi_\beta(y)$. For $E\coloneq(\{1\}\times E_1)\sqcup(\{2\}\times E_2)$, with
measure $\dd\mu_E(\alpha,y)\coloneq\dd\mu(y)$ on each species,
the Fredholm Pfaffian is the terminating expansion
\begin{equation}\label{eq:fredholmgap}
 \operatorname{Pf}_{E}[J_2\delta-\mathbf K]
 \coloneq\sum_{\ell=0}^{N}\frac{(-1)^\ell}{\ell!}
 \int_{E^\ell}\Pf[\mathbf K(\zeta_i,\zeta_j)]_{i,j\in\{1,\ldots,\ell\}}
                  \prod_{i=1}^{\ell}\dd\mu_E(\zeta_i).
\end{equation}
The term $\ell=0$ equals one, and $J_2\delta$ denotes the canonical
delta kernel. Expanding the indicator of the gap event and using the
factorial correlation densities proves that \eqref{eq:fredholmgap}
equals \eqref{eq:normalizedgap}. Thus both the correlation functions
and the gap probabilities are expressed in the normalized skew forms.

Let $p_n$ be the orthonormal polynomials for $\mu$, with positive leading
coefficients and $p_0=1$, and write
\begin{equation}\label{eq:JacobiPBFdata}
 xp_n=a_{n+1}p_{n+1}+b_np_n+a_np_{n-1},\qquad
 a_0=0,\quad a_n>0\ (n\ge1),\qquad xp=Tp.
\end{equation}
The next result gives both the construction of the skew recurrence and
its inverse within this triangular Jacobi class.
Positive semidefiniteness of an infinite matrix means nonnegativity of
its quadratic form on every finitely supported real vector.

\Needspace{5\baselineskip}
\begin{theorem}[Scalar Wronskian reconstruction]\label{thm:WronskianFavard}
For \eqref{eq:WronskianData}, put
$\Gamma_{i,j}=\mathcal A_h(p_i,p_j)$ for $i>j$, and zero otherwise.
The normalized paired forms and their multiplication matrix are
\begin{align}
 \widehat\varphi_{2n}&=\left(p_n,\sum_{j<n}\Gamma_{n,j}p_j\right),&
 \widehat\varphi_{2n+1}&=(0,p_n),\label{eq:WronskianForms}\\
 \mathcal T&=\begin{bmatrix}T&Z\\0&T\end{bmatrix},&
 Z&=-h(T)_--\tfrac12h(T)_0.\label{eq:WronskianRecurrence}
\end{align}
In particular, $Z$ has at most $\deg h$ lower diagonals, and
\begin{equation}\label{eq:WronskianPositiveDifference}
 -(Z+Z^{\trans})=h(T)\succeq0.
\end{equation}
These conclusions hold for every $\Gamma$ obtained from the stated form,
including those with infinitely many nonzero lower diagonals.

Conversely, let $\mu$ be a finite positive measure of infinite support
with all moments, $p_j$ its orthonormal polynomials with positive leading
coefficients, and $T$ its Jacobi matrix. Let $Z$ be lower triangular with
lower bandwidth at most $k$ and $\Delta\coloneq-(Z+Z^{\trans})\ne0$.
Define the candidate polynomial by
\begin{equation}\label{eq:WronskianReconstruction}
 h(x)\coloneq p_0^{-1}\sum_{j=0}^k\Delta_{j,0}p_j(x),\qquad
 p_0=\mu(\mathbb R)^{-1/2}.
\end{equation}
Assume the polynomials are dense in $L^2(|h|\mu)$. The recurrence
\eqref{eq:WronskianRecurrence} has a Wronskian realization for $\mu$
with weight nonnegative on its support if and only if
$\Delta\succeq0$ and $T\Delta=\Delta T$. Its weight is $h$ and its
alternating form is unique.
Every realization has the unbalanced normality in
Theorem~\ref{thm:WronskianNormal}, since dividing the measure by its
mass multiplies each size-$2N$ partition function by $\mu(\mathbb R)^{-N}$.
\end{theorem}
\begin{proof}
The Wronskian satisfies $\mathcal A_h(xf,g)-\mathcal A_h(f,xg)=\int hfg\dd\mu$. In the orthonormal basis this says
$T(\Gamma-\Gamma^{\trans})-(\Gamma-\Gamma^{\trans})T=h(T)$.
The forms in \eqref{eq:WronskianForms} are well-defined because each
row of the strictly lower triangular matrix $\Gamma$ is finite. Their
even--even pairing is $\mathcal A_h(p_i,p_j)+\Gamma_{j,i}-\Gamma_{i,j}=0$, their even--odd pairing is $\delta_{i,j}$, and their odd--odd pairing
vanishes. Multiplication by $x$ in the two original orthonormal families
has matrix $\operatorname{diag}(T,T)$. Conjugating it by
$[\begin{smallmatrix}I&\Gamma\\0&I\end{smallmatrix}]$ gives the upper
coupling $Z=\Gamma T-T\Gamma$.
Tridiagonality of $T$ makes this commutator lower triangular. The previous
identity therefore determines its lower and diagonal parts as in
\eqref{eq:WronskianRecurrence}. Polynomial functional calculus gives the
bandwidth and \eqref{eq:WronskianPositiveDifference}.

For the converse, the three-term recurrence gives $p_j(T)e_0=p_0e_j$. The polynomial in
\eqref{eq:WronskianReconstruction} satisfies
$h(T)e_0=\Delta e_0$. Commutation with $T$ implies
$h(T)p_j(T)e_0=\Delta p_j(T)e_0$ for every $j$, so
$\Delta=h(T)$. Positivity gives $\int h f^2\dd\mu\ge0$ for every
polynomial $f$. By the density assumption, polynomials approximate
$\mathbf1_{\{h<0\}}$ in $L^2(|h|\mu)$. Their squares converge in
$L^1(|h|\mu)$, so $\int_{\{h<0\}}h\dd\mu\ge0$. Continuity of $h$
then gives $h\ge0$ on the support. The Wronskian construction gives
$Z$, because a lower triangular matrix is determined by its symmetric
part. Finally, an alternating form with zero multiplication difference
satisfies $\mathcal A(x^i,x^j)=\mathcal A(1,x^{i+j})
=-\mathcal A(1,x^{i+j})=0$. This proves uniqueness, and the preceding
theorem proves normality.
\end{proof}

A finite exponential moment $\int\ee^{\epsilon|x|}\dd\mu<\infty$ with
$\epsilon>0$ suffices for the density condition. If
$g\in L^2(|h|\mu)$ is orthogonal to the polynomials, Cauchy--Schwarz
gives the measure $g|h|\mu$ an exponential moment of smaller order.
Its Fourier transform is analytic in a strip and every derivative at
zero vanishes. Uniqueness of the Fourier transform gives $g=0$.

The construction is compatible with the matched scalar flows of the
Pfaff hierarchy. Write
$\xi(\mathbf t;x)=\sum_{j=1}^{K}t_jx^j$ and choose
the same factor $\ee^{\xi(\mathbf t;x)}$ on each scalar argument.
These are the times $T_{L,j}=T_{R,j}=t_j$ of \eqref{eq:flow}.
Whenever $\mu_{\mathbf t}=\ee^{2\xi(\mathbf t;x)}\mu$ has all moments,
the two exponential derivatives in the Wronskian cancel. Consequently
\eqref{eq:WronskianData} evolves with $\mu$ replaced by
$\mu_{\mathbf t}$ and with the same polynomial $h$.
The common-support normality and the bandwidth of $Z$ persist, and \eqref{eq:WronskianReconstruction} uses $p_0=\mu_{\mathbf t}(\mathbb R)^{-1/2}$ for the deformed measure.
On a differentiability domain, the mixed-type Jacobi matrix satisfies $\partial_{t_j}T=[(T^j)_+-(T^j)_-,T]$ and $Z(\mathbf t)=-h(T(\mathbf t))_--\tfrac12h(T(\mathbf t))_0$. These are the matched Pfaff flows restricted to the Wronskian family.

The same cancellation gives a finite-band construction for a positive
symmetric $p\times p$ matrix measure $\Sigma$. Assume every leading
step-line Gram matrix is positive definite, and use the same labels on
both sides. For a scalar polynomial $h\ge0$ on its support, set $\mathcal A_h(f,g)=\frac12\int h(x) \bigl(f'(x)^{\trans}\dd\Sigma(x)g(x) -f(x)^{\trans}\dd\Sigma(x)g'(x)\bigr)$ and $\mathcal B=0$. The orthonormal step-line recurrence $T$ is symmetric with at most $p$
upper and lower diagonals. In its basis the multiplication difference
is again $h(T)\succeq0$. For the strictly lower part $\Gamma$ of the
alternating Gram matrix, $Z=\Gamma T-T\Gamma$ has at most $p-1$ upper
diagonals, since $\Gamma$ has no diagonal or upper entries. The relation
$Z+Z^{\trans}=-h(T)$ then bounds its lower bandwidth by
$\max(p-1,p\deg h)$. Thus the full mixed-type recurrence is banded even when
$\Gamma$ is dense. Balanced normality follows from the positive Gram
matrices. For the rank-two density \eqref{eq:fullrankmeasure} and $h(x)=x$,
this gives one upper and two lower diagonals for $Z$. Common scalar
exponential deformations preserve this matrix-measure construction and
these bounds. For $\dd\Sigma=I_2\dd\mu$ with $\mu$ uniform on $[0,1]$
and $h=1$, the alternating step-line has orthonormal vectors $p_ke_1,p_ke_2$.
The interval $[s,s+2d)$ contains $d$ vectors of each component. Their
Wronskian pairs different components to zero, so the residual Pfaffian
factors, up to sign, into two Pfaffians for even $d$ and vanishes for odd
$d$, when both diagonal blocks have odd order. In particular,
$\tau_{s+2,s}=0$ for every $s$.

The bandwidth of $\Gamma$ itself is characterized by a distributional
Pearson equation. This is the semiclassical functional relation of
Maroni \cite{Maroni}, expressed in the triangular mixed-type basis; classical
Wronskian realizations are discussed in \cite{AFNvM}.

\begin{proposition}[Bandwidth of the internal Wronskian form]\label{prop:WronskianPearson}
For the probability measure in \eqref{eq:WronskianData}, assume $\int\ee^{\epsilon|x|}\dd\mu<\infty$ for some $\epsilon>0$. Then
$\Gamma$ has lower bandwidth at most $b_\Gamma$ if and only if a polynomial
$\eta$ satisfies $(h\mu)'=\eta\mu$ as distributions on $\RR$,
$\deg h\le b_\Gamma+1$ and $\deg\eta\le b_\Gamma$.
In this case $\eta=-2\sum_{j=1}^{b_\Gamma}\Gamma_{j,0}p_j$.

For $h(x)=x+\sigma$, the matrix $\Gamma$ is lower bidiagonal if and only if
$\mu$ is the probability law of $x=\kappa y-\sigma$, where $\kappa>0$ and
$y$ has density $y^\alpha\ee^{-y}/\Gamma_{\mathrm E}(\alpha+1)$ on
$[0,\infty)$, with $\alpha>-1$. Here $\Gamma_{\mathrm E}$ is Euler's
gamma function. Its coefficients are
$a_n=\kappa\sqrt{n(n+\alpha)}$, $b_n+\sigma=\kappa(2n+\alpha+1)$ and
$\Gamma_{n,n-1}=\tfrac12\sqrt{n(n+\alpha)}$.
The first matched flow preserves this family, with
$\kappa(t)=\kappa(0)/(1-2\kappa(0)t)$ for $t<1/(2\kappa(0))$;
$\alpha$, $\sigma$ and $\Gamma$ remain fixed.
\end{proposition}
\begin{proof}
Suppose first that $\Gamma$ has the stated band. Since $p_0=1$,
$\mathcal A_h(p_j,1)=\tfrac12\int h p_j'\dd\mu$.
The first column of $\Gamma$ and orthonormality therefore give
$-\int h f'\dd\mu=\int\eta f\dd\mu$ for every polynomial $f$,
with $\eta$ as stated. The exponential moment makes
$z\int h(x)\ee^{zx}\dd\mu(x)+\int\eta(x)\ee^{zx}\dd\mu(x)$
analytic in a strip about the imaginary axis. Its Taylor coefficients
at zero vanish by the polynomial identity, so the function vanishes
throughout that strip. Uniqueness of the Fourier transform gives
$(h\mu)'=\eta\mu$. Moreover, $Z=\Gamma T-T\Gamma$ has lower bandwidth
at most $b_\Gamma+1$. Thus $h(T)=-(Z+Z^{\trans})$ has that band.
The outer diagonal of a polynomial of degree $k$ in a Jacobi matrix
is its leading coefficient times a product of $k$ positive Jacobi
coefficients. Hence $\deg h\le b_\Gamma+1$.

Conversely, the distributional identity gives
$\mathcal A_h(f,g)=\int(hf'+\eta f/2)g\dd\mu$.
It applies to polynomials by inserting smooth cutoffs and passing to
the limit; all polynomial moments are finite. For $f=p_j$, the
polynomial $hp_j'+\eta p_j/2$ has degree at most $j+b_\Gamma$.
Its integral against $p_i$ vanishes for $i>j+b_\Gamma$.
Skew symmetry then gives the asserted band of $\Gamma$.

For $h=x+\sigma$, write $\gamma_n=\Gamma_{n,n-1}$. Comparing the second
lower, first lower and diagonal entries of
$\Gamma T-T\Gamma=-T_--\tfrac12(T+\sigma I)_0$ gives
$\gamma_n=c a_n$, $b_n-b_{n-1}=c^{-1}$ and
$2c(a_{n+1}^2-a_n^2)=b_n+\sigma$.
Here $c>0$, since $2\gamma_1a_1=b_0+\sigma=\int(x+\sigma)\dd\mu>0$.
Put $\kappa=(2c)^{-1}$ and $\alpha=(b_0+\sigma)/\kappa-1>-1$.
Summing these relations from $a_0=0$ gives the coefficients in the
statement. They are the shifted and scaled Laguerre coefficients,
and $\sum_{n\ge1}a_n^{-1}=\infty$ makes the probability measure
determinate. Conversely, this Laguerre law satisfies
$( (x+\sigma)\mu)'=[\alpha+1-(x+\sigma)/\kappa]\mu$, so the first part gives
the bidiagonal band. The diagonal commutator entry at zero fixes
$\gamma_1=(b_0+\sigma)/(2a_1)$, and the second subdiagonal gives
$\gamma_n/a_n=\gamma_1/a_1$ for every $n\ge1$.
Finally, multiplication by $\ee^{2tx}$ changes the scale to
$\kappa(t)$ after probability normalization. The shape and shift stay
fixed, and the displayed $\gamma_n$ is independent of the scale.
\end{proof}

For the probability semicircle measure on $[1,5]$, the choice
$T=3I+\Lambda+\Lambda^{\trans}$ and $h(x)=x$ gives
$Z=-\Lambda^{\trans}-\tfrac32I$, although $\Gamma$ has infinitely
many nonzero lower diagonals.

\subsection{Spectral measures and positive minors}\label{subsec:spectral}
The spectral construction uses the following factorization.

\begin{definition*}[Positive bidiagonal factorization]
A banded recurrence matrix has a \emph{positive bidiagonal
factorization} (PBF) if
$T_{\mathrm{rec}}=L_1\cdots L_{p_0}D_0U_{q_0}\cdots U_1$,
where each $L_i$ is lower unit bidiagonal with positive subdiagonal,
each $U_j$ is upper unit bidiagonal with positive superdiagonal,
and $D_0$ is positive diagonal.
\end{definition*}

Finite products of these factors are totally nonnegative: every minor
is nonnegative by the Cauchy--Binet formula.

The bounded spectral Favard theorem \cite[Theorem 9.1]{BFM}, under
its PBF and initial-condition hypotheses, realizes a shifted recurrence
$T_{\mathrm{rec}}+\sigma I$ by a rectangular positive matrix measure
and two biorthogonal polynomial sequences. The initial conditions
ensuring all component degrees are discussed in \cite[Section 3]{BTP}.
Orient this measure as $\Sigma$ in~\eqref{eq:C}, transposing it if
necessary. The preceding factorization, residual reduction, flows
and Baker formulas then apply; Section~\ref{subsec:normality} supplies
the scalar-weight normality class.

For a full-rank example take
\begin{equation}\label{eq:fullrankmeasure}
 \dd\Sigma(x)=
 \begin{bmatrix}2&x\\x&2\end{bmatrix}\mathbf1_{[0,1]}(x)\dd x.
\end{equation}
Its density has determinant $4-x^2>0$ and eigenvalues $2\pm x\ge1$.
Use $l_{2k}=x^ke_1$, $l_{2k+1}=x^ke_2$ and their right copies.
Every leading moment matrix is positive definite, since its quadratic
form on $f\ne0$ is at least
$\int_0^1(f_1^2+f_2^2)\dd x>0$; its entries are
$M_{(a,k),(b,l)}=2/(k+l+1)$ for $a=b$ and $1/(k+l+2)$ otherwise.
Thus every balanced extension with $\mathcal B=0$ is normal for any
$\mathcal A$. Multiplication in the orthonormal basis is symmetric
with two upper and two lower diagonals: $x$ advances a bare label
by two, and symmetry supplies the lower bound.
Proposition~\ref{thm:bandedshear} gives the corresponding triangular
skew recurrence. The all-column construction below also gives an
explicit nonbalanced normal pair for this measure.

The internal form
\begin{equation}\label{eq:fullrankdivided}
 \mathcal A(f,g)\coloneq\frac12\int_0^1\int_0^1
 \frac{f_1(x)g_1(y)-f_1(y)g_1(x)}{x-y}\dd x\dd y
\end{equation}
has multiplication difference $\ell\otimes\ell$,
$\ell(f)\coloneq\int_0^1f_1\dd x$. Hence $\rank\mathcal D=1$
while the mixed-type density has rank two. The interlaced upper
bandwidth is $b=4$, so the coefficient rank in~\eqref{eq:CD} is
at most nine, uniformly in $N$.
Matched real component times replace the density by
$D_\xi\varrho_{\Sigma,0}D_\xi$,
$D_\xi\coloneq\diag(\ee^{\xi_1},\ee^{\xi_2})$, and each measure in
\eqref{eq:fullrankdivided} by $\ee^{\xi_1(x)}\dd x$.
For finitely supported time sequences, positivity and the rank-one
difference persist at every finite real time, giving a normal
commuting subfamily.

Alternatively, the local form
$\mathcal A(f,g)=\int_0^1f^{\trans}
[\begin{smallmatrix}0&1\\-1&0\end{smallmatrix}]g\dd x$,
$\mathcal B=0$, has $\mathcal D=0$.
Multiplication advances two pairs, giving upper block bandwidth two;
$\mathscr L\mathbb J=\mathbb J\mathscr L^{\trans}$ gives the same
lower bound. Both bounds persist under component flows on their
normality domain, with the matched real flows everywhere normal.

The balanced extension follows directly from biorthogonality.
\begin{corollary}[Balanced skew extension of spectral data]\label{thm:spectrallift}
Suppose $C_\Sigma(u_n,v_j)=\delta_{n,j}$,
$u_n=\alpha_nl_n+\sum_{i<n}\alpha_{n,i}l_i$ and
$v_n=\beta_nr_n+\sum_{i<n}\beta_{n,i}r_i$, with
$\alpha_n\beta_n\ne0$.
For any alternating $\mathcal A$, take $\mathcal B=0$ and the flag
$l_0,r_0,l_1,r_1,\ldots$. Every even truncation is normal, with
\begin{equation}\label{eq:spectrallift}
 \tau_N=\det M_N=\prod_{i=0}^{N-1}(\alpha_i\beta_i)^{-1},
 \qquad \mathfrak h_n=(\alpha_n\beta_n)^{-1}.
\end{equation}
For $P_n=u_n/\alpha_n$, $\widetilde P_n=v_n/\beta_n$, the monic forms are
\begin{equation}\label{eq:spectralliftforms}
 \varphi_{2n}=(P_n,\sum_{j<n}b_{n,j}r_j),\quad
 \varphi_{2n+1}=(0,\widetilde P_n),\quad
 b_n=M_n^{-1}[\mathcal A(P_n,l_k)]_{k\in\{0,\ldots,n-1\}}.
\end{equation}
\end{corollary}
\begin{proof}
The triangular coefficient matrices satisfy $U_NM_NV_N^{\trans}=I_N$.
Their determinants give~\eqref{eq:spectrallift};
Proposition~\ref{prop:reductions} gives~\eqref{eq:spectralliftforms},
and $\tau_{n+1}/\tau_n$ gives $\mathfrak h_n$.
\end{proof}

Thus the balanced tau functions are independent of $\mathcal A$,
while the even forms and their Baker components retain it.
For unbalanced dimensions, Lemma~\ref{prop:kernel} requires
nondegeneracy on $\ker M^{\trans}$; positive minors provide the next
criterion.

Positive minors give a constructive criterion for the residual alternating form and hence for unbalanced normality.
Let $G$ be a real $m\times N$ matrix whose columns are ordered and partitioned into $F,U$, with every index in $F$ preceding every index in $U$. Put $|F|=s$, $m=s+2d$, and assume $|U|\ge2d$. Write $G_F,G_U$ for the corresponding column submatrices. Given $t_u>0$, set $D_U\coloneq\diag(t_u:u\in U)$, $E_U\coloneq[\operatorname{sgn}(v-u)]_{u,v\in U}$ and $A\coloneq G_UD_UE_UD_UG_U^{\trans}$. 
\Needspace{5\baselineskip}
The minor summation formula of Ishikawa and Wakayama \cite{IW} expresses this bordered Pfaffian as a weighted sum of maximal minors.

\nopagebreak[4]
\begin{lemma}[Positive minor criterion]\label{thm:PBFminor}
For these data,
\begin{equation}\label{eq:PBFminor}
(-1)^{s(s-1)/2}
\Pf\begin{bmatrix}A&G_F\\-G_F^{\trans}&0\end{bmatrix}
=\sum_{\substack{K\subset U\\|K|=2d}}
\det G_{F\cup K}\prod_{u\in K}t_u.
\end{equation}
If $G$ is totally nonnegative, the signed Pfaffian is nonnegative. It is strictly positive precisely when at least one of the displayed maximal minors is positive. Replacing $G_F$ by $G_FC_{\mathrm{aux}}$, where $C_{\mathrm{aux}}$ is an $s\times s$ matrix, multiplies both sides by $\det C_{\mathrm{aux}}$.
\end{lemma}
\begin{proof}
Expansion in the first row gives $\Pf(E_K)=1$ for every even $K$,
by $\sum_{j=2}^{2d}(-1)^j=1$ and the empty Pfaffian convention.
Thus $\Pf[(D_UE_UD_U)_K]=\prod_{u\in K}t_u$.
Apply the minor summation formula \cite{IW} to
\[
 \mathcal H=\begin{bmatrix}G&0\\0&I_s\end{bmatrix},\qquad
 \mathcal K=\begin{bmatrix}
 0&0&I_s\\0&D_UE_UD_U&0\\-I_s&0&0
 \end{bmatrix},
\]
with column blocks $s,N-s,s$.
Only selections containing the fixed and auxiliary columns contribute;
the remaining columns form $K\subset U$, $|K|=2d$.
Moving the auxiliary block past $K$ has sign $(-1)^{2ds}=1$;
its pairing with the fixed block contributes $(-1)^{s(s-1)/2}$.
The selected minor is $\det G_{F\cup K}$, proving~\eqref{eq:PBFminor}.
Nonnegative minors give the strictness criterion. Congruence by
$\diag(I_m,C_{\mathrm{aux}}^{\trans})$ gives the final assertion.
\end{proof}

This is a specialization of the established minor summation identity; its use here is a concrete test for the residual normality condition of the mixed-type skew problem. The order $F<U$ fixes all signs. For other column arrangements the expansion must retain the corresponding shuffle signs.

\Needspace{5\baselineskip}
For a product of positive bidiagonal factors, the
Lindstr\"om--Gessel--Viennot path formula \cite{Lindstrom,GV} certifies
a strictly positive term in this expansion.

\nopagebreak[4]
\begin{corollary}[PBF networks and persistence of normality]\label{cor:PBFnetwork}
Suppose $G$ is an ordered row submatrix of a finite product of positive bidiagonal and positive diagonal matrices. Represent the product by its planar concatenation of bidiagonal layers. If there is a family of disjoint paths from the selected rows to $F\cup K$ for some $|K|=2d$, the bordered skew matrix in \eqref{eq:PBFminor} is nonsingular for every positive choice of the layer weights and the $t_u$. A fixed infinite flag is normal if every even truncation of its Gram matrix has such a representation and satisfies this path condition.
\end{corollary}
\begin{proof}
Matrix multiplication sums path weights. In the determinant expansion,
switching tails at the first intersection pairs intersecting families
with equal weights and opposite permutation signs. The remaining
families are disjoint; planarity makes their endpoint permutations
positive. The assumed family therefore contributes a strictly
positive monomial to $\det G_{F\cup K}$.
Lemma~\ref{thm:PBFminor} gives strict Pfaffian positivity,
which persists under every positive change of the weights.
Applying the argument to each even truncation proves the flag assertion.
\end{proof}

A finite-measure realization of the formula is obtained as follows. Take ordered positive nodes $z_1<\cdots<z_s<y_1<\cdots<y_t$ and let $G$ be the monomial evaluation matrix with rows $1,x,\ldots,x^{m-1}$ at these nodes. With $\mu=\sum_{j=1}^s c_j\delta_{z_j}$, $c_j>0$, and right monomials $1,x,\ldots,x^{s-1}$, the mixed-type block is $M=G_FZ$, where
$Z_{j,b}=c_jz_j^{b-1}$ for $j,b\in\{1,\ldots,s\}$.
Its determinant is positive. Use $\nu=\sum_{u=1}^t t_u\delta_{y_u}$ and the sign kernel for $\mathcal A$. Every maximal minor of $G$ is a positive Vandermonde determinant. Lemma~\ref{thm:PBFminor} therefore proves normality whenever $m=s+2d\le s+t$. This is a finite-support realization of the ordered-integral construction.

Fix left and right step-line bases $(l_n)$ and $(r_n)$ whose leading
mixed-type moment matrices are invertible. Let $u_n=\alpha_n l_n+\spanop\{l_0,\ldots,l_{n-1}\}$, $v_n=\beta_n r_n+\spanop\{r_0,\ldots,r_{n-1}\}$ and $C_\Sigma(u_i,v_j)=\delta_{i,j}$, where the span notation denotes an unspecified linear combination.
Write $[s,m)\coloneq\{s,\ldots,m-1\}$, and let $\tau_{m,s}$ denote
the Pfaffian in the grouped order
$(l_0,\ldots,l_{m-1},r_0,\ldots,r_{s-1})$.
Interval Pfaffians in an orthogonal polynomial basis occur in
Kieburg's construction \cite[Section 3.1]{Kieburg}. The following
reduction applies to the two biorthonormal bases and the given
step-line prefixes, with their leading coefficients recorded explicitly.

\begin{proposition}[Biorthonormal interval reduction]\label{prop:interval}
Suppose $\mathcal B=0$, $m\ge s$ and $m-s$ is even. Put
$A_u\coloneq[\mathcal A(u_i,u_j)]_{i,j\in\NN}$. Then
\begin{equation}\label{eq:interval}
 (-1)^{s(s-1)/2}\tau_{m,s}
 =\left(\prod_{i=0}^{m-1}\alpha_i
          \prod_{j=0}^{s-1}\beta_j\right)^{-1}
   \Pf(A_u)_{[s,m)}.
\end{equation}
Consequently, normality for every admissible pair of these prefixes is
equivalent to nonvanishing of all even interval Pfaffians of $A_u$.
\end{proposition}
\begin{proof}
Let $U_m$ and $V_s$ be the lower triangular coefficient matrices
of the first $m$ left and $s$ right biorthonormal forms. Their
diagonal entries are $\alpha_i$ and $\beta_j$, respectively.
The block diagonal change of basis
$\operatorname{diag}(U_m,V_s)$ multiplies the grouped Pfaffian by $\det U_m\det V_s= \prod_{i=0}^{m-1}\alpha_i \prod_{j=0}^{s-1}\beta_j$. Biorthonormality makes the transformed mixed-type block
$[I_s\ 0]^{\trans}$. In particular, the left vectors
$u_s,\ldots,u_{m-1}$ are already in the kernel of all $s$ mixed-type
conditions. The residual forms of Proposition~\ref{thm:residual} are
therefore exactly these vectors, and its leading cross determinant
is one. Applying Proposition~\ref{thm:residual} in grouped order gives $\left(\prod_{i=0}^{m-1}\alpha_i \prod_{j=0}^{s-1}\beta_j\right)\tau_{m,s} =(-1)^{s(s-1)/2}\operatorname{Pf}(A_u)_{[s,m)}$. Rearrangement proves \eqref{eq:interval}. The leading coefficients
are nonzero, so each admissible prefix is normal if and only if
the corresponding interval Pfaffian is nonzero. This also covers
$m=s$, when the interval Pfaffian equals one.
\end{proof}

\subsection{Normality from moments and recurrence factorizations}\label{subsec:pbf-normality}
Lemma~\ref{thm:PBFminor} gives a Pfaffian identity for a
matrix $G$. Here $G$ consists of the Krylov columns of the shifted
recurrence. Its entries are moments of a contraction of $\Sigma$. This
identifies the algebraic construction with a double integral on the
spectral support, whose kernel is fixed by the shift and the weights.
For geometric weights the kernel sums to the rational function
\eqref{pbf:eq:form}. The step-line normality test uses precisely the
interval Pfaffians of the resulting Gram matrix.

Let $\Sigma$ be a $p\times q$ matrix of finite real measures
with all absolute moments, supported on $\mathcal X\subset\RR$. The
component counts $p$ and $q$ may differ. Its mixed-type pairing is
$C_\Sigma(f,g)\coloneq\int_{\mathcal X} f(x)^{\trans}\dd\Sigma(x)g(x)$.
Suppose that two step-line bases $u=[u_i]_{i\in\NN}$ and
$v=[v_i]_{i\in\NN}$ satisfy $C_\Sigma(u_i,v_j)=\delta_{i,j}$,
$xu=T_{\mathrm{rec}} u$ and $xv=T_{\mathrm{rec}} ^{\trans}v$. Each $u_i$ is a left polynomial
vector and each $v_i$ is a right polynomial vector. The corresponding
changes from the labelled monomial bases are triangular with nonzero
leading coefficients $\alpha_i$ and $\beta_i$, respectively.

Assume that a fixed shift $\mathsf S\coloneq T_{\mathrm{rec}}+\sigma I$
has a positive bidiagonal factorization. Denote its lower and upper bandwidths
by $a,b\ge1$ and write
\begin{equation}\label{pbf:eq:pbf}
 \mathsf S=L_1\cdots L_a D U_b\cdots U_1.
\end{equation}
All products involving finitely many powers are defined row by row,
for bounded and unbounded recurrences alike. The spectral
assumptions are compatible with the bounded and unbounded Favard
constructions \cite{BFM,BFMunbounded} under their initial-condition
hypotheses, and with the step-line normality conditions in \cite{BTP}.

For a left polynomial vector $f$, define
$\mathrm d\lambda_f(x)\coloneq f(x)^{\trans}\mathrm d\Sigma(x)v_0(x)$.
The vector $v_0$ is the first member of the fixed right basis.
This contraction supplies the scalar measures for the internal
form, while the full matrix $\Sigma$ defines the mixed-type pairing.

Take positive weights $w_k>0$ and put
$F_w (r)\coloneq\sum_{k\geq0}w_kr^k$ for $r\geq0$.
Assume the weighted integrability condition
\begin{equation}\label{pbf:eq:Hw}
 \int_{\mathcal X} F_w (|x+\sigma|)\dd|\lambda_{u_i}|(x)<\infty
 \qquad\text{for every }i\in\NN.
\end{equation}
Define $\kappa_w(z,\zeta)\coloneq\sum_{0\leq k<l}w_kw_l
(z^k\zeta^l-z^l\zeta^k)$ and the internal form
\begin{equation}\label{pbf:eq:weightedform}
 \mathcal A_w(f,g)\coloneq
   \iint_{\mathcal X^2}\kappa_w(x+\sigma,y+\sigma)
           \dd\lambda_f(x)\dd\lambda_g(y).
\end{equation}
The sum of the absolute values of the kernel terms is bounded
by $F_w (|z|)F_w (|\zeta|)$. Condition~\eqref{pbf:eq:Hw} therefore defines
an alternating form on all left polynomial vectors, since each
such vector is a finite linear combination of the $u_i$.
The right internal form is zero. Each internal integration uses the first right contraction of the spectral measure.

For finite ordered sets $I,J\subset\NN$, the notation $X_{I,J}$
denotes the submatrix with those rows and columns in increasing
order; $X_I\coloneq X_{I,I}$. An interval $[s,m)$ denotes
$\{s,s+1,\ldots,m-1\}$. Define the matrix
$\mathsf V \coloneq[(\mathsf S ^k)_{i,0}]_{i,k\in\NN}$, whose $k$th column is $\mathsf S ^ke_0$.
The next lemma gives the strict minors needed in the normality proof.
The minor argument is written directly in the bidiagonal parameters;
its general Cauchy--Binet identity also appears in
\cite[Proposition~2.8]{Sokal}.

\begin{lemma}\label{pbf:lem:krylov}
Let $\ell_j\coloneq(L_1)_{j,j-1}$ and $d_j\coloneq D_{j,j}$.
Set $\delta_0\coloneq1$ and
$\delta_i\coloneq\prod_{j=1}^{i}\ell_jd_{j-1}$ for $i\geq1$.
The matrix $\mathsf V$ is totally nonnegative, and every finite principal
minor satisfies $\det\mathsf V_{I,I}\geq\prod_{i\in I}\delta_i>0$.
\end{lemma}
\begin{proof}
Treat the entries of the bidiagonal factors and the diagonal entries
of $D$ as independent positive parameters. A minor of a bidiagonal
factor is zero or a monomial with coefficient one. Cauchy--Binet
applied to \eqref{pbf:eq:pbf} therefore expresses every minor of
$\mathsf S$ as a polynomial with nonnegative coefficients in these
parameters. Each expansion is finite because the factors are banded.

For $N\geq1$, let
$\mathsf V_N\coloneq[e_0,\mathsf S e_0,\ldots,\mathsf S^{N-1}e_0]$.
The matrix $[e_0,\mathsf S]$ has the same positivity property for its
minors. A minor omitting the first column is a minor of $\mathsf S$.
A minor using that column vanishes unless its row set contains zero;
otherwise expansion in the first column leaves a minor of $\mathsf S$
with positive sign.

The assertion is immediate for $\mathsf V_1=e_0$.
For $N\geq2$, the identity
$\mathsf V_N=[e_0,\mathsf S]\diag(1,\mathsf V_{N-1})$
and Cauchy--Binet prove the assertion inductively for all minors of
$\mathsf V_N$. The block diagonal factor introduces only zero minors
or minors of $\mathsf V_{N-1}$, with positive sign.
Only finitely many indices occur in the product, since each column
$\mathsf S^ke_0$ has finite support. Consequently every minor of
$\mathsf V$ is a polynomial with nonnegative coefficients in the
factor parameters.

Set the off-diagonal entries of $L_2,\ldots,L_a$ and
$U_1,\ldots,U_b$ to zero, retaining $L_1$ and $D$.
The resulting matrix is $\mathsf S_0=L_1D$, and each polynomial
minor decreases or stays unchanged under this specialization.
The matrix
$\mathsf V_0\coloneq[(\mathsf S_0^k)_{i,0}]_{i,k\in\NN}$
is upper triangular: multiplication by $\mathsf S_0$ increases a
nonzero coordinate index by at most one. Its diagonal entry with
index $i$ is the product
$\prod_{j=1}^{i}(\mathsf S_0)_{j,j-1}=\delta_i$.
Thus $\det(\mathsf V_0)_{I,I}=\prod_{i\in I}\delta_i$ for every
finite $I$, which gives the required bound for $\mathsf V$.
\end{proof}

The weighted kernel applies the minor formula to the moments of the
spectral data. For the sign matrix $E=[\operatorname{sgn}(j-i)]$, its
unbordered finite form is Okada's identity \cite{Okada1989}, written
explicitly in \cite[Eq.~(2.3)]{Ishikawa1995}. The strict minors above and
the weighted convergence condition give the following normality theorem.

\begin{theorem}[Normality from PBF spectral data]\label{pbf:thm:normality}
Under \eqref{pbf:eq:pbf} and \eqref{pbf:eq:Hw}, let
$A_w\coloneq[\mathcal A_w(u_i,u_j)]_{i,j\in\NN}$.
For every finite set $I\subset\NN$ of even cardinality $2d\geq2$,
\begin{equation}\label{pbf:eq:positive}
 \Pf(A_w)_I
 =\sum_{\substack{J\subset\NN\ \mathrm{finite}\\|J|=2d}}
      \left(\prod_{j\in J}w_j\right)\det \mathsf V _{I,J}
 \geq\prod_{i\in I}w_i\delta_i>0.
\end{equation}
Every prefix pair $(s+2d,s)$, including $d=0$, is normal for
$(\mathcal A_w,0)$. The conclusion holds for bounded and
unbounded recurrences satisfying the stated hypotheses.
\end{theorem}
\begin{proof}
Compatibility with multiplication gives
$\int_{\mathcal X}(x+\sigma)^k\dd\lambda_{u_i}(x)
=C_\Sigma(u_i,(x+\sigma)^kv_0)
=(\mathsf S ^k)_{i,0}=\mathsf V _{i,k}$.
The last equality follows from $xv=T_{\mathrm{rec}} ^{\trans}v$ and
biorthonormality. Only finitely many matrix entries occur in
each power, because $\mathsf S $ is banded.

Condition~\eqref{pbf:eq:Hw} gives
$\sum_k w_k|\mathsf V _{i,k}|\leq
\int_{\mathcal X} F_w (|x+\sigma|)\dd|\lambda_{u_i}|(x)<\infty$.
It also justifies termwise integration in
\eqref{pbf:eq:weightedform}, using the product of the two integrable
majorants.

Thus
$(A_w)_{i,j}=\sum_{k<l}w_kw_l
(\mathsf V _{i,k}\mathsf V _{j,l}-\mathsf V _{i,l}\mathsf V _{j,k})$, with absolute convergence
for every pair of entries. The finite sections of $A_w$ are
therefore limits of the corresponding sums with $k,l<N$.

For a cutoff $N$ large enough to contain $I$, apply
Lemma~\ref{thm:PBFminor} with no fixed columns, row matrix
$G=\mathsf V_{I,[0,N)}$, and weights $t_k=w_k$.
Its skew matrix is the cutoff Gram matrix just obtained, so its
minor expansion is the finite version of \eqref{pbf:eq:positive}.

All its summands are nonnegative by Lemma~\ref{pbf:lem:krylov}.
Entrywise convergence of each finite Gram section implies
convergence of its Pfaffian, since the latter is a polynomial
in its entries. The increasing finite minor sums therefore
converge to the stated expansion. Its summand $J=I$ and
Lemma~\ref{pbf:lem:krylov} give the strict lower bound.

For $m=s+2d$, Proposition~\ref{prop:interval} expresses the grouped
Pfaffian in the labelled monomial bases as
$(-1)^{s(s-1)/2}\tau_{m,s}
=(\prod_{i=0}^{m-1}\alpha_i\prod_{j=0}^{s-1}\beta_j)^{-1}
\Pf(A_w)_{[s,m)}$.
The leading coefficients are nonzero, and the interval Pfaffian is
strictly positive by the expansion just proved. When $m=s$, it is the
empty Pfaffian, equal to one. This proves normality for every stated pair.
\end{proof}

The moment columns satisfy $\mathsf V e_0=e_0$ and
$\mathsf S\mathsf V=\mathsf V\Lambda^{\trans}$. These identities
determine $\mathsf V$ from the recurrence. Thus the shift, weights and
first right contraction specify an integral form on the spectral
support whose interval Pfaffians control the skew extension of the
given mixed-type pairing.

The weighted construction extends beyond PBF spectral data. For the
following statement, let $\Sigma$ be any $p\times q$ matrix of finite
complex measures on a subset of $\CC$, with all absolute moments.
Polynomial spaces and independence are taken over $\CC$; real data are
included by complexification. 
\begin{definition*}[Separating family]
A right polynomial family $\boldsymbol r=[r_j]_{j\in\NN}$
\emph{separates} the left module if
$C_\Sigma(f,r_j)=0$ for every $j\in\NN$ implies $f=0$.
The \emph{left polynomial radical} of $C_\Sigma$ is
$\{f\in\mathcal V_L:C_\Sigma(f,g)=0\text{ for every }g\in\mathcal V_R\}$.
Thus the family of all right labelled monomials is separating
if and only if this radical is zero.
\end{definition*}

Fix a separating family $\boldsymbol r$.
Put $h_j(f)\coloneq C_\Sigma(f,r_j)$ and
$\dd\eta_{f,j}\coloneq f^{\trans}\dd\Sigma\,r_j$.
Call positive weights $a_j$ admissible when
$\sum_j a_j\|\eta_{f,j}\|_{\mathrm{TV}}<\infty$ for every left
polynomial $f$. Such weights always exist under the absolute moment
hypothesis. Indeed, if $l_i$ enumerates the left labelled monomials,
take $a_j=[2^j(1+\sum_{i=0}^j\|\eta_{l_i,j}\|_{\mathrm{TV}})]^{-1}$;
the tail for each fixed $l_i$ is bounded by $\sum_{j\ge i}2^{-j}$.
Define $\mathcal A_w^{\boldsymbol r}(f,g)\coloneq
\sum_{j<k}w_jw_k[h_j(f)h_k(g)-h_k(f)h_j(g)]$.
Each product is a double integral of the corresponding scalar
measures. Admissibility makes their sum absolutely convergent,
so this defines an integral alternating form on the original support.

\begin{theorem}[Existence of simultaneously normal internal forms]
\label{pbf:thm:genericmulti}
Let $\boldsymbol r$ be separating and let $\bar w_j>0$ be admissible.
There is a countable set $E\subset(0,1)$ such that, for
$w_j=\bar w_jt^j$ and every $t\in(0,1)\setminus E$, the forms
$(\mathcal A_w^{\boldsymbol r},0)$ are normal simultaneously at
exactly those admissible multi-index pairs for which the $m\times s$
cross moment matrix has rank $s$.
More generally, the same conclusion holds for
$w_j=\bar w_j\vartheta_j$ on a dense $G_\delta$ subset
$\Theta_*\subset[1,2]^{\NN}$ of full product Lebesgue measure.
Both assertions also hold for any fixed countable collection of
pairs of finite polynomial subspaces of dimensions $m=s+2d$ and $s$.
\end{theorem}

\begin{proof}
Fix one pair with bases $f_0,\ldots,f_{m-1}$ and
$g_0,\ldots,g_{s-1}$ in their induced orders. Set
$M\coloneq[C_\Sigma(f_i,g_j)]$ and $H\coloneq[h_j(f_i)]$.
The rows of $H$ are independent: a linear relation would give a
nonzero left polynomial annihilated by every $h_j$, contradicting
separation. Let $\tau(w)$ be the grouped Pfaffian. The bordered
minor formula gives
\begin{equation}\label{pbf:eq:arbitraryminor}
 (-1)^{s(s-1)/2}\tau(w)
 =\sum_{\substack{K\subset\NN\ \mathrm{finite}\\|K|=2d}}
       \det[\,M\ H_{:,K}\,]\prod_{k\in K}w_k .
\end{equation}
Indeed, $\sum_j\bar w_j|H_{i,j}|<\infty$ for every row.
Expanding the determinants bounds the absolute coefficient sum
by a finite sum of products of these row sums and entries of $M$.
Thus the finite minor formulas pass to the limit, uniformly for
$w_j=\bar w_j\vartheta_j$ on the product cube. The resulting
Pfaffian is continuous in the product topology, and all these
weights remain admissible.

If $\rank M<s$, any nonzero vector in $\ker M$ gives a null vector
of the bordered skew matrix for every $w$. If $\rank M=s$, some
$2d$ columns of $H$ complete $M$ to a basis. Fix their index set
$K$. With the remaining coordinates fixed, the right-hand side of
\eqref{pbf:eq:arbitraryminor} is a polynomial in
$[\vartheta_k]_{k\in K}$. The coefficient of
$\prod_{k\in K}\vartheta_k$ is
$\det[\,M\ H_{:,K}\,]\prod_{k\in K}\bar w_k\ne0$,
independently of the other coordinates, since every term has degree
$2d$. Its zero set has Lebesgue measure zero and contains no open
box. For complex coefficients, at least one of its real and imaginary
parts is a nonzero real polynomial, giving the same conclusion. Fubini gives full product measure for nonvanishing; the same
argument in each basic open cylinder gives density. Continuity
makes the event open. Countability of the pairs and the Baire
property of $[1,2]^{\NN}$ give the common dense $G_\delta$ set
of full measure. When $d=0$, the Pfaffian is
$(-1)^{s(s-1)/2}\det M$.

For $w_j=\bar w_jt^j$, the expansion is absolutely convergent and
holomorphic for $|t|<1$. Suppose $\rank M=s$ and $d>0$.
The columns of $H$ span $\CC^m$, so their images in
$\CC^m/\operatorname{im}M$ span a space of dimension $2d$.
For $i\in\{1,\ldots,2d\}$, let $b_i$ be the least index such
that the projected columns with indices in $\{0,\ldots,b_i\}$
have rank at least $i$. The columns with indices
$K_0\coloneq\{b_1<\cdots<b_{2d}\}$ form a basis of the quotient,
and hence $\det[\,M\ H_{:,K_0}\,]\ne0$.
If $K=\{k_1<\cdots<k_{2d}\}$ has a nonzero completion determinant,
its first $i$ projected columns are independent. Therefore
$k_i\ge b_i$ for every $i\in\{1,\ldots,2d\}$, and
$\sum_{i=1}^{2d}k_i=\sum_{i=1}^{2d}b_i$ holds only for $K=K_0$.
Consequently the coefficient of $t^{\sum_{i=1}^{2d}b_i}$ in
$(-1)^{s(s-1)/2}\tau(w)$ is
$\det[\,M\ H_{:,K_0}\,]\prod_{k\in K_0}\bar w_k\ne0$.
Together with the constant case $d=0$, this proves that each
full-rank pair has only countably many zeros in $(0,1)$.
Their countable union is the stated exceptional set.
These weights are admissible because $0<w_j\le\bar w_j$.

\end{proof}

If $C_\Sigma$ has zero left polynomial radical, all right labelled
monomials form a separating family. This includes every pairing with
complete biorthonormal step-line bases. For $p=q$, it also includes
every density $\dd\Sigma=\varrho(x)\mathbf1_I(x)\dd x$ with
$\varrho=\varrho^{\trans}$ positive definite almost everywhere on a nondegenerate interval $I$. For
$r_{qk+b-1}(x)=(x+\sigma)^ke_b$, with
$b\in\{1,\ldots,q\}$, put $w_{b,k}\coloneq w_{qk+b-1}$.
The construction uses all columns of $\Sigma$ through the matrix
kernel
$(\varkappa_w)_{b,c}(x,y)\coloneq \sum_{k,l\ge0}\operatorname{sgn}(ql+c-qk-b) w_{b,k}w_{c,l}(x+\sigma)^k(y+\sigma)^l, \qquad \varkappa_w(y,x)^{\trans}=-\varkappa_w(x,y)$.
Then $\mathcal A_w^{\boldsymbol r}(f,g)
=\iint f(x)^{\trans}\dd\Sigma(x)\varkappa_w(x,y)
\dd\Sigma(y)^{\trans}g(y)$, with the kernel series integrated
termwise. Admissibility guarantees absolute convergence of these
contracted integrals and defines the kernel almost everywhere for
the corresponding column measures. The separating property is the
only algebraic hypothesis in this construction.

Under the PBF hypotheses, the smaller family
$r_j=(x+\sigma)^jv_0$ is separating by
Lemma~\ref{pbf:lem:krylov}. Admissibility is precisely
\eqref{pbf:eq:Hw}, and its form is
\eqref{pbf:eq:weightedform}. The strict bounds of
Theorem~\ref{pbf:thm:normality} hold with the actual weights $w_j$
for both rescalings in Theorem~\ref{pbf:thm:genericmulti}. For the rescalings in $[1,2]^{\NN}$ they
also hold with $\bar w_j$, since $w_j\ge\bar w_j$.
For an individually prescribed weight sequence,
\eqref{pbf:eq:arbitraryminor} remains the exact normality criterion.

For the labelled monomial family $r_{qk+b-1}(x)=(x+\sigma)^ke_b$,
on a compact support with $|x+\sigma|\le R$ and $R>0$, the
geometric weights $w_j=t^j$ are admissible for $0<t<R^{-1/q}$.
Set $a_t\coloneq t^q$, $z\coloneq x+\sigma$,
$\zeta\coloneq y+\sigma$,
$s_t\coloneq[1,t,\ldots,t^{q-1}]^{\trans}$,
$D_t\coloneq\diag(1,t,\ldots,t^{q-1})$ and
$E_q\coloneq[\operatorname{sgn}(c-b)]_{b,c\in\{1,\ldots,q\}}$.
The terms of different degrees and those of equal degree give,
respectively, the two terms of the rational kernel
\begin{equation}\label{eq:fullrankallcolumnkernel}
 \varkappa_t(x,y)\coloneq
 \frac{a_t(\zeta-z)s_ts_t^{\trans}}
 {(1-a_tz)(1-a_t\zeta)(1-a_t^2z\zeta)}
 +\frac{D_tE_qD_t}{1-a_t^2z\zeta}.
\end{equation}
Indeed, for $k\ne l$ the sign of $q(l-k)+c-b$ is the sign of
$l-k$, while for $k=l$ it is the $(b,c)$ entry of $E_q$.
The series converges uniformly and absolutely because $t^qR<1$.
For a separating family, these kernels satisfy the simultaneous
normality equivalence of Theorem~\ref{pbf:thm:genericmulti} outside
one countable exceptional subset of $(0,R^{-1/q})$.
For each fixed $t_0$ in this interval, take $\bar w_j=t_0^j$ and
apply that theorem with parameter $t/t_0$ on $(0,t_0)$.
A sequence of such $t_0$ increasing to $R^{-1/q}$ covers the
whole interval and preserves countability of the exceptional set.

The Bessel system of mixed type gives a contour realization of this
construction with a matrix density of generic rank $\min\{p,q\}$
\cite{ManasBessel}. Take $r\in\{0,\ldots,p-1\}$ and complex parameters
$a_1,\ldots,a_r$, $b_1,\ldots,b_p$, $\kappa_1,\ldots,\kappa_q$ satisfying
$b_a-b_c\notin\mathbb Z$ for $a\ne c$,
$\kappa_b-\kappa_c\notin\mathbb Z$ for $b\ne c$,
and $a_h-b_a\notin\mathbb Z$ for every $h,a$.
Assume also that $1+\kappa_b+a_h$ and $1+\kappa_b+b_a$ avoid
$\mathbb Z_{\le0}$. These conditions apply simultaneously to every
nonnegative degree below. Define
$\mu_{a,b}(k)\coloneq
\prod_{h=1}^r\Gamma(k+1+\kappa_b+a_h)/
\prod_{c=1}^p\Gamma(k+1+\kappa_b+b_c+\delta_{c,a})$,
$k\in\NN$, and put
$C_{a,b}(z)\coloneq\sum_{k\ge0}\mu_{a,b}(k)z^{-k-1}$ and
$\mathrm d\Sigma_{a,b}(z)\coloneq C_{a,b}(z)\mathrm dz/(2\pi\mathrm i)$
on $\mathbb T\coloneq\{z\in\CC:|z|=1\}$.
The ratio of consecutive coefficients is $\mathrm O(k^{r-p})$ as
$k\to\infty$, so the series converges locally uniformly for $z\ne0$.
Consequently $\Sigma$ is a matrix of finite complex measures and
$\oint_{\mathbb T}z^k\mathrm d\Sigma_{a,b}(z)=\mu_{a,b}(k)$.
For example, $r=0$, $b_a=a/(p+1)$ and
$\kappa_b=(b-1)/(q+1)$ satisfy the assumptions for arbitrary $p,q$.

\begin{proposition}[Bessel forms on the circle]\label{prop:Besselskew}
For these Bessel data, the left polynomial radical is zero. Let
$\boldsymbol n\in\NN^p$ satisfy $|n_a-n_c|\le1$ for all $a,c$,
and let $\boldsymbol m\in\NN^q$ be arbitrary. Then
$\rank M_{\boldsymbol n,\boldsymbol m}
=\min\{|\boldsymbol n|,|\boldsymbol m|\}$.
There is a countable set $E_{\mathrm B}\subset(0,1)$ such that the
single family of integral forms defined by
\eqref{eq:fullrankallcolumnkernel}, with $\sigma=0$, is normal for
every $t\in(0,1)\setminus E_{\mathrm B}$ at all these pairs with
$|\boldsymbol n|=|\boldsymbol m|+2d$, $d\in\NN$.
For arbitrary component multi-indices, the same form is normal
exactly at the admissible pairs of full cross column rank.
\end{proposition}
\begin{proof}
Put $N\coloneq|\boldsymbol n|$. The case $N=0$ is immediate.
For $f_a(z)=\sum_{d=0}^{n_a-1}f_{a,d}z^d$, the rational
reconstruction of \cite{ManasBessel} is the polynomial
$\mathcal P_f(\xi)\coloneq
\sum_{a=1}^p\sum_{d=0}^{n_a-1}f_{a,d}
\prod_{h=1}^r(\xi+a_h)_d
\prod_{c=1}^p(\xi+b_c+d+\delta_{c,a})_{n_c-d-\delta_{c,a}}$.
Here $(u)_k\coloneq\prod_{j=0}^{k-1}(u+j)$ for $k\in\NN$.
The near-diagonal hypothesis makes every length in the last product
nonnegative. Each summand has degree $N-1-(p-r)d$, so
$\deg\mathcal P_f\le N-1$.
Writing $D_{\boldsymbol n}(\xi)\coloneq
\prod_{c=1}^p(\xi+b_c)_{n_c}$ gives the identity
\begin{equation}\label{eq:Besselskewreconstruction}
 \frac{\mathcal P_f(\xi)}{D_{\boldsymbol n}(\xi)}
 =\sum_{a=1}^p\sum_{d=0}^{n_a-1}f_{a,d}
 \frac{\prod_{h=1}^r(\xi+a_h)_d}
 {\prod_{c=1}^p(\xi+b_c)_d(\xi+b_a+d)}.
\end{equation}
If the right-hand side vanishes identically, choose the largest
$d_0$ with a nonzero coefficient and an index $a_0$ for which
$f_{a_0,d_0}\ne0$. Its term is the only one with a pole at
$\xi=-b_{a_0}-d_0$. The residue is nonzero: the numerator factors
are nonzero by $a_h-b_{a_0}\notin\mathbb Z$, the other row strings
are disjoint by $b_c-b_{a_0}\notin\mathbb Z$, and
$(-d_0)_{d_0}=(-1)^{d_0}d_0!\ne0$.
This contradiction proves injectivity. Domain and codomain both
have dimension $N$, so $f\mapsto\mathcal P_f$ is an isomorphism
onto the polynomials of degree at most $N-1$.

For $\ell\in\NN$ and $b\in\{1,\ldots,q\}$, the moment formula and
\eqref{eq:Besselskewreconstruction} give
$C_\Sigma(f,z^\ell e_b)=
\mathcal P_f(1+\kappa_b+\ell)
\prod_{h=1}^r\Gamma(1+\kappa_b+\ell+a_h)/
\prod_{c=1}^p\Gamma(1+\kappa_b+\ell+b_c+n_c)$.
All multiplying factors are finite and nonzero. The nodes
$1+\kappa_b+\ell$, $\ell\in\{0,\ldots,m_b-1\}$, are distinct.
Evaluation at $|\boldsymbol m|$ distinct nodes on this polynomial
space has rank $\min\{N,|\boldsymbol m|\}$, proving the rank assertion.

Every left polynomial vector belongs to a space with diagonal
multi-index. If it annihilates all right labelled monomials, its
reconstruction polynomial vanishes at the infinitely many nodes
$1+\kappa_1+\ell$, hence is zero. Injectivity gives $f=0$.
Thus the labelled right monomials form a separating family.
Compactness of $\mathbb T$ makes the geometric kernel series in
\eqref{eq:fullrankallcolumnkernel} absolutely and uniformly convergent
for $0<t<1$. Theorem~\ref{pbf:thm:genericmulti}, over $\CC$, now gives
the simultaneous normality assertion and the rank criterion.
\end{proof}

The contour density retains the matrix structure of the Bessel system.
Indeed, the coefficient of $z^{-1}$ in $C_{a,b}(z)$ is
$R_b/(1+\kappa_b+b_a)$, where
$R_b\coloneq\prod_h\Gamma(1+\kappa_b+a_h)/
\prod_c\Gamma(1+\kappa_b+b_c)\ne0$.
Every square submatrix of maximal size in this coefficient matrix
has a nonzero Cauchy determinant. The corresponding minor of $C(z)$
is therefore not identically zero, and analyticity near $\mathbb T$
makes its zero set on the circle finite. Hence
$\rank C(z)=\min\{p,q\}$ outside a finite set, as in
\cite{ManasBessel}. Proposition~\ref{prop:Besselskew} uses every right
component of this density in its internal form.

For the density~\eqref{eq:fullrankmeasure}, take $q=2$, $\sigma=0$
and $t=c\in(0,1)$. The right family
$r_{2k}(x)=x^ke_1$, $r_{2k+1}(x)=x^ke_2$ separates left polynomials,
since $C_\Sigma(f,f)\ge\int_0^1(f_1^2+f_2^2)\dd x>0$ for $f\ne0$.
The first-column contraction annihilates $f=[-x,2]^{\trans}$.
Formula~\eqref{eq:fullrankallcolumnkernel} defines the alternating form
$\mathcal A_c(f,g)\coloneq\iint
f(x)^{\trans}\dd\Sigma(x)\varkappa_c(x,y)\dd\Sigma(y)^{\trans}g(y)$,
using both columns of the original measure.

Consider the left multi-index $(2,1)$ and right multi-index $(1,0)$,
with left list $(e_1,e_2,xe_1)$ followed by the right label $e_1$.
For this order put
$h_j\coloneq[C_\Sigma(e_1,r_j),C_\Sigma(e_2,r_j),
C_\Sigma(xe_1,r_j)]^{\trans}$ and $M\coloneq h_0$.
Direct integration gives
$h_{2k}=[2/(k+1),1/(k+2),2/(k+2)]^{\trans}$ and
$h_{2k+1}=[1/(k+2),2/(k+1),1/(k+3)]^{\trans}$, hence
$\det[M,h_1,h_2]=11/18$.
Let $\tau_c^{\mathrm{flag}}$ be the Pfaffian in this left-first order.
It equals $-\tau_{(2,1),(1,0)}$ in the component order
of~\eqref{eq:K}. Formula~\eqref{pbf:eq:arbitraryminor} gives
$\tau_c^{\mathrm{flag}}
=\sum_{1\le i<j}\det[M,h_i,h_j]c^{i+j}
=\frac{11}{18}c^3+R_c$.
Every $h_j$ has entrywise absolute bound $[2,2,1]^{\trans}$,
so determinant expansion with $M=[2,1/2,1]^{\trans}$ gives
$|\det[M,h_i,h_j]|\le18$. Consequently,
$|R_c|\le18c^3\left(\frac{1}{(1-c)(1-c^2)}-1\right), \qquad \tau_{1/100}^{\mathrm{flag}} \ge\frac{6269}{14665200000}>0$.
This explicit kernel therefore gives a normal nonbalanced pair for a
matrix density of pointwise rank two. For all $c\in(0,1)$ outside
one countable exceptional set, the same rational family satisfies
the simultaneous normality equivalence of
Theorem~\ref{pbf:thm:genericmulti}, by the compact-support argument above.

The complete skew datum keeps the two left components coupled under
invertible constant changes of component bases. Put
$\varrho(x)\coloneq\bigl[\begin{smallmatrix}2&x\\x&2\end{smallmatrix}\bigr]$
and $B_c(x,y)\coloneq\varrho(x)\varkappa_c(x,y)\varrho(y)^{\trans}$,
so that $\mathcal A_c(f,g)=\iint_{[0,1]^2}
f(x)^{\trans}B_c(x,y)g(y)\dd x\dd y$.
For $P\in\mathrm{GL}_2(\RR)$, the change $f=P\widetilde f$
transforms this kernel into $P^{\trans}B_cP$, and
$P^{\trans}B_c(x,x)P=c(4-x^2)(\det P)J_2/(1-c^4x^2)$
for $x\in[0,1]$.
A decomposition into two systems with one left component each would
make the pairing of $P e_1a(x)$ with $P e_2b(x)$ zero for every pair
of scalar polynomials $a,b$. All polynomial moments of the continuous
entry $(P^{\trans}B_c(x,y)P)_{1,2}$ would then vanish. Density of
bivariate polynomials in $C([0,1]^2)$ forces that entry to vanish
identically, contradicting this identity. Thus the full skew
datum admits no such decomposition by constant left and right
component changes.

For the pair of multi-indices $(3,0)$ and $(2,1)$, the cross moment
matrix has rank two: its columns for the right labels
$e_1,xe_1,e_2$ satisfy
$C_\Sigma(f,e_2)=\tfrac12C_\Sigma(f,xe_1)$ on the left space.
Its balanced Pfaffian is therefore zero for every $c$.

The finite spectral sections approximate the internal form while
retaining its normality bound. Their error is controlled by the first
power paths that reach the omitted part of the recurrence and return
to the selected rows.

\begin{corollary}[Normal spectral sections and a truncation bound]
\label{pbf:cor:spectraltruncation}
Under the hypotheses of Theorem~\ref{pbf:thm:normality}, let $N$ be
the size of a leading principal section and put
$\mathsf S^{[N]}\coloneq\mathsf S_{[0,N)}$ and
$\mathsf V^{[N]}\coloneq[((\mathsf S^{[N]})^k)_{i,0}]_{i\in[0,N),\,k\in\NN}$.
With $D_w\coloneq\operatorname{diag}[w_k]_{k\in\NN}$ and
$E=[\operatorname{sgn}(l-k)]_{k,l\in\NN}$, define
$A_w^{[N]}\coloneq\mathsf V^{[N]}D_wED_w(\mathsf V^{[N]})^{\trans}$
by its absolutely convergent entry sums.
Fix an even set $I$ of cardinality $2d\ge2$, put $r_I\coloneq\max I$
and $L_I\coloneq\prod_{i\in I}w_i\delta_i$, and take $N>r_I$.
Then
$L_I\le\operatorname{Pf}(A_w^{[N]})_I
\le\operatorname{Pf}(A_w^{[N+1]})_I
\nearrow\operatorname{Pf}(A_w)_I$.
For $K_N\coloneq\lceil N/a\rceil+\lceil(N-r_I)/b\rceil$, set
$R_i\coloneq\sum_{k\ge0}w_k\mathsf V_{i,k}$ and
$R_i^{<K_N}\coloneq\sum_{k<K_N}w_k\mathsf V_{i,k}$. The error satisfies
\begin{equation}\label{pbf:eq:truncationbound}
0\le\operatorname{Pf}(A_w)_I-\operatorname{Pf}(A_w^{[N]})_I
\le\prod_{i\in I}R_i-\prod_{i\in I}R_i^{<K_N}.
\end{equation}
In particular, every admissible interval contained in $[0,N)$ gives a
normal finite skew system. If $w_k=c^k$ and
$\|\mathsf S\|_{\ell^2\to\ell^2}\le R<1/c$, the right-hand side of
\eqref{pbf:eq:truncationbound} is at most
$2d(cR)^{K_N}/(1-cR)^{2d}$.
\end{corollary}
\begin{proof}
The lower factors precede the upper factors in
\eqref{pbf:eq:pbf}. Consequently, taking a leading principal section
commutes with their product: every intermediate index in a lower
product is bounded by its final row, and every intermediate index in
an upper product is bounded by its final column. Thus
$\mathsf S^{[N]}=L_1^{[N]}\cdots L_a^{[N]}D^{[N]}
U_b^{[N]}\cdots U_1^{[N]}$.
Embed this section into the semi-infinite matrix by putting the factor
parameters beyond $[0,N)$ equal to zero, with identity diagonals in
the bidiagonal factors and zero diagonal entries in $D$ beyond the
section. The embedded product is $\mathsf S^{[N]}\oplus0$.

Lemma~\ref{pbf:lem:krylov} expresses every finite Krylov minor as a
polynomial with nonnegative coefficients in these parameters.
Enlarging $N$ restores further positive parameters. Hence
$0\le\det\mathsf V^{[N]}_{I,J}
\le\det\mathsf V^{[N+1]}_{I,J}
\le\det\mathsf V_{I,J}$ for every finite column set $J$ of the
required size. The term $J=I$ retains the same factor lower bound,
since all its $\delta_i$ use parameters within the section.
Moreover, $\mathsf V^{[N]}_{i,k}\le\mathsf V_{i,k}$, so the
weighted sums defining $A_w^{[N]}$ converge absolutely. The Pfaffian
minor formula now proves the asserted monotonicity and the lower bound.

A term of $(\mathsf S^k)_{i,0}$ is a path of $k$ matrix steps from
zero to $i$. Each step raises the index by at most $a$ and lowers it
by at most $b$. A path visiting an index at least $N$ therefore uses
at least $\lceil N/a\rceil$ steps before that visit and at least
$\lceil(N-i)/b\rceil$ steps afterward. It follows that
$\mathsf V^{[N]}_{i,k}=\mathsf V_{i,k}$ for $i\in I$ and $k<K_N$.
In the difference of the two Pfaffian minor sums, all column sets
$J\subset[0,K_N)$ consequently cancel. Every remaining difference is
nonnegative and bounded above by
$(\prod_{j\in J}w_j)\det\mathsf V_{I,J}$.
Bound each determinant by its permanent. Summing these permanents over
the remaining column sets gives the sum over distinct assigned column
indices, with at least one index at least $K_N$. Including assignments
with repetitions bounds this sum by
$\prod_{i\in I}R_i-\prod_{i\in I}R_i^{<K_N}$.
This proves \eqref{pbf:eq:truncationbound}. Its right-hand side tends
to zero by the weighted summability already established.

For geometric weights, every entry of $\mathsf S^k$ is at most $R^k$
in absolute value. Hence $R_i\le(1-cR)^{-1}$ and
$R_i-R_i^{<K_N}\le(cR)^{K_N}/(1-cR)$. Expanding the difference of
products one factor at a time proves the final bound. Interval
normality follows from Proposition~\ref{prop:interval} in the finite
biorthonormal coordinates.
\end{proof}

For $N\ge\max(p,q)$, when the finite sections carry the spectral data
of \cite{BFM}, this is an approximation by finite spectral integrals. If $\theta_j$ and
$P_j$ are the eigenvalues and spectral projectors of $\mathsf S^{[N]}$,
the contracted measures are
$\lambda_i^{[N]}=\sum_j(P_j)_{i,0}\delta_{\theta_j-\sigma}$.
Their shifted moments are $((\mathsf S^{[N]})^k)_{i,0}$, so the same
kernel $\kappa_w$ gives $A_w^{[N]}$. These integrals converge: for the
Perron eigenvalue $\rho_N$, oscillation gives
$((\mathsf S^{[N]})^k)_{0,0}\ge c_N\rho_N^k$ for all sufficiently
large $k$, with $c_N>0$. Summability of the zeroth weighted row then
implies $F_w(\rho_N)<\infty$, covering every eigenvalue of the section.

The positivity theorem also controls finite selections of the
biorthogonal labels. The ordering sign can be written without a
permutation matrix.

\begin{lemma}\label{pbf:cor:selection}
Let $I,J\subset\NN$ be finite increasing sets with $J\subset I$
and $|I|-|J|$ even. Let $\Omega_{I,J}$ be the grouped Gram
matrix of $\{u_i:i\in I\}$ followed by $\{v_j:j\in J\}$.
If $\operatorname{pos}_I(j)$ denotes the position of $j$ in $I$,
starting at zero, then
$\Pf\Omega_{I,J}=(-1)^{\sum_{j\in J}\operatorname{pos}_I(j)}
\Pf(A_w)_{I\setminus J}$, and this Pfaffian is nonzero.
\end{lemma}
\begin{proof}
Move the selected left labels $J$ to the front, preserving the
orders within $J$ and $I\setminus J$. The number of transpositions
is $\sum_{j\in J}\operatorname{pos}_I(j)-|J|(|J|-1)/2$.
Each right label must then pair with its identical left label.
These forced pairs contribute the additional sign
$(-1)^{|J|(|J|-1)/2}$. The remaining Pfaffian is the principal
one on $I\setminus J$, positive by Theorem~\ref{pbf:thm:normality}.
\end{proof}

The selected spaces in Lemma~\ref{pbf:cor:selection} are spans of
biorthogonal forms. Triangular changes of basis identify prefix
spaces with the corresponding labelled monomial spaces; a general
selection is a different subspace. This distinction specifies the
scope of the normality statement in the original component degrees.

The convergence condition can always be met by choosing the
weights from the spectral moments. The following choice also
allows arbitrary polynomial multipliers.

\begin{lemma}\label{pbf:cor:adaptive}
Let $\rho$ be the positive measure
$\mathrm d\rho\coloneq\sum_{a=1}^{p}\sum_{b=1}^{q}
|(v_0)_b|\,\mathrm d|\Sigma_{a,b}|$, and put
$M_j\coloneq\int_{\mathcal X}(1+|x+\sigma|)^j\dd\rho(x)$.
The weights
$w_k\coloneq[2^k k!(1+M_{2k})]^{-1}$ are strictly positive,
$F_w $ is entire, and
$\int_{\mathcal X}(1+|x+\sigma|)^nF_w (|x+\sigma|)\dd\rho(x)<\infty$
for every $n\in\NN$. In particular, \eqref{pbf:eq:Hw} holds.
\end{lemma}
\begin{proof}
The polynomial components of $v_0$ and the absolute moment
hypothesis imply $M_j<\infty$ for every $j$.
Since $w_k\leq 1/(2^k k!)$, the series for $F_w $ is entire.
Put $r=|x+\sigma|$ and fix $n$. For $k\geq n$,
$(1+r)^nr^k\leq(1+r)^{2k}$, so
$w_k\int(1+r)^nr^k\dd\rho\leq1/(2^k k!)$.
The remaining terms form a finite sum of finite moments.
Tonelli's theorem proves the asserted weighted integrability.
Finally, for each $i$ the polynomial entries of $u_i$ give
$\mathrm d|\lambda_{u_i}|\leq C_i(1+r)^{n_i}\mathrm d\rho$
for suitable $C_i,n_i$. This implies \eqref{pbf:eq:Hw}.
\end{proof}

Theorem~\ref{pbf:thm:normality} uses a fixed shift with a PBF.
The spectral construction in \cite{BFMunbounded} also allows shifts
depending on the truncation size. For data satisfying the fixed-shift
hypothesis, Lemma~\ref{pbf:cor:adaptive} gives admissible weights
from the absolute moments alone.

The weighted proof also applies after multiplying both scalar
arguments of the internal kernel by a spectral function. Write
$\phi(z)=\sum_{n\geq0}\phi_nz^n$, with $\phi_0=1$ and $\phi_n\geq0$,
and assume that $\mathsf H _\phi\coloneq[\phi_{r-k}]_{r,k\in\NN}$ is totally
nonnegative, where $\phi_n=0$ for $n<0$. The relevant domain is
\begin{equation}\label{pbf:eq:Hphi}
 \int_{\mathcal X} F_w (|x+\sigma|)\phi(|x+\sigma|)
             \dd|\lambda_{u_i}|(x)<\infty
 \qquad(i\in\NN).
\end{equation}
Here $\phi(r)$ is interpreted as the sum of its nonnegative
series, possibly infinite outside its convergence interval.

\begin{theorem}\label{pbf:thm:flow}
Let $\phi(z)=\sum_{n\ge0}\phi_nz^n$ with $\phi_0=1$, assume its Toeplitz
coefficient matrix $\mathsf H_\phi$ is totally nonnegative, and suppose
\eqref{pbf:eq:Hphi} holds. Denote by $A_w^\phi$ the Gram matrix for
the kernel $\phi(z)\phi(\zeta)\kappa_w(z,\zeta)$. For every finite even set $I$,
$\Pf(A_w^\phi)_I\geq\Pf(A_w)_I>0$.
Products of admissible multipliers preserve these inequalities
whenever the product satisfies \eqref{pbf:eq:Hphi}.
\end{theorem}
\begin{proof}
Define $(\mathsf V _\phi)_{i,k}\coloneq
\int_{\mathcal X}(x+\sigma)^k\phi(x+\sigma)\dd\lambda_{u_i}(x)$.
Because every $w_k$ is positive, \eqref{pbf:eq:Hphi} implies
integrability of $|x+\sigma|^k\phi(|x+\sigma|)$ for each $k$.
Termwise integration therefore gives $\mathsf V _\phi=\mathsf V \mathsf H _\phi$.
It also gives
$\sum_k w_k|(\mathsf V _\phi)_{i,k}|<\infty$.

Apply Cauchy--Binet with a finite intermediate cutoff, then
pass to the entrywise limit. All summands are nonnegative.
For equal-size finite sets $I,J$, the summand with intermediate
set $J$ is $\det \mathsf V _{I,J}$, since $(\mathsf H _\phi)_{J,J}$ is lower
triangular with diagonal one. Thus
$\det(\mathsf V _\phi)_{I,J}\geq\det \mathsf V _{I,J}$.
The absolute weighted bounds justify the Pfaffian minor sum
with $\mathsf V _\phi$ in place of $\mathsf V $. Comparing its summands proves
the theorem. Products correspond to products of the Toeplitz
matrices; the weighted condition provides the required convergence.
\end{proof}

For the uniform probability measure on $[-1,1]$, take $z=1+x$ and
$w_k=c^k$ with $0<c<1/2$. The shifted Legendre matrix $T+I$ has a
positive bidiagonal factorization, since $(1+x)\dd\mu$ has positive
leading Gram determinants and $T$ has positive subdiagonal.
The positive multiplier $\phi(z)=1+z^2/4$ has a Toeplitz minor $-1/4$
on rows $\{1,2\}$ and columns $\{0,1\}$. For the monic polynomials
$f=x$ and $g=x^2-1/3$, the two rows of moments against $\phi$ and
$z\phi$ are $[1/6,19/30]$ and $[1/45,1/15]$. Their determinant is the
coefficient of $c$ in the deformed pairing, so
$\mathcal A_c^\phi(f,g)=-2c/675+\mathrm O(c^2)$ as $c\to0^+$.
For sufficiently small fixed $c>0$ the undeformed pairing is positive by
Theorem~\ref{pbf:thm:normality}. The pairing for
$\phi_u(z)=1+uz^2/4$ depends polynomially on $u$, hence vanishes for
some $u\in(0,1)$. Proposition~\ref{prop:interval} then gives $\tau_{3,1}=0$.

The generating functions of totally positive sequences
\cite{AESW,Edrei} include the finite products
$\phi(z)=\ee^{\gamma z}\prod_{\ell=1}^{M}(1+\xi_\ell z)
\prod_{\ell=1}^{N}(1-\eta_\ell z)^{-1}$,
with $\gamma,\xi_\ell,\eta_\ell\geq0$.
Each direct factor gives a nonnegative lower bidiagonal Toeplitz
matrix. Each inverse factor gives
$[\eta^{r-k}\mathbf1_{r\geq k}]_{r,k\in\NN}$, whose finite
sections factor into elementary nonnegative lower bidiagonals
in descending row order. The exponential factor is the entrywise
limit of $(I+\gamma\Lambda^{\trans}/n)^n$.
This proves total nonnegativity of $\mathsf H _\phi$.

For the weights of Lemma~\ref{pbf:cor:adaptive}, every finite
product of the direct polynomial factors is admissible.
Writing $r=|x+\sigma|$, an exponential factor $\ee^{\gamma z}$ is
admissible in Theorem~\ref{pbf:thm:flow} if and only if
$\int_{\mathcal X} F_w(r)\ee^{\gamma r}\dd|\lambda_{u_i}|(x)<\infty$
for every $i\in\NN$. This is the additional weighted exponential
condition for the adaptive weights as well.
On an unbounded positive support a nontrivial inverse factor
$(1-\eta z)^{-1}$ has a positive real pole, and its nonnegative
series diverges for $z\geq1/\eta$. Such a factor is therefore
outside \eqref{pbf:eq:Hphi} whenever a contracted measure has
unbounded support. The same algebraic multiplier class has
different analytical domains for different spectral data.

Factorial weights give explicit entire kernels. Take
$w_k=c^k/k!$ with $c>0$, so $F_w (r)=\ee^{cr}$.
Condition~\eqref{pbf:eq:Hw} is exponential integrability against
each contracted measure. A sufficient condition in terms of
$\rho$ from Lemma~\ref{pbf:cor:adaptive} is
$\int\ee^{\epsilon|x+\sigma|}\dd\rho<\infty$ for some
$\epsilon>c$; the strict margin absorbs the polynomial entries
of every $u_i$.

For $z,\zeta\geq0$, the kernel can be written as
$\kappa_w(z,\zeta)=\ee^{c(z+\zeta)}
\mathbb E[\operatorname{sgn}(N_{c\zeta}-N_{cz})]$,
where the Poisson variables are independent, with means $cz$ and $c\zeta$.
Thus factorial weights average the sign of two count indices. The geometric specialization in
Section~\ref{subsec:skewcauchy} has a rank-two Stein relation.

Weights $w_k=c^k/(k!)^2$ give
$F_w (r)=I_0(2\sqrt{cr})\leq\ee^{2\sqrt{cr}}$.
They are admissible whenever the latter majorant is integrable
against every $|\lambda_{u_i}|$.
A sufficient condition using the single measure $\rho$ is
$\int\ee^{\epsilon\sqrt{|x+\sigma|}}\dd\rho<\infty$
with $\epsilon>2\sqrt c$. Again the margin absorbs all
polynomial factors. Weights adapted by
Lemma~\ref{pbf:cor:adaptive} apply with all absolute moments alone.

For $\mathrm d\mu(x)=\ee^{-x}\mathrm dx$ on $[0,\infty)$,
the basis $u_i=v_i=(-1)^iL_i$, with $L_i$ the ordinary Laguerre polynomial, gives
$\mathsf V _{i,k}=k!\binom{k}{i}$ and $\delta_i=i!$.
Hence factorial weights with $0<c<1$ give the Pascal entries
$w_k\mathsf V _{i,k}=c^k\binom{k}{i}$ and the explicit bound
$\Pf(A_w)_I\geq c^{\sum_{i\in I}i}$.

\phantomsection\label{ex:full2x3}A rectangular example with two left and three right components is obtained
by taking $L=\Lambda^\trans$ and
$\mathsf S=(I+L)(I+2L)(I+4L)\,2I\,(I+3\Lambda)(I+5\Lambda)$,
with zero spectral shift. The recurrence has three lower and two upper
diagonals. Its first rows are $[2,16,30,0,\ldots]$,
$[14,114,226,30,0,\ldots]$ and $[28,238,534,226,30,0,\ldots]$.
From the fourth row its six nonzero diagonals are
$16,156,478,534,226,30$. The positive bidiagonal factors give
$\|\mathsf S\|_{\ell^2\to\ell^2}\leq
2\cdot3\cdot5\cdot2\cdot4\cdot6=1440$.

Choose the initial matrices
\[
 \nu_* =\begin{bmatrix}1&0&0\\-1&1&0\\1&-3/2&1\end{bmatrix},
 \qquad
 \xi_* =\begin{bmatrix}1&0\\-1/5&1\end{bmatrix}.
\]
The columns of $\nu_*^{-\trans}$ are the first three entries of
$e_0$, $(I+L)e_0$ and $(I+L)(I+2L)e_0/2$.
The rows of $\xi_*^{-1}$ are the first two entries of $e_0^\trans$
and $e_0^\trans(I+5\Lambda)/5$.
These positive multiples of the bidiagonal seeds in
\cite[Theorem~7.11]{BFM} give positive Christoffel weights.
Their signs follow from the oscillatory cyclic transformations, which
preserve the last eigenvector components and hence the signs of the first
components. The bounded spectral construction of
\cite[Theorem~9.1]{BFM} therefore supplies a $2\times3$ matrix of
positive measures $\Sigma$ on $[0,1440]$.
Writing $E_j=[I_j\;0]$, its moments are
\[
 C_k\coloneq\int x^k\dd\Sigma(x)
 =\xi_*^{-1}E_2\mathsf S^kE_3^\trans\nu_*^{-\trans},
 \qquad
 C_0=\begin{bmatrix}1&1&1/2\\1/5&6/5&8/5\end{bmatrix}.
\]
These moments determine the measures uniquely on their compact support,
before the internal alternating form is chosen.

The initial polynomial vectors are $u_0=e_1^L$,
$u_1=[-1/5,1]^\trans$, $v_0=e_1^R$, $v_1=[-1,1,0]^\trans$
and $v_2=[1,-3/2,1]^\trans$.
The recurrences $xu=\mathsf S u$ and $xv=\mathsf S^\trans v$
give, for example, $u_2=[x/30+1/25,-8/15]^\trans$ and
$v_3=[x/16-1,7/4,-7/4]^\trans$.
The spectral theorem gives $C_\Sigma(u_i,v_j)=\delta_{i,j}$.
Their leading coefficients are $\alpha_i=30^{-\lfloor i/2\rfloor}$
and $\beta_i=16^{-\lfloor i/3\rfloor}$, so
$\det M_{(n)}=30^{\sum_{i=0}^{n-1}\lfloor i/2\rfloor}
16^{\sum_{i=0}^{n-1}\lfloor i/3\rfloor}$.

The component coupling can be checked before the invertible seed changes.
Put $B_k=E_2\mathsf S^kE_3^\trans$.
A decomposition by constant changes of bases into independent
$1\times1$ and $1\times2$ blocks would give a nonzero row
$\eta=[a,b]$ for which $\eta B_0=[a,b,0]$ and
$\eta B_1=[2a+14b,16a+114b,30a+226b]$ are proportional.
Their last coordinates require $a=-113b/15$ and $b\ne0$.
The determinant of their first two columns is then
$11314b^2/225\ne0$, excluding that decomposition.
Also $\ker B_0\cap\ker B_1=\{0\}$ and $B_0$ has rank two, so
every component is needed under constant changes of bases.

Finally, take $w_k=c^k$ with $0<c<1/1440$ and
$\dd\lambda_f=f^\trans\dd\Sigma\,e_1^R$.
The kernel $\kappa_c(x,y)=c(y-x)/[(1-cx)(1-cy)(1-c^2xy)]$
defines $\mathcal A_c(f,g)=\iint\kappa_c(x,y)
\dd\lambda_f(x)\dd\lambda_g(y)$ on the spectral support.
Compactness verifies \eqref{pbf:eq:Hw}. Since $\delta_i=2^i$,
Theorem~\ref{pbf:thm:normality} gives
$\Pf[\mathcal A_c(u_i,u_j)]_{i,j\in I}\geq(2c)^{\sum_{i\in I}i}>0$
for every finite even set $I$.
With $\mathcal B=0$, every admissible pair of prefixes of the two
fixed step-lines is therefore normal.

The weights can be exceptional outside these step-lines. Take left
multi-index $(2,1)$ and right multi-index $(0,1,0)$, with left order
$(e_1^L,e_2^L,xe_1^L)$ and right basis $e_2^R$. The cross column is
$M=[1,6/5,18]^{\trans}$. Put
$h_k=[(C_k)_{1,1},(C_k)_{2,1},(C_{k+1})_{1,1}]^{\trans}$ and
$D_{k,l}\coloneq\det[M\ h_k\ h_l]$.
The moments give $D_{0,1}=-840$, $D_{0,2}=-658680$ and
$D_{1,2}=1718400$.
Take $w_1=w_2=1$ and $w_k=\epsilon(2880)^{-k}$ for $k\ge3$.
The absolutely convergent expansion~\eqref{pbf:eq:arbitraryminor}
is $\mathfrak a(\epsilon)+\mathfrak b(\epsilon)w_0$, with
$\mathfrak a(\epsilon)\to1718400$ and
$\mathfrak b(\epsilon)\to-659520$ as $\epsilon\to0$.
For sufficiently small $\epsilon>0$, choose
$w_0=-\mathfrak a(\epsilon)/\mathfrak b(\epsilon)>0$.
These weights satisfy~\eqref{pbf:eq:Hw} and give a zero Pfaffian
despite $\rank M=1$. The step-line bounds remain strictly positive.

The following $1\times2$ systems realize
Theorem~\ref{pbf:thm:normality} with one left and two right components.
Two cyclic products of the recurrence factors supply their measures;
the moment identities below then determine both biorthogonal families. Write $L=\Lambda^\trans$, take
$A=I+L$, $B=(I+2L)D(I+\Lambda)$ and $\mathsf S=AB$, with zero
spectral shift. The choices $D=2I$ and $D_{i,i}=i+1$ give a bounded
and an unbounded recurrence, respectively. Both have two lower
diagonals and one upper diagonal.

For $P\in\{AB,BA\}$, let $m_k(P)\coloneq e_0^\trans P^ke_0$.
These are moment sequences of positive probability measures, obtained
from the finite spectral construction used in \cite[Theorem~7.11 and
Section~9]{BFM}. Indeed, Cauchy--Binet through the bidiagonal factors shows
that $P$ is totally nonnegative and that every principal minor is
positive: the term using the same index set in every factor is
strictly positive. Its first subdiagonal and superdiagonal entries
are positive. Hence every $N\times N$ leading principal section
$P^{[N]}\coloneq P_{[0,N)}$ is oscillatory \cite{GK}.

The diagonal resolvent entry
$e_0^\trans(zI-P^{[N]})^{-1}e_0$ is the quotient of the characteristic
polynomial obtained by deleting the first row and column by that
of $P^{[N]}$. The oscillation theorem \cite{GK} gives strictly interlacing
positive zeros for these monic polynomials. Its partial fraction expansion therefore has
positive poles $\lambda_{j,N}$ and positive residues $c_{j,N}$,
with $\sum_{j=1}^{N}c_{j,N}=1$.
Thus $\mu_{P,N}\coloneq\sum_{j=1}^{N}c_{j,N}\delta_{\lambda_{j,N}}$
is a positive probability measure and
$\int x^k\dd\mu_{P,N}=((P^{[N]})^k)_{0,0}$.
Both products have one upper diagonal, so paths starting at row
zero remain among the first $k+1$ rows during $k$ multiplications.
Consequently this moment equals $m_k(P)$ whenever $N\geq k+1$.

The fixed first moment gives tightness, and Helly's theorem supplies
a weakly convergent subsequence. For $N\geq k+2$, the bound
$\int_{x>R}x^k\dd\mu_{P,N}\leq m_{k+1}(P)/R$ shows that every
moment passes to the limit. This gives probability measures
$\mu_0,\mu_1$ on $[0,\infty)$ with the moments of $AB,BA$,
respectively. The argument applies to both choices of $D$.

For $D=2I$, each product has row sums and column sums at most
$2\cdot3\cdot2\cdot2=24$, by the corresponding bounds for its four
factors. Thus $\|P\|_{\ell^2\to\ell^2}\le
\sqrt{\|P\|_1\|P\|_\infty}\le24$, and
$m_k(P)\le24^k$, and both measures are supported on $[0,24]$.
For $D_{i,i}=i+1$, applying the factors to the vector of ones bounds
the sum of row $i$ by $12(i+1)$ for either product. In a path
starting in row zero the index increases by at most one at each
step, so $m_k(P)\le12^k k!$. Summing the exponential series gives
$\int\ee^{cx}\dd\mu_j<\infty$ for $0<c<1/12$. Thus both moment
problems are determinate in either example. In the second example each
measure has unbounded support. For any $i$ a positive path goes from
zero to $i$ and back. Inserting $n$ loops at $i$ multiplies its weight
by $P_{i,i}^n$, while $P_{i,i}$ tends to infinity with $i$.

Take $\dd\Sigma=[\dd\mu_0,\dd\mu_1]$.
Since $\mathsf S^k A=A(BA)^k$, $Ae_0=e_0+e_1$ and
$e_0^\trans A=e_0^\trans$, one has
$m_k(BA)-m_k(AB)=(\mathsf S^k)_{0,1}$. The first moments are $2,4$
in the bounded case and $1,2$ in the unbounded case. Set $u_0=1$,
$v_0=e_1^R$ and $v_1=e_2^R-e_1^R$. The positive outer diagonals
determine the successive left polynomials from $xu=\mathsf Su$, and
the right vectors from $xv=\mathsf S^\trans v$ in the order
$e_1^R,e_2^R,xe_1^R,xe_2^R,\ldots$. At each step the new leading
coefficient is the preceding leading coefficient divided by the
corresponding outer entry, so both changes of basis are triangular
with positive pivots.

For every polynomial $f$, the two moment identities give
$C_\Sigma(f,v_j)=[f(\mathsf S)]_{0,j}$ for $j\in\{0,1\}$. Suppose
this equality is known through $j+1$. Compute $C_\Sigma(xf,v_j)$
from $C_\Sigma(f,xv_j)$. The only new term is
$\mathsf S_{j+2,j}C_\Sigma(f,v_{j+2})$. Comparing with
$[f(\mathsf S)\mathsf S]_{0,j}$ proves the equality at $j+2$.
The left recurrence gives $e_0^\trans u_i(\mathsf S)=e_i^\trans$
by induction. Thus $C_\Sigma(u_i,v_j)=\delta_{i,j}$ for all $i,j$.

Here $\dd\lambda_f=f\dd\mu_0$. For $D=2I$, $w_i=c^i$ and $0<c<1/24$,
Lemma~\ref{pbf:lem:krylov} gives $\delta_i=2^i$ and
$\Pf(A_w)_I\ge(2c)^{\sum_{i\in I}i}$. For $D_{i,i}=i+1$, take
$w_i=c^i/i!$ and $0<c<1/12$. Choosing $c<c'<1/12$ absorbs
$|u_i(x)|$ into the integrable majorant $\mathrm{const.}\,\ee^{c'x}$
for $|u_i(x)|\ee^{cx}$. Now $\delta_i=i!$ and
$\Pf(A_w)_I\ge c^{\sum_{i\in I}i}$. Both bounds hold for every finite
even $I$, by Theorem~\ref{pbf:thm:normality}.

\subsection{Skew-Cauchy forms and finite-band spectral equations}\label{subsec:skewcauchy}
Geometric weights give a rank-two Stein relation and a quadratic
spectral equation with banded coefficients. The shifted Cauchy kernel
gives a Sylvester relation, generic normality and a banded operator
acting with opposite signs on the two polynomial modules.

Take $w_k=c^k$, bounded $\mathsf S$ on $\ell^2(\NN)$ and compact
spectral support $\mathcal X$. Put
$R\coloneq\max\{\|\mathsf S\|,\max_{x\in\mathcal X}|x+\sigma|\}$ and choose
$c>0$ with $cR<1$. For finite-product multipliers with $\eta_\ell R<1$,
\eqref{pbf:eq:Hphi} holds and
$A_c^\phi=\phi(\mathsf S)A_c\phi(\mathsf S)^{\trans}$,
where $A_c$ denotes $A_w$ with these weights.

The form \eqref{pbf:eq:weightedform} now has the skew-Cauchy kernel
\begin{equation}\label{pbf:eq:form}
 \kappa_c(z,\zeta)\coloneq
 \frac{c(\zeta-z)}{(1-cz)(1-c\zeta)(1-c^2z\zeta)}.
\end{equation}
Indeed, the sum of $c^{k+l}z^k\zeta^l$ over $l>k$ is
$c\zeta/[(1-c\zeta)(1-c^2z\zeta)]$; subtraction of its transpose
gives the formula. With $z_k\coloneq c^k\mathsf S ^ke_0$,
$A_c=\sum_{0\leq k<l}(z_kz_l^{\trans}-z_lz_k^{\trans})$.
The bound $\|z_k\|\leq(c\|\mathsf S \|)^k$ gives trace-norm convergence.
This geometric shift produces the following operator identity.

\begin{proposition}\label{pbf:prop:stein}
Let $r_c\coloneq(I-c\mathsf S )^{-1}e_0$. The matrix $A_c$ is the unique
bounded solution of
\begin{equation}\label{pbf:eq:stein}
 A_c-c^2\mathsf S A_c\mathsf S ^{\trans}=e_0r_c^{\trans}-r_ce_0^{\trans}.
\end{equation}
Its right side has rank two. For
$R_c\coloneq(I+c\mathsf S )(I-c\mathsf S )^{-1}$, the equivalent Cayley relation is
\begin{equation}\label{pbf:eq:cayley}
 R_cA_c+A_cR_c^{\trans}
 =r_c(R_cr_c)^{\trans}-(R_cr_c)r_c^{\trans}.
\end{equation}
\end{proposition}
\begin{proof}
Multiplying the trace-norm series for $A_c$ on the left by $c\mathsf S $ and on the right by $c\mathsf S ^{\trans}$
replaces $z_k,z_l$ by $z_{k+1},z_{l+1}$. Subtraction leaves
exactly the terms with $k=0$. Their sum is
$e_0r_c^{\trans}-r_ce_0^{\trans}$, since
$r_c=\sum_{k\geq0}z_k$. The entry with indices $(0,1)$ is
$(r_c)_1>0$: the term $c\mathsf S _{1,0}$ is positive and all the other
terms are nonnegative. The alternating right side therefore
has rank exactly two.

If two bounded solutions exist, their difference $\mathsf H $ satisfies
$\mathsf H =c^2\mathsf S \mathsf H \mathsf S ^{\trans}$. Its norm obeys
$\|\mathsf H \|\leq c^2\|\mathsf S \|^2\|\mathsf H \|$, and $c\|\mathsf S \|<1$ forces $\mathsf H =0$.

Put $F=(I-c\mathsf S )^{-1}$. Multiplication on the left by $I-c\mathsf S $ and
on the right by $I-c\mathsf S ^{\trans}$ shows that
$R_cA_c+A_cR_c^{\trans}=2F(A_c-c^2\mathsf S A_c\mathsf S ^{\trans})F^{\trans}$.
Substitute \eqref{pbf:eq:stein}, use $Fe_0=r_c$ and
$R_cr_c=2Fr_c-r_c$, and collect the two outer products.
This gives \eqref{pbf:eq:cayley}.
\end{proof}

The substitution $\zeta_c(z)\coloneq(1+cz)/(1-cz)$ gives
$\kappa_c(z,w)=(\zeta_c(w)-\zeta_c(z)) /
[(\zeta_c(w)+\zeta_c(z))(1-cz)(1-cw)]$.
Equation~\eqref{pbf:eq:cayley} is the Bures rank-two relation studied
for scalar moments and B-Toda by Li and Yu \cite{LY}, with alternating
matrix $-A_c$ in their orientation. Here $R_c$ represents rational
multiplication on the left module, while the mixed-type Gram matrix
retains both modules and their cross pairing. The Schur Pfaffian
kernel also relates the Bures measure to the Cauchy two-matrix model
\cite[Section~3]{ForresterKieburg}.

For $A_c(t)\coloneq\ee^{t\mathsf S}A_c\ee^{t\mathsf S^{\trans}}$,
Theorem~\ref{pbf:thm:flow} gives $\Pf A_c(t)_I\geq\Pf(A_c)_I$
for $t\geq0$ and finite even $I$. The rational factors give Christoffel
and inverse Christoffel transformations. When also $\xi_\ell R<1$,
$t_k=\gamma\delta_{k,1}+(-1)^{k+1}\sum_{\ell=1}^{M}\xi_\ell^k/k
+\sum_{\ell=1}^{N}\eta_\ell^k/k$ for $k\geq1$ gives
$\phi(\mathsf S)=\exp(\sum_{k\geq1}t_k\mathsf S^k)$ with bounded inverse.
Congruence by $\diag(\phi(\mathsf S),\phi(\mathsf S)^{-\trans})$
preserves the cross block $I$. These are the common scalar times of
\eqref{eq:flow}, with opposite signs on the two modules and the stated
direct and inverse Miwa increments. The shift contributes reciprocal
scalar rescalings of the modules.

For any admissible finite-product multiplier, put $\mathbf a_\phi\coloneq\phi(\mathsf S)e_0$
and $\mathbf b_\phi\coloneq\phi(\mathsf S)r_c$. Commutation gives
\begin{equation}\label{pbf:eq:deformedstein}
 A_c^\phi-c^2\mathsf S A_c^\phi \mathsf S ^{\trans}
   =\mathbf a_\phi \mathbf b_\phi^{\trans}-\mathbf b_\phi \mathbf a_\phi^{\trans},
 \qquad \mathbf a_\phi=\mathbf b_\phi-c\mathsf S \mathbf b_\phi.
\end{equation}
For $\phi(z)=\ee^{tz}$, the spectral kernel is multiplied by
$\ee^{t(x+y+2\sigma)}$ and
$\partial_t A_c(t)=\mathsf S A_c(t)+A_c(t)\mathsf S ^{\trans}$.
The grouped moment evolution is
$\Omega(t)=\mathcal U_c(t)\Omega(0)\mathcal U_c(t)^{\trans}$,
where $\Omega(0)=[A_c,I;-I,0]$ and
$\mathcal U_c(t)\coloneq\diag(\ee^{t\mathsf S },\ee^{-t\mathsf S ^{\trans}})$.

For $\Gamma(t)\coloneq A_c(t)_-$, write $\varphi^L=(u,\Gamma(t)v)$ and $\varphi^R=(0,v)$. Proposition~\ref{thm:bandedshear}
gives the skew forms, their canonical Gram matrix and
\eqref{eq:shearrec}, with $T=T_{\mathrm{rec}}$ and
$Z(t)=\Gamma(t)T_{\mathrm{rec}}^{\trans}-T_{\mathrm{rec}}\Gamma(t)$.
Moreover, $\partial_t\Gamma(t)=[\mathsf S A_c(t)+A_c(t)\mathsf S ^{\trans}]_-$,
so $\partial_t\mathcal T=[\mathcal G,\mathcal T]$ with
$\mathcal G=[0,\partial_t\Gamma;0,0]$ in grouped notation.
At $t=0$, the triangular correction satisfies $\Gamma(0)_{j,0}=-(A_c)_{0,j}<0$ for every $j\geq1$:
the two-row minor expansion contains the positive term
$c^j\det \mathsf V _{\{0,j\},\{0,j\}}=c^j(\mathsf S ^j)_{j,0}$.
Thus $\Gamma(0)$ has infinitely many nonzero lower diagonals.
The bandwidth of $Z$ depends on cancellation in this commutator.
The Stein sources describe the distant lower entries of $\Gamma$;
a local annihilator gives spectral equations with uniform band bounds.
For this construction take $A=A_c^\phi$, with sources
$\mathbf a,\mathbf b$ from \eqref{pbf:eq:deformedstein}, and put
$b_\ast\coloneq a+b-1$, where $a,b$ are the bandwidths in
\eqref{pbf:eq:pbf}.

The construction needs a finite-difference operator annihilating
three known sequences. A row-finite upper matrix $\mathcal E $ with
upper bandwidth at most three can always be chosen so that
$\mathcal E \mathbf a=\mathcal E \mathbf b=\mathcal E \mathsf S \mathbf a=0$ and every row of $\mathcal E $ is nonzero. Indeed, each
row has four available entries and three homogeneous linear
conditions. When the local $3\times4$ matrix has rank three,
its alternating maximal minors give such a row. At lower
rank a nonzero null vector gives the same construction.

\Needspace{8\baselineskip}
\begin{proposition}[Bandwidth of the skew-Cauchy spectral equation]\label{pbf:thm:pencil}
Let $\Gamma=A_-$ and
$\mathsf H \coloneq\Gamma-c^2\mathsf S \Gamma \mathsf S ^{\trans}$.
Choose $\mathcal E $ as above and define $\mathsf B _0\coloneq \mathcal E \mathsf H $ and
$\mathsf B _1\coloneq \mathcal E \mathsf S \mathsf H $. Then $\mathsf B _0$ has lower bandwidth at most $b_\ast$
and upper bandwidth at most $b_\ast+3$; $\mathsf B _1$ has lower bandwidth
at most $b_\ast+a$ and upper bandwidth at most $b_\ast+b+3$.
For $z=x+\sigma$, the grouped skew forms satisfy
\begin{equation}\label{pbf:eq:quadratic}
 \mathcal E (zI-\mathsf S )(I-c^2z\mathsf S )\varphi^L=(z\mathsf B _0-\mathsf B _1)\varphi^R,
 \qquad z\varphi^R=\mathsf S ^{\trans}\varphi^R.
\end{equation}
All coefficient matrices in this quadratic spectral equation
have finite bandwidth, bounded independently of the row index.
Every row has a nonzero quadratic coefficient.
\end{proposition}
\begin{proof}
Since $A=\Gamma-\Gamma^{\trans}$, the Stein relation gives
$\mathsf H -\mathsf H ^{\trans}=\mathbf a\mathbf b^{\trans}-\mathbf b\mathbf a^{\trans}$.
The matrix $\mathsf H $ has upper bandwidth at most $b_\ast$. To check this,
a nonzero term in $(\mathsf S \Gamma \mathsf S ^{\trans})_{i,j}$ requires
indices $k,l$ with $k\leq i+b$, $l\geq j-a$ and $k>l$.
Hence $j-i\leq a+b-1$.
It follows that, whenever $i-j>b_\ast$,
$\mathsf H _{i,j}=\mathbf a_i\mathbf b_j-\mathbf b_i\mathbf a_j$.

For $i-j>b_\ast$, all entries $\mathsf H _{k,j}$ used in $(\mathcal E \mathsf H )_{i,j}$
have $k\in\{i,i+1,i+2,i+3\}$ and satisfy this identity. Their linear combination vanishes because
$\mathcal E \mathbf a=\mathcal E \mathbf b=0$. The upper bandwidth increases by at most three.
This proves the asserted bands of $\mathsf B _0$.

For $i-j>b_\ast+a$, all indices in $(\mathcal E \mathsf S \mathsf H )_{i,j}$ again lie in
the region where $\mathsf H _{k,j}=\mathbf a_k\mathbf b_j-\mathbf b_k\mathbf a_j$. The resulting entry is
$(\mathcal E \mathsf S \mathbf a)_i\mathbf b_j-(\mathcal E \mathsf S \mathbf b)_i\mathbf a_j$. The first coefficient vanishes by
construction. The source relation $\mathbf a=\mathbf b-c\mathsf S \mathbf b$ gives
$\mathcal E \mathsf S \mathbf b=(\mathcal E \mathbf b-\mathcal E \mathbf a)/c=0$, so the second coefficient also vanishes.
The upper bandwidth is at most $b_\ast+b+3$. This proves the
band statement for $\mathsf B _1$.

Write the grouped forms as $\varphi^L=(u,\Gamma v)$ and $\varphi^R=(0,v)$,
where $zu=\mathsf S u$ and $zv=\mathsf S ^{\trans}v$.
On the left component of $\varphi^L$, the factor $zI-\mathsf S $ in
\eqref{pbf:eq:quadratic} gives zero. On its right component,
$(I-c^2z\mathsf S )\Gamma v=\mathsf H v$, since $zv=\mathsf S ^{\trans}v$.
Applying $\mathcal E (zI-\mathsf S )$ gives $(z\mathcal E \mathsf H -\mathcal E \mathsf S \mathsf H )v$, exactly the right
side of \eqref{pbf:eq:quadratic}. Every operation is row-finite,
so these are identities of polynomial forms.
Finally, the quadratic coefficient is $-c^2\mathcal E \mathsf S $. In row $i$,
let $k$ be the greatest index with $\mathcal E _{i,k}\ne0$. The entry
$(\mathcal E \mathsf S )_{i,k+b}=\mathcal E _{i,k}\mathsf S _{k,k+b}$ is nonzero, since the outer
upper diagonal of $\mathsf S $ is positive. Thus each equation has
nonzero quadratic coefficient.
\end{proof}

A block linearization is $\mathcal P_0Y=z\mathcal P_1Y$, with
$Y\coloneq[z\varphi^L,\varphi^L,\varphi^R]^{\trans}$,
$C_c\coloneq\mathsf B_1-\mathsf B_0\mathsf S^{\trans}$,
$\mathcal P_1\coloneq\diag(c^2\mathcal E\mathsf S,I,I)$ and block rows
$[\mathcal E+c^2\mathcal E\mathsf S^2,-\mathcal E\mathsf S,C_c]$,
$[I,0,0]$, $[0,0,\mathsf S^{\trans}]$ for $\mathcal P_0$.
Interlacing the three sequences makes both matrices banded;
normalization and boundary data specify the polynomial solution.
The multiplication matrix remains \eqref{eq:shearrec}.

For positive exponential time, discrete Frobenius--P\'olya
factorization \cite{Hartman} gives a canonical annihilator.
For a positive sequence $w$, define the upper bidiagonal operator
$(\nabla_w y)_i\coloneq y_{i+1}/w_{i+1}-y_i/w_i$; it annihilates $w$.

\begin{proposition}\label{pbf:prop:annihilatorpbf}
Suppose that the finite-product multiplier has $\gamma>0$.
Put $f\coloneq\mathbf a$, $g\coloneq \mathsf S \mathbf a$ and
$h\coloneq\mathbf b$. The sequences
$\rho\coloneq\nabla_f g$ and
$\theta\coloneq\nabla_\rho\nabla_f h$, as well as $f$, are
strictly positive. The operator
$\mathcal E \coloneq\nabla_\theta\nabla_\rho\nabla_f$ satisfies the
annihilation conditions of Proposition~\ref{pbf:thm:pencil}.
Among annihilators whose $i$th row is supported on $\{i,i+1,i+2,i+3\}$
and whose third superdiagonal is positive, it is unique up to positive
row scaling. The displayed product fixes this row normalization.
For $J_{\pm}\coloneq\diag[(-1)^i]_{i\in\NN}$ it has the
positive bidiagonal factorization
\begin{equation}\label{pbf:eq:annihilatorpbf}
 -J_{\pm}\mathcal E J_{\pm}=P_\theta P_\rho P_f,
 \qquad P_w\coloneq(I+\Lambda)\diag[w_i^{-1}]_{i\in\NN}.
\end{equation}
\end{proposition}
\begin{proof}
Write $\phi(z)=\ee^{\gamma z}\psi(z)$, where $\psi$ is the
product of the remaining factors. Both Toeplitz matrices
$\mathsf H _\gamma\coloneq\ee^{\gamma\Lambda^{\trans}}$ and $\mathsf H _\psi$
are totally nonnegative, and their principal minors are one.
For $I=\{i_0<\cdots<i_{k-1}\}$, the first $k$ columns of
$\mathsf H _\gamma$ satisfy
\begin{equation}\label{pbf:eq:exponentialminor}
 \det(\mathsf H _\gamma)_{I,[0,k)}
 =\gamma^{\sum_{i\in I}i-k(k-1)/2}
   \frac{\prod_{0\leq\alpha<\beta<k}(i_\beta-i_\alpha)}
        {\prod_{i\in I}i!}>0.
\end{equation}
To see this, factor $\gamma^i/i!$ from row $i$ and
$\gamma^{-j}$ from column $j$. The remaining entry is the
falling factorial of $i$ of degree $j$, interpreted as zero
when $j>i$. These are monic polynomials of successive degrees,
so their determinant is the displayed Vandermonde product.

Since $\mathsf V _\phi=\mathsf V \mathsf H _\gamma \mathsf H _\psi$, two applications of
Cauchy--Binet, retaining the intermediate sets $[0,k)$ and $I$,
give
$\det(\mathsf V _\phi)_{I,[0,k)}\geq
\det \mathsf V _{I,I}\det(\mathsf H _\gamma)_{I,[0,k)}>0$.
The sums converge by the same argument as in
Theorem~\ref{pbf:thm:flow}. Taking $k\in\{1,2,3\}$ now supplies
all the required strict inequalities. In fact, $f$ and $g$
are the first two columns of $\mathsf V _\phi$, while
$h=\sum_{k\geq0}c^k(\mathsf V _\phi)_{\cdot,k}$.
Multilinearity in the last column gives, for any three-element
set $I$,
$\det[f,g,h]_I=\sum_{k\geq2}c^k
\det(\mathsf V _\phi)_{I,\{0,1,k\}}>0$.
Here $[f,g,h]_I$ denotes the matrix formed by restricting
these three columns to $I$. The series is absolutely convergent,
and its term with $k=2$ is strictly positive.

The weighted differences can be written as ratios of these
minors. Direct subtraction gives
$\rho_i=\det[f,g]_{\{i,i+1\}}/(f_if_{i+1})>0$ and
$\theta_i=\det[f,g,h]_{\{i,i+1,i+2\}}/
(f_if_{i+1}f_{i+2}\rho_i\rho_{i+1})>0$.
The second formula follows by first dividing the three rows
by their $f$ entries, then subtracting successive rows and
expanding along the first column. Thus all three weighted
differences are defined. They satisfy
$\nabla_f f=0$, $\nabla_f g=\rho$ and
$\nabla_\rho\nabla_f h=\theta$. Applying the next weighted
difference in each case proves $\mathcal E f=\mathcal E g=\mathcal E h=0$. The outer upper
diagonal of their product is nonzero, so every row of $\mathcal E $
is nonzero and its upper bandwidth is three.
The positive minor on $\{i,i+1,i+2\}$ shows that the three local
annihilation conditions have rank three on four coefficients.
Their nullspace is therefore one-dimensional. The third superdiagonal
of the displayed product is positive, and fixing that orientation
makes the row multipliers positive. This proves the uniqueness claim.

Finally, $-J_{\pm}\nabla_wJ_{\pm}=P_w$ by inspection of the
two diagonals. Each $P_w$ has strictly positive diagonal and
superdiagonal. Multiplying the three identities proves
\eqref{pbf:eq:annihilatorpbf}. Positive diagonal factors can be
collected to one side, giving the usual normalization by unit
upper bidiagonal factors and a positive diagonal matrix.
Entrywise analytic dependence follows from the convergent operator
functions and the strictly positive denominators in the formulas for $\theta_i$ and $\rho_i$.
\end{proof}

At $\phi=1$, the source $\mathbf a=e_0$ gives an explicit
bidiagonal annihilator and a symmetric banded coefficient.

\begin{proposition}\label{pbf:prop:initialpencil}
Define $\mathsf B \coloneq\Gamma-c^2\mathsf S \Gamma \mathsf S ^{\trans}+r_c e_0^{\trans}$.
Then $\mathsf B $ is symmetric with bandwidth at most $b_\ast=a+b-1$.
Define the upper bidiagonal matrix $F_c$ by
$(F_c)_{i,i}=(r_c)_{i+1}$ and $(F_c)_{i,i+1}=-(r_c)_i$.
The initial forms satisfy
\begin{equation}\label{pbf:eq:initialpencil}
 F_c(zI-\mathsf S )(I-c^2z\mathsf S )\varphi^L
 =\left[F_c(zI-\mathsf S )\mathsf B -\frac{(r_c)_1}{c}E_{0,0}\right]\varphi^R.
\end{equation}
Here $E_{0,0}=e_0e_0^{\trans}$.
\end{proposition}
\begin{proof}
The identity $\mathsf H -\mathsf H ^{\trans}=e_0r_c^{\trans}-r_ce_0^{\trans}$
shows that $\mathsf B =\mathsf H +r_ce_0^{\trans}$ is symmetric.
The added term lies in column zero, so it preserves the
upper bandwidth $b_\ast$ of $\mathsf H $. Symmetry gives the same lower
bandwidth.

By construction $F_cr_c=0$ and $F_ce_0=(r_c)_1e_0$.
The resolvent equation gives $\mathsf S r_c=(r_c-e_0)/c$.
As in the preceding proof,
$(zI-\mathsf S )(I-c^2z\mathsf S )\varphi^L$ has zero left component and right
component $(zI-\mathsf S )\mathsf H v$. Substitute $\mathsf H =\mathsf B -r_ce_0^{\trans}$.
The source term after multiplication by $F_c$ is
$-F_c(zI-\mathsf S )r_c\,v_0=-((r_c)_1/c)e_0v_0$,
which proves \eqref{pbf:eq:initialpencil}.
\end{proof}

Since $\partial_t\mathbf a=\mathsf S\mathbf a$ and
$\partial_t\mathbf b=\mathsf S\mathbf b$, Proposition~\ref{pbf:thm:pencil}
gives finite-band spectral relations for the moment and Lax equations
at every $t\geq0$ and after every multiplier in Theorem~\ref{pbf:thm:flow}.
For $t>0$, Proposition~\ref{pbf:prop:annihilatorpbf} gives an analytic
$\mathcal E$ with \eqref{pbf:eq:annihilatorpbf}; at $t=0$,
Proposition~\ref{pbf:prop:initialpencil} gives the bidiagonal formula.

For the bounded $1\times2$ system of Section~\ref{subsec:pbf-normality},
$D=2I$ and $\mathsf S=(I+\Lambda^\trans)(I+2\Lambda^\trans)(2I)(I+\Lambda)$.
The row and column bounds are $24$ and the support lies in $[0,24]$,
so $R\le24$ and $0<c<1/24$ gives the Stein contraction.
Direct multiplication gives
$\det \mathsf V _{[0,2),[0,2)}=6$,
$\det \mathsf V _{[1,3),[1,3)}=328$ and
$\det \mathsf V _{[0,4),[0,4)}=168640$. In particular,
$\Pf(A_c)_{[0,2)}\geq6c$,
$\Pf(A_c)_{[1,3)}\geq328c^3$ and
$\Pf(A_c)_{[0,4)}\geq168640c^6$.
Each bound retains the term with equal row and column sets in the semi-infinite minor expansion.

The signed resolvent imposes a further restriction. For a finite PBF
matrix with a second upper diagonal,
$[J_{\pm}(I+\eta\mathsf S )^{-1}J_{\pm}]_{i,i+2}
=-\eta\mathsf S _{i,i+2}+\mathrm O(\eta^2)$ as $\eta\to0^+$,
so this resolvent has a negative entry for small positive $\eta$.
The same argument applies to a second lower diagonal.

Finite-dimensional totally nonnegative matrix semigroups likewise have
tridiagonal generators \cite{Schwarz}. For general banded $\mathsf S$,
Theorem~\ref{pbf:thm:flow} obtains positivity from the totally nonnegative
Toeplitz coefficient matrix acting on the Krylov columns.

If $\kappa_w$ is defined on the whole positive half-line, then
$\kappa_w(0,y)=w_0[F_w(y)-w_0]\geq w_0w_1y$ for $y\geq0$,
so it is unbounded. The normalized kernel
$\kappa_w(z,\zeta)/[F_w(z)F_w(\zeta)]$ is bounded by one for
$z,\zeta\geq0$, but replaces the Krylov moments by
$\int z^k/F_w(z)\dd\lambda_{u_i}$, whose total nonnegativity
requires a separate argument. This growth restriction applies to
the positive-power construction.

The Cauchy kernel gives a realization on unbounded nonnegative spectral
support. Its scalar partial-skew polynomials enter Chang's inverse
formulas for the dual cubic string \cite[Theorems~5.10 and~5.13]{Chang2022},
whose positive inverse map was obtained by Hone, Lundmark and Szmigielski
\cite[Theorem~7.2]{HLS}. Chang and Szmigielski also solve a two-component
Novikov inverse problem by tensor Hermite--Pad\'e approximation
\cite{ChangSzmigielski2025}. Here BFM supplies the rectangular positive
measure and the banded recurrence \cite{BFM,BFMunbounded}; the Cauchy
form gives generic normality and a finite-band multiplication problem
with opposite signs on those data.

Assume that the fixed PBF shift satisfies
$\mathcal X+\sigma\subset[0,\infty)$ and that each
$\lambda_{u_i}$ has all absolute moments. For $\rho>0$ put
$\kappa_\rho^{\mathrm C}(z,\zeta)\coloneq
(\zeta-z)/(2\rho+z+\zeta)$ and define
\begin{equation}\label{chang:eq:cauchyform}
 \mathcal A_\rho^{\mathrm C}(f,g)\coloneq
 \iint_{\mathcal X^2}\kappa_\rho^{\mathrm C}(x+\sigma,y+\sigma)
       \dd\lambda_f(x)\dd\lambda_g(y).
\end{equation}
The kernel has absolute value at most one. Thus this form is defined
for every pair of left polynomial vectors. Write
$A_\rho\coloneq[\mathcal A_\rho^{\mathrm C}(u_i,u_j)]_{i,j\in\NN}$.

\begin{theorem}[Shifted Cauchy realization]\label{chang:thm:cauchy}
Under these assumptions, there is a countable set
$\mathcal E\subset(0,\infty)$ such that, for every
$\rho\in(0,\infty)\setminus\mathcal E$, the forms
$(\mathcal A_\rho^{\mathrm C},0)$ are normal at an admissible
multi-index pair $(\boldsymbol n,\boldsymbol m)$ if and only if
$\rank M_{\boldsymbol n,\boldsymbol m}=|\boldsymbol m|$.
For the same $\rho$, one has $\Pf(A_\rho)_I\ne0$ for every finite
even set $I\subset\NN$. In particular, every admissible pair on the
fixed step-line is normal. The Gram matrix satisfies, entrywise,
\begin{equation}\label{chang:eq:sylvester}
 (\mathsf S+\rho I)A_\rho+A_\rho(\mathsf S^{\trans}+\rho I)
 =e_0(\mathsf S e_0)^{\trans}-(\mathsf S e_0)e_0^{\trans}.
\end{equation}
If $\mathsf S$ is bounded and $\mathcal X$ is compact, then for
$\rho>R$ this is the unique bounded solution, and it is trace class;
here $R\coloneq\max\{\|\mathsf S\|,\sup_{x\in\mathcal X}|x+\sigma|\}$.
\end{theorem}
\begin{proof}
For $\operatorname{Re}\rho>0$ the kernel is holomorphic and bounded
in absolute value by one. Integration against finite-variation
product measures therefore gives holomorphic Gram entries.
Their Pfaffians will be studied on arbitrary finite-dimensional
left polynomial subspaces.

Fix independent left polynomial vectors
$F_0,\ldots,F_{2d-1}$, with $d\ge1$, and put
$(\mathsf V_F)_{i,k}\coloneq
\int_{\mathcal X}(x+\sigma)^k\dd\lambda_{F_i}(x)$.
Since $(u_i)$ is a polynomial basis, there are a finite index set
$I$ and a matrix $C_F$ of row rank $2d$ such that $F=C_Fu_I$.
The contraction moment identity gives
$\mathsf V_F=C_F\mathsf V_{I,*}$.
Lemma~\ref{pbf:lem:krylov} makes $\mathsf V_{I,I}$ invertible,
so $(\mathsf V_F)_{*,I}=C_F\mathsf V_{I,I}$ has row rank $2d$.
Thus the moments against the first right form separate every
finite independent family of left polynomial vectors.

Set $\theta\coloneq(2\rho)^{-1}$ and, for $k+l>0$, put
$C_{k,l}\coloneq(l-k)(k+l-1)!/(k!l!)$, with $C_{0,0}=0$.
For $f_k(t)\coloneq t^k/k!$, these coefficients satisfy
$C_{k,l}=\int_0^\infty(f_kf_l'-f_k'f_l)(t)\ee^{-t}\dd t$.
Every finite even principal Pfaffian $\Pf C_K$ is positive.
Indeed, confluent de Bruijn integration \cite{deBruijn} expresses
it as the integral over positive ordered nodes of the determinant
whose paired columns are $[f_k(t_j)]_{k\in K}$ and
$[f_k'(t_j)]_{k\in K}$, in that order.
The generalized Vandermonde determinant is the ordinary Vandermonde
times a Schur polynomial with nonnegative coefficients and positive
value at positive arguments. Dividing by the within-pair differences
and taking the confluent limit gives a strictly positive determinant
at distinct positive nodes. Its integral is therefore positive.

For any integer $N\ge1$, the finite geometric expansion of
$\theta(\zeta-z)/(1+\theta(z+\zeta))$ has terms of total degree
at most $N$ with coefficients
$(-1)^{k+l-1}C_{k,l}\theta^{k+l}z^k\zeta^l$.
For $z,\zeta\ge0$, the remainder is bounded by
$\theta^{N+1}(z+\zeta)^{N+1}$.
All absolute moments exist, so integration gives the entrywise
asymptotic expansion
$A_{\rho,F}\sim-\mathsf V_FD_\theta C D_\theta\mathsf V_F^{\trans}$,
where $A_{\rho,F}\coloneq
[\mathcal A_\rho^{\mathrm C}(F_i,F_j)]_{i,j\in\{0,\ldots,2d-1\}}$
and $D_\theta\coloneq\diag[(-\theta)^k]_{k\in\NN}$.
Each coefficient involves only finitely many moments.

Scan the columns of $\mathsf V_F$ in increasing order, retaining a
column whenever it increases their rank. The resulting basis is
$G=\{g_1<\cdots<g_{2d}\}$.
For any other independent column set
$K=\{k_1<\cdots<k_{2d}\}$, the first $k_j+1$ columns have rank
at least $j$, and hence $g_j\le k_j$ for every
$j\in\{1,\ldots,2d\}$.
Consequently $\sum K\ge\sum G$, with equality only when $K=G$.
The finite Pfaffian minor formula gives the contribution
$(-1)^{d+\sum K}\det(\mathsf V_F)_{*,K}\Pf C_K$
at degree $\sum K$. Writing $m_F\coloneq\sum G$, it follows that
$\Pf A_{\rho,F}=(-1)^{d+m_F}
\det(\mathsf V_F)_{*,G}\Pf C_G(2\rho)^{-m_F}
+\mathrm O(\rho^{-m_F-1})$ as $\rho\to\infty$.
Its leading coefficient is nonzero.
This calculation uses only the entry expansion through degree $m_F$:
truncate the columns at $m_F$, apply the finite minor formula, and
take the indicated coefficient. The Pfaffian is a polynomial in
finitely many entries, so the entrywise remainder does not change
that coefficient. The argument therefore applies also when the
infinite moment series diverges.

Consider an admissible multi-index pair, and write
$m\coloneq|\boldsymbol n|$, $s\coloneq|\boldsymbol m|$ and
$M\coloneq M_{\boldsymbol n,\boldsymbol m}$.
If $\rank M=s$, choose a basis $F$ of the residual left space
$\{f\in L_{\boldsymbol n}:C_\Sigma(f,g)=0
\text{ for every }g\in R_{\boldsymbol m}\}$.
Its dimension is $m-s=2d$.
When $d>0$, the preceding argument makes its Cauchy Pfaffian a
nonzero holomorphic function of $\rho$; when $d=0$, that Pfaffian
equals one.
Lemma~\ref{prop:kernel} identifies normality with nondegeneracy of
this residual alternating form. Changing its basis multiplies
the Pfaffian by a nonzero determinant. Thus the pair is normal
outside a discrete set of positive $\rho$.
If $\rank M<s$, a nonzero vector $c\in\ker M$ gives the null
vector $[0,c]^{\trans}$ of the full Gram matrix for every $\rho$.

Choose one residual basis for each full-rank admissible multi-index
pair and include also the families $(u_i)_{i\in I}$ for every
finite nonempty even set $I$.
This is a countable collection of fixed independent families.
Each associated Pfaffian is a nonzero holomorphic function, so its
positive real zeros form a discrete set. Their union is the
required countable set $\mathcal E$ and proves both nonvanishing
assertions simultaneously. The empty Pfaffian equals one.
The assumed biorthonormal step-line bases give full column rank
for each of their admissible cross blocks, proving the particular
step-line assertion.

Multiplication by $\mathsf S$ represents multiplication by
$x+\sigma$ in the contraction moments. Since
$(2\rho+z+\zeta)\kappa_\rho^{\mathrm C}(z,\zeta)=\zeta-z$,
integration proves \eqref{chang:eq:sylvester}.
The products are finite in each entry because $\mathsf S$ is banded.
For bounded $\mathsf S$ and $\rho>R$, let
$\mathsf D\coloneq e_0(\mathsf S e_0)^{\trans}
-(\mathsf S e_0)e_0^{\trans}$.
The integral
$\int_0^\infty\ee^{-t(\mathsf S+\rho I)}\mathsf D
\ee^{-t(\mathsf S^{\trans}+\rho I)}\dd t$
converges in trace norm and solves the Sylvester equation.
The operator $2\rho\operatorname{Id}+L_{\mathsf S}
+R_{\mathsf S^{\trans}}$ is invertible by a Neumann series,
because $\|L_{\mathsf S}+R_{\mathsf S^{\trans}}\|
\le2\|\mathsf S\|<2\rho$; here $L$ and $R$ denote left and right
multiplication on bounded operators.
This operator solution equals the spectral Gram matrix.
The moment expansion is now absolutely convergent: the rank-one
matrix $\mathsf S^ke_0(\mathsf S^le_0)^{\trans}$ has trace norm
at most $\|\mathsf S\|^{k+l}$, and $|C_{k,l}|\le2^{k+l}$.
Together with compact support and $\rho>R$, these bounds justify
both termwise moment integration and convergence in trace norm,
identifying the Gram matrix with the unique bounded solution.
\end{proof}

The two $1\times2$ spectral realizations above satisfy the support
and moment hypotheses. In each example, one generic choice of
$\rho$ gives normality at every admissible multi-index pair whose
cross moment block has full column rank, including every pair on
the fixed step-line.

The same construction can use every right component. Suppose that
$v_0,\ldots,v_{q-1}$ form the constant right basis and put
$R_0\coloneq[v_0\ \cdots\ v_{q-1}]$.
For $\eps>0$ define
$C_\eps\coloneq R_0\diag(1,\eps,\ldots,\eps^{q-1})R_0^{\trans}$
and $H_\eps\coloneq\sum_{b=0}^{q-1}\eps^b e_be_b^{\trans}$.
The first matrix is positive definite and weights all right
components; the second acts on the coefficient sequences.

\begin{corollary}\label{chang:cor:allcolumns}
Fix $\rho\in(0,\infty)\setminus\mathcal E$. For all $\eps>0$
outside a countable set, the form
$\mathcal A_{\rho,\eps}^{\mathrm C}(f,g)\coloneq
\iint\kappa_\rho^{\mathrm C}(x+\sigma,y+\sigma)
f(x)^{\trans}\dd\Sigma(x)C_\eps\dd\Sigma(y)^{\trans}g(y)$,
together with $\mathcal B=0$, is normal at an admissible
multi-index pair if and only if its cross moment block has full
column rank. For the same $\eps$, its Gram matrix in the basis
$(u_i)$ has every even principal Pfaffian nonzero.
This matrix solves
$(\mathsf S+\rho I)A+A(\mathsf S^{\trans}+\rho I)
=H_\eps\mathsf S^{\trans}-\mathsf S H_\eps$, with source rank at
most $2q$. Under the bounded hypotheses and $\rho>R$, it is the
unique bounded solution and is trace class.
\end{corollary}
\begin{proof}
Put $\dd\lambda_f^{(b)}\coloneq f^{\trans}\dd\Sigma v_b$.
The form is the sum, with coefficients $\eps^b$, of the Cauchy
forms obtained from these $q$ contractions. The entrywise absolute
moments of $\Sigma$ give all absolute moments of each contraction,
and $\int(x+\sigma)^k\dd\lambda_{u_i}^{(b)}(x)
=(\mathsf S^k)_{i,b}$.
For every independent family in the countable collection used in
Theorem~\ref{chang:thm:cauchy}, its Gram Pfaffian is a polynomial
in $\eps$ whose constant coefficient is the nonzero Pfaffian of
$\mathcal A_\rho^{\mathrm C}$ on that family. Each has finitely many
zeros. Excluding their countable union preserves all the residual
and principal Pfaffians simultaneously. Lemma~\ref{prop:kernel}
gives normality for the full-rank pairs; a right null vector of
the cross block gives degeneracy for every $\eps$ when the rank
is deficient.
Summing the component Sylvester identities gives the stated source.
Its rank is at most $2\rank H_\eps=2q$, and the bounded operator
argument in the theorem applies to this finite-rank source.
\end{proof}

The Jacobi application of the Cauchy construction covers the whole
positive region of the prescribed cyclic Christoffel factorization.
The moment factorization proved in \cite[Proposition~5.4,
Lemma~5.5 and Theorem~5.2]{MJacobiPBF} supplies the rank condition
for arbitrary component multi-indices.
For the data \eqref{eq:JacobiSkewData}, let $r$ be the largest
integer such that $b_1,\ldots,b_r$ all occur in the $a$-list.
Delete these entries from that list, preserving order, and write the
remaining list as $\widehat a_1<\cdots<\widehat a_\ell$, with
$\ell=p-r$. Assume
$a_p<b_1+1$ and, when $\ell\ge2$,
$\widehat a_{\ell-1}<b_{r+1}$.
These are the hypotheses for positivity of the prescribed chain,
including its permitted Gamma cancellations.

\begin{corollary}[Jacobi data and the Cauchy form]\label{cor:JacobiCauchy}
For every fixed Jacobi parameter vector satisfying these hypotheses,
there is a countable set $\mathcal E_{\mathrm J}\subset(0,\infty)$
such that the Cauchy form \eqref{chang:eq:cauchyform}, with
$\sigma=0$ and $\mathcal B=0$, is normal at every admissible
pair of component multi-indices for every
$\rho\in(0,\infty)\setminus\mathcal E_{\mathrm J}$.
The underlying recurrence admits a positive factorization with
$q$ lower and $p$ upper bidiagonal factors.
\end{corollary}
\begin{proof}
Order the left and right labelled monomials by degree, followed
by component, and denote their full moment matrix by $\mathscr M$.
The Jacobi construction in \cite{MJacobiPBF} gives
$\mathscr M=\mathcal C\mathcal G$, where
$\mathcal C=\diag(C,C,\ldots)$, the finite lower triangular
matrix $C$ is totally nonnegative with positive diagonal, and
$\mathcal G$ is strictly totally positive. These properties
hold under the preceding initial-parameter reduction, with every
removable Gamma factor canceled before evaluation.
For arbitrary finite ordered index sets $I,J$ of the same size,
Cauchy--Binet gives
$\det\mathscr M[I,J]=
\sum_K\det\mathcal C[I,K]\det\mathcal G[K,J]>0$.
The sum is finite since $\mathcal C$ has finite diagonal blocks.
Every term is nonnegative, and the term $K=I$ is positive because
$\mathcal C[I,I]$ is lower triangular with positive diagonal.

Every component multi-index selects a finite set of labels from
this ordering. If $|\boldsymbol n|\ge|\boldsymbol m|$, any
$|\boldsymbol m|$ selected left labels therefore give a nonzero
square minor of $M_{\boldsymbol n,\boldsymbol m}$.
Thus $\rank M_{\boldsymbol n,\boldsymbol m}=|\boldsymbol m|$
for every admissible pair. The component ordering in \eqref{eq:K}
only permutes its rows and columns and preserves this rank.

The same Jacobi result provides the positive bidiagonal
factorization of the recurrence. Positive diagonal normalization
gives biorthonormal bases and preserves that factorization.
The support is contained in $[0,1]$, and all absolute moments
exist. Theorem~\ref{chang:thm:cauchy} therefore applies with
$\sigma=0$ and the rank condition just proved. Its common
exceptional set gives the simultaneous assertion.
The first right biorthonormal polynomial is a nonzero constant
multiple of $e_1^R$; using $e_1^R$ in the contraction only rescales
the internal form by a nonzero constant and preserves normality.
\end{proof}

The all-index conclusion here uses the strict total positivity
of the Jacobi moment matrix, in addition to the recurrence
factorization. Corollary~\ref{cor:JacobiSign} gives, within this
parameter region, a fixed sign form with the stated orientation
at every admissible pair.

Finite PBF sections also give an exact expression for the full
Pfaffian, including its odd-dimensional border. This identity
separates the positive spectral normalization from the possible
zeros of Pfaffians with other index selections. The notation $A_{\rho,N}$
refers to the solution of the finite Sylvester equation.

\begin{proposition}\label{chang:prop:finite}
Let $\mathsf S_N$ be an $N\times N$ matrix with a positive
bidiagonal factorization as in \eqref{pbf:eq:pbf}, and let
$0<\zeta_1<\cdots<\zeta_N$ be its eigenvalues.
Let $A_{\rho,N}$ solve \eqref{chang:eq:sylvester} with
$\mathsf S_N$ in place of $\mathsf S$, and set
$\mathsf V_N\coloneq[e_0,\mathsf S_Ne_0,\ldots,
\mathsf S_N^{N-1}e_0]$.
For every $\rho\ge0$, the positive quantity
$\det\mathsf V_N/\prod_{i<j}(\zeta_i+\zeta_j+2\rho)$ equals
$\Pf A_{\rho,N}$ when $N$ is even, and equals
$\Pf\bigl[\begin{smallmatrix}0&e_0^{\trans}\\-e_0&A_{\rho,N}
\end{smallmatrix}\bigr]$ when $N$ is odd.
\end{proposition}
\begin{proof}
The PBF gives an oscillatory matrix with distinct positive
eigenvalues \cite{GK}, and the finite form of
Lemma~\ref{pbf:lem:krylov} gives $\det\mathsf V_N>0$.
Write $\mathsf S_N=P\diag(\zeta_1,\ldots,\zeta_N)P^{-1}$
and $c\coloneq P^{-1}e_0$. In this basis the Sylvester equation
has the unique solution with entries
$\widetilde A_{i,j}=c_ic_j(\zeta_j-\zeta_i)/
(\zeta_i+\zeta_j+2\rho)$.
Schur's Pfaffian identity gives the numerator
$\det P\prod_i c_i\prod_{i<j}(\zeta_j-\zeta_i)$,
which equals $\det\mathsf V_N$.
For odd $N$, its singly bordered version gives the same expression
when the border is placed first. This version follows as well by
adjoining a spectral variable tending to zero to the positive
variables $\zeta_i+\rho$ in Schur's identity.
All denominator factors are positive, proving both formulas.
\end{proof}

The shifted-Cauchy form also gives a finite-band multiplication problem
with opposite signs on the two modules. Its Sylvester equation controls
this bandwidth even when the triangular skew field has infinitely many
lower diagonals, and determines the bounded triangular coupling for a
fixed recurrence.

\begin{proposition}[Signed multiplication and recovery of the coupling]
\label{chang:prop:signed}
Let $\mathsf S=T_{\mathrm{rec}}+\sigma I$ have lower and upper bandwidths
$a,b\ge1$, put $h\coloneq\max(a,b)$ and
$\mathsf H_\rho\coloneq\mathsf S+\rho I$, and let $A_\rho$ be the
shifted-Cauchy Gram matrix. Thus
$\mathsf H_\rho A_\rho+A_\rho\mathsf H_\rho^{\trans}
=\mathsf R$, where
$\mathsf R\coloneq e_0(\mathsf Se_0)^{\trans}
-(\mathsf Se_0)e_0^{\trans}$.
Set $\Gamma\coloneq(A_\rho)_-$ and
$Y\coloneq\mathsf H_\rho\Gamma+\Gamma\mathsf H_\rho^{\trans}$.
Then $Y$ has lower bandwidth at most $\max(a,b-1)$ and upper
bandwidth at most $h-1$. On the normalized skew forms, the operator
$\mathcal X_-(f,g)\coloneq((x+\sigma+\rho)f,-(x+\sigma+\rho)g)$ has grouped
recurrence
\begin{equation}\label{chang:eq:signedrecurrence}
 \mathcal T_-\coloneq
 \begin{bmatrix}\mathsf H_\rho&-Y\\0&-\mathsf H_\rho^{\trans}\end{bmatrix}
 =F_\Gamma\diag(\mathsf H_\rho,-\mathsf H_\rho^{\trans})F_\Gamma^{-1},
 \qquad
 F_\Gamma\coloneq\begin{bmatrix}I&\Gamma\\0&I\end{bmatrix}.
\end{equation}
Both bandwidths of $\mathcal T_-$ in interlaced order are at most
$2h$. With $\mathbb J\coloneq
\bigl[\begin{smallmatrix}0&I\\-I&0\end{smallmatrix}\bigr]$, one has
$\mathcal T_-\mathbb J+\mathbb J\mathcal T_-^{\trans}
=\diag(\mathsf R,0)$, of rank two when
$(\mathsf S)_{1,0}>0$.

Under the bounded hypotheses of Theorem~\ref{chang:thm:cauchy},
fix $\mathsf S$ and take $\rho>R$. For a prescribed bounded matrix $Y$,
the block matrix in \eqref{chang:eq:signedrecurrence} has the canonical
shifted-Cauchy coupling if and only if $Y-Y^{\trans}=\mathsf R$ and the matrix
$\Gamma_Y\coloneq\int_0^\infty
\ee^{-t\mathsf H_\rho}Y\ee^{-t\mathsf H_\rho^{\trans}}\dd t$
is strictly lower triangular. In that case $\Gamma_Y=(A_\rho)_-$,
so the triangular coupling is unique.
\end{proposition}
\begin{proof}
A nonzero summand in $(\mathsf H_\rho\Gamma)_{i,j}$ requires
$k>j$ and $k\le i+b$, and hence $j-i\le b-1$.
A nonzero summand in $(\Gamma\mathsf H_\rho^{\trans})_{i,j}$
requires $k<i$ and $k\ge j-a$, giving $j-i\le a-1$.
Thus $Y$ has upper bandwidth at most $h-1$.
Since $A_\rho=\Gamma-\Gamma^{\trans}$, its Sylvester equation gives
$Y-Y^{\trans}=\mathsf R$. The vector $\mathsf Se_0$ is supported
on $\{0,\ldots,a\}$. If $i-j>\max(h-1,a)$, both $Y_{j,i}$ and
$\mathsf R_{i,j}$ vanish, so $Y_{i,j}=0$.
The identity $\max(h-1,a)=\max(a,b-1)$ proves the lower bound.

Direct multiplication proves the conjugation in
\eqref{chang:eq:signedrecurrence}. For
$\varphi^L=(u,\Gamma v)$ and $\varphi^R=(0,v)$, the identities
$\mathsf H_\rho u=(x+\sigma+\rho)u$ and
$\mathsf H_\rho^{\trans}v=(x+\sigma+\rho)v$ give
$\mathcal X_-\varphi^L=\mathsf H_\rho\varphi^L-Y\varphi^R$
and $\mathcal X_-\varphi^R=-\mathsf H_\rho^{\trans}\varphi^R$.
In interlaced order, the diagonal blocks have bandwidths bounded by
$2h$. An entry $Y_{i,j}$ occupies row $2i$ and column $2j+1$, so
its lower and upper offsets are at most
$2\max(a,b-1)-1$ and $2h-1$, respectively. This proves the stated
bandwidths. Block multiplication gives the relation with $\mathbb J$.
Its rank is two because $e_0$ and $\mathsf Se_0$ are independent
when $(\mathsf S)_{1,0}>0$.

For the converse, the estimate
$\|\ee^{-t\mathsf H_\rho}\|
\le\ee^{-t(\rho-\|\mathsf S\|)}$ makes the defining integral for
$\Gamma_Y$ converge in operator norm. Differentiating the integrand
and integrating from zero to infinity gives
$\mathsf H_\rho\Gamma_Y+
\Gamma_Y\mathsf H_\rho^{\trans}=Y$.
This bounded solution is unique: a solution $K$ of the homogeneous
equation satisfies
$2\rho K=-\mathsf SK-K\mathsf S^{\trans}$, whence
$\|K\|\le\|\mathsf S\|\|K\|/\rho$ and $K=0$.

If $Y-Y^{\trans}=\mathsf R$, the skew matrix
$\Gamma_Y-\Gamma_Y^{\trans}$ satisfies the Sylvester equation for
$A_\rho$. The same uniqueness argument identifies these matrices.
Strict lower triangularity then gives $\Gamma_Y=(A_\rho)_-$.
Conversely, for this canonical $\Gamma$ the forward construction
gives $Y-Y^{\trans}=\mathsf R$ and the integral recovers $\Gamma$.
Here $\Gamma$ is bounded: the integral with the finite-rank source
$\mathsf R$ makes $A_\rho$ trace class, and its strictly lower part
is Hilbert--Schmidt. Thus the conjugation is also a bounded-operator
identity under these hypotheses.
\end{proof}

The polynomial problem in Proposition~\ref{chang:prop:signed} uses
$x+\sigma+\rho$ on the left module and its negative on the right module.
A common spectral parameter $z$ is obtained by evaluating the right
polynomials at $-z-\sigma-\rho$ and the left ones at $z-\sigma-\rho$.
The ordinary multiplication recurrence remains
\eqref{eq:shearrec}, with its coupling
$\Gamma T_{\mathrm{rec}}^{\trans}-T_{\mathrm{rec}}\Gamma$.
The band argument above also applies entrywise in the unbounded
spectral setting; the bounded inverse uses the stated norm hypothesis.

For the all-component form of Corollary~\ref{chang:cor:allcolumns},
replace $\mathsf R$ by
$\mathsf R_\eps\coloneq H_\eps\mathsf S^{\trans}-\mathsf S H_\eps$.
This source has bandwidth at most $h$, since $H_\eps$ is diagonal.
The same upper-band argument gives $h-1$, and
$Y-Y^{\trans}=\mathsf R_\eps$ gives lower bandwidth at most $h$.
Thus both interlaced bandwidths are still at most $2h$, while the
rank bound is $2q$. The inverse proof applies with this source:
the skew part of the recovered coupling is the unique bounded
solution of its Sylvester equation.

\subsection{Internal forms and normality on a common support}\label{subsec:internal}

The common-support sign theorem in Section~\ref{subsec:normality}
has a second proof for two excess conditions in the scalar case.
It identifies the adjacent Gram entry with the tail of an orthogonal
projection. Prescribing the internal form in biorthonormal coordinates
also gives finite-band examples.

For the natural scalar realization, let $\mu$ be a finite positive
measure on $[0,L]$, with infinite support, and take
\begin{equation}\label{eq:samesign}
\begin{split}
 C_\mu(f,g)&\coloneq\int f(x)g(x)\dd\mu(x),\qquad \mathcal B=0,\\
 \mathcal A_\mu(f,g)&\coloneq
 \int_{x<y}[f(x)g(y)-g(x)f(y)]\dd\mu(x)\dd\mu(y).
\end{split}
\end{equation}
Let $p_n$ be the orthonormal polynomials with positive leading
coefficients, and use the recurrence convention $xp_n=a_{n+1}p_{n+1}+b_np_n+a_np_{n-1}$ with $a_{n+1}>0$. Put $K_s(x,y)\coloneq\sum_{k=0}^s p_k(x)p_k(y)$. The projection
onto degrees at most $s$ gives a positive expression for the adjacent
entry of the internal form.

\begin{theorem}[Projection-tail identity for the natural sign form]\label{thm:signadjacent}
For the data \eqref{eq:samesign} and every $s\in\NN$,
\begin{align}
 \mathcal A_\mu(p_s,p_{s+1})
 &=\frac{1}{2a_{s+1}}\iint |x-y|K_s(x,y)\dd\mu(x)\dd\mu(y)
       \label{eq:signCD}\\
 &=\frac{1}{a_{s+1}}\sum_{k>s}\int_0^L
       \left(\int_{[t,L]}p_k(x)\dd\mu(x)\right)^2\dd t>0.
       \label{eq:signtail}
\end{align}
Thus every pair $(s+2,s)$ is normal for the two degree-ordered scalar
modules on this common support. For a measure on $N$ distinct points,
the sum ends at $N-1$ and the conclusion holds for $s\le N-2$.
\end{theorem}
\begin{proof}
Christoffel--Darboux \cite[Section 18.2(v)]{DLMF} gives $p_s(x)p_{s+1}(y)-p_{s+1}(x)p_s(y) =\frac{y-x}{a_{s+1}}K_s(x,y)$. Integration over $x<y$ proves \eqref{eq:signCD}. The identities $\int K_s(x,y)\dd\mu(y)=1$ and $\min(x,y)=\int_0^L\mathbf1_{[t,L]}(x)\mathbf1_{[t,L]}(y)\dd t$ give
\[
 \frac12\iint |x-y|K_s(x,y)\dd\mu(x)\dd\mu(y)
 =\int x\dd\mu(x)-\sum_{k=0}^s\int_0^L
       \left(\int_{[t,L]}p_k\dd\mu\right)^2\dd t.
\]
Polynomials are dense in $L^2(\mu)$ on a compact interval. Parseval
applied to $\mathbf1_{[t,L]}$ therefore gives $\sum_{k\ge0}\left(\int_{[t,L]}p_k\dd\mu\right)^2 =\mu([t,L])$ and $\int_0^L\mu([t,L])\dd t=\int x\dd\mu(x)$. Tonelli's theorem yields \eqref{eq:signtail}. Its term $k=s+1$ is
strictly positive: a nonzero signed measure $p_{s+1}\mu$, of total
mass zero, cannot have its tail function equal to zero almost
everywhere in $t$. Indeed, the distributional derivative of that tail
recovers the signed measure in the interior; its constant values
between the endpoints also recover possible endpoint atoms. Since
$\int p_{s+1}^2\dd\mu=1$, this signed measure is nonzero.
For finite support, the orthonormal basis is finite and the same
argument applies. Formula~\eqref{eq:interval} completes the normality
statement. Translation gives the corresponding assertion on any
compact real interval.
\end{proof}

For comparison, the divided-difference form
\begin{equation}\label{eq:naturaldivided}
 \mathcal A^{\mathrm{div}}_\mu(f,g)\coloneq
 \iint\frac{f(x)g(y)-g(x)f(y)}{y-x}\dd\mu(x)\dd\mu(y),
\end{equation}
with continuous diagonal value, satisfies
$\mathcal A^{\mathrm{div}}_\mu(p_s,p_{s+1})=\mu(\RR)/a_{s+1}>0$
by Christoffel--Darboux. It is the case $\nu=\mu$, $c=-2$ of
Section~\ref{subsec:kernels}, so both natural forms give adjacent
normality.

For uniform probability measure on $[0,1]$, the Legendre primitive
identity and orthogonality give
$\mathcal A_\mu(p_i,p_j)=0$ for $j>i+1$ and
$\mathcal A_\mu(p_i,p_{i+1})=[(2i+1)(2i+3)]^{-1/2}$.
Each even interval Pfaffian is the product of its positive adjacent
entries. Its strictly lower part is bidiagonal;
Proposition~\ref{thm:bandedshear} therefore gives a finite-band
extension from the same measure and Jacobi recurrence.

These forms use the recurrence's spectral data directly.
For scalar Jacobi data, the positive Gauss measures
$\mu_N=\sum_{j=1}^Nw_{j,N}\delta_{x_{j,N}}$, with ordered nodes
and positive weights, come from finite truncations; a positive
spectral shift has the usual $LDL^{\trans}$ factorization.
The oscillatory mixed-type counterparts belong to~\cite{BFM}.
On compact support, $\mu_N$ converges weakly to $\mu$, with eventually
exact polynomial moments, and
\begin{equation}\label{eq:signGauss}
 \mathcal A_{\mu_N}(f,g)=\sum_{a<b}w_{a,N}w_{b,N}
 [f(x_{a,N})g(x_{b,N})-g(x_{a,N})f(x_{b,N})].
\end{equation}
This tends to $\mathcal A_\mu(f,g)$ because
$\tfrac12\operatorname{sgn}(y-x)[f(x)g(y)-g(x)f(y)]$
is continuous on the compact square, with zero diagonal value.
Product-measure convergence includes atomic limits.
The divided-difference integrand is polynomial, so its quadrature
is eventually exact.

For rectangular positive $\Sigma$, fix a positive right column
$\eta$ and take $\dd\lambda_f=f^{\trans}\dd\Sigma\,\eta$ and
$\mathcal A_{\Sigma,\eta}(f,g)=\iint\operatorname{sgn}(y-x)
\dd\lambda_f(x)\dd\lambda_g(y)$.
The compact approximations in~\cite{BFM} supply the finite signed
contractions through their rank-one nodal matrices. If the limiting
component measures are atomless, the diagonal has zero product
measure, proving convergence of every polynomial pairing.
For continuous scalar weights against a common measure, the preceding
cancellation also proves convergence of common-measure quadratures
with atomic limits. The scalar and Chebyshev normality results apply
to their respective specializations.

Collective left flows with right times zero replace $\dd\mu$ by
$\ee^{\xi(x)}\dd\mu$ in both the pairing and the sign form.
For real polynomial $\xi$ on compact support, positivity, support
and the proved normality persist. Section~\ref{sec:hierarchy} supplies
their Baker functions and Lax equations.

A complementary algebraic construction supplies finite-band examples
for any already fixed mixed-type pairing with positive biorthonormal
leading factors. Let $G=F_1\cdots F_r$ be a finite product of positive
bidiagonal and positive diagonal matrices, with lower and upper
bandwidths $\ell$ and $u$. The empty product $G=I$ is allowed. Set
\begin{equation}\label{eq:internalPBF}
 E'\coloneq\Lambda-\Lambda^{\trans},\qquad
 D_t\coloneq\diag(t_k),\quad t_k>0,\qquad
 A_u\coloneq G D_t E'D_tG^{\trans}.
\end{equation}
This prescribes $\mathcal A$ on the polynomial basis $(u_n)$, hence
on the whole left module. The matrix $G$ is a parameter of this
internal form; the mixed-type recurrence is the one determined by
$\Sigma$.

For an even interval $I=[s,m)$, the minor-summation formula
\cite{IW} gives
\begin{equation}\label{eq:internalpaths}
 \Pf(A_u)_I
 =\sum_{\substack{K\subset\NN,\ |K|=|I|\\
       \text{every consecutive run of $K$ has even length}}}
       \det G_{I,K}\prod_{k\in K}t_k>0.
\end{equation}
Only finitely many columns can contribute because $G$ is banded.
To prove the formula, the principal Pfaffian of $E'_K$ equals one
when each run has even length, and zero otherwise: the
nearest-neighbour edges have a unique perfect matching on each even
run. Congruence by $D_t$ supplies the product of the $t_k$.
Every minor of $G$ is nonnegative by its bidiagonal factorization.
The term $K=I$ is strictly positive, since Cauchy--Binet gives $\det G_{I,I}\ge \prod_{\nu=1}^r\prod_{i\in I}(F_\nu)_{i,i}>0$. Equivalently, the planar network contains disjoint straight paths
through all the factor layers. This proves \eqref{eq:internalpaths}
and the normality of all admissible step-line prefix pairs by
\eqref{eq:interval}.

The alternating matrix in \eqref{eq:internalPBF} has bandwidth at
most $\ell+u+1$. Indeed, a contributing pair of columns of $G$
differs by one. Consequently its strictly lower part $\Gamma$ has
that finite band, and Proposition~\ref{thm:bandedshear} gives the
finite-band triangular recurrence whenever the mixed-type recurrence
$T$ is banded. For fixed $G$, putting $c_k=t_kt_{k+1}$ makes
$A_u=G[\delta_{j,i+1}c_i-\delta_{i,j+1}c_j]_{i,j\in\NN}G^{\trans}$ linear in
positive edge weights $c_k$. Every positive sequence $(c_k)$ arises
by choosing $t_0>0$ and recursively setting $t_{k+1}=c_k/t_k$.
This gives a convex family of internal forms for that fixed $G$.

Take $8\times8$ factors with indices in $\{0,\ldots,7\}$, $L_{i,i}=U_{i,i}=1$, $L_{i,i-1}=i+1$, $U_{i,i+1}=i+2$ and $(D_0)_{i,i}=i+1$, and all unspecified entries zero. Choose $G=L^2D_0U^2$ and $t_k=1$.
For this finite truncation, the interval Pfaffians of the internal form are
\[
\begin{array}{c|rrrrrr}
I &[0,2)&[1,3)&[2,4)&[0,4)&[2,6)&[0,8)\\ \hline
\Pf(GE'G^{\trans})_I&182&5562&94548&1326264&201243593160&40320.
\end{array}
\]
Extending the positive factor sequences beyond these indices gives
a semi-infinite example with bandwidth five. A genuine rectangular
mixed-type pairing for exact verification is
\[
 \dd\Sigma(x)=\begin{bmatrix}1\\\sqrt{x}\end{bmatrix}\dd x,
 \quad x\in[0,1],\qquad
 l_{2k}=x^ke_1,\quad l_{2k+1}=x^ke_2,\quad r_j=x^j.
\]
Its moments are $M_{i,j}=2/(i+2j+2)$, whose leading Cauchy
determinants are positive, and
$M_{i+2,j}=M_{i,j+1}$. Applying \eqref{eq:internalPBF} in its
biorthonormal basis defines an alternating form with all the stated
step-line normality and band properties. This example exhibits the
matrix-measure pairing and the separately prescribed internal form
in the same polynomial modules.

For $G=I$ and $t_k=1$ the internal matrix is $A_u=E'$. Take the semicircle recurrence
\begin{equation}\label{eq:semicircleshear}
T=3I+\Lambda+\Lambda^{\trans},\qquad
\Gamma=-\Lambda^{\trans}.
\end{equation}
The orthonormal polynomials for the probability measure
$\dd\mu(x)=\sqrt{4-(x-3)^2}\,\dd x/(2\pi)$ on $[1,5]$ satisfy the recurrence $T$; use two labelled copies for $u,v$. Since
$\Lambda\Lambda^{\trans}=I$ and
$\Lambda^{\trans}\Lambda=I-E_{0,0}$, equation \eqref{eq:shearrec} gives $Z=E_{0,0}$. Moreover, $T=L D L^{\trans}$, $D=\diag(d_n)$, $d_0=3$, $d_n=3-d_{n-1}^{-1}$ and $L_{n,n-1}=d_{n-1}^{-1}$. Induction gives $d_n>2$, so all parameters are positive. For the full recurrence in interlaced order, the minor of $\mathcal T$ on rows $(0,1)$ and columns $(1,2)$ is
$\det\begin{bmatrix}1&1\\3&0\end{bmatrix}=-3$.
The restriction and quotient inherit the positive factorizations of the shifted diagonal blocks. For finite shift matrices the same commutator is $E_{0,0}-E_{N-1,N-1}$, so the last boundary term must be retained.
The semicircle orthonormal polynomials are monic, so every signed grouped
Pfaffian in \eqref{eq:interval} equals one. The internal form also has an integral realization.
\begin{equation}\label{eq:semicircleinternal}
 \mathcal A=\mathcal A^{\mathrm{div}}_\mu,\qquad
 \mathcal T\mathbb J-\mathbb J\mathcal T^{\trans}
 =\diag\bigl[-(Z+Z^{\trans}),0\bigr]
 =\diag[-2E_{0,0},0],
\end{equation}
where grouped notation gives
$\mathbb J=\left[\begin{smallmatrix}0&I\\-I&0\end{smallmatrix}\right]$.
The middle equality follows directly from \eqref{eq:shearrec}.
For $Z=E_{0,0}$, the multiplication difference of the left form is
$-2\ell\otimes\ell$, where $\ell(f)=\int f\dd\mu$; this is also
the difference of \eqref{eq:naturaldivided}. These differences
determine a scalar polynomial alternating form uniquely. Their
difference, if zero under multiplication, satisfies
$D(xf,g)=D(f,xg)$, hence
$D(x^i,x^j)=D(1,x^{i+j})=D(x^{i+j},1)=0$ by skew symmetry.
This proves the first equality in \eqref{eq:semicircleinternal}.
Thus the semicircle example has both complete step-line normality
and the rank-one restriction entering the Christoffel--Darboux and
Baker formulas.

\section{Integrable deformations of mixed-type skew orthogonality}\label{sec:hierarchy}

The normal data constructed above give explicit realizations of the
multicomponent Pfaff--Toda hierarchy of Savchenko and Zabrodin
\cite{SZPT}. Its one-component formulation and auxiliary linear problem
were developed by Takasaki \cite{Takasaki}, following Willox
\cite{Willox}; the fixed-vacuum sector is multicomponent DKP
\cite{KacVanDeLeur,SZDKP}. The Pfaff splitting, scalar wave formulas
and bilinear identities follow Adler, Horozov and van Moerbeke
\cite{AHvM} and Adler, Shiota and van Moerbeke \cite{ASvM}.
The matrix-measure pairing specifies the multiplication constraint.
The component formulas identify its normalized Baker functions,
Theorem~\ref{thm:shearflows} describes linear transport of the internal
form along the collective Toda flows, and
Corollary~\ref{cor:oppositeconstraint} computes the polynomial endpoint
correction under opposite times.

\subsection{Deformed data, orthogonality and moment flows}\label{subsec:flows}\label{sec:comparison}
Combine the components into $r=p+q$ labels, with times $\mathbf T_a=(T_{a,1},T_{a,2},\ldots)$. The first $p$ sets are the left times and the last $q$ sets the right times. Put $\xi_a(x)\coloneq\sum_{k\ge1}T_{a,k}x^k$. Multiplying component $a$ of each argument by $\ee^{\xi_a(x)}$ gives
\begin{equation}\label{eq:flow}
\Omega(\mathbf T)=W(\mathbf T)\Omega_0W(\mathbf T)^{\trans},\qquad
W=\exp\left(\sum_{a,k}T_{a,k}\Pi_aX^k\right),
\end{equation}
where $\Pi_a$ projects onto the labels of component $a$. In grouped module notation $W=\diag(W_L,W_R)$, so $A=W_LA_0W_L^{\trans}$, $M=W_LM_0W_R^{\trans}$ and $B=W_RB_0W_R^{\trans}$. In terms of the matrix measure, the cross evolution is
\begin{equation}\label{eq:Sigmaflow}
\dd\Sigma_{a,b}(\mathbf T;x)
=\ee^{\xi_{L,a}(x)+\xi_{R,b}(x)}\dd\Sigma_{a,b}(0;x),
\qquad \xi_{L,a}=\xi_a,\quad \xi_{R,b}=\xi_{p+b}.
\end{equation}
Here $D_L=\diag[\ee^{\xi_1},\ldots,\ee^{\xi_p}]$ and
$D_R=\diag[\ee^{\xi_{p+1}},\ldots,\ee^{\xi_{p+q}}]$ act on the
two polynomial modules. The internal forms evolve by
$\mathcal A_{\mathbf T}(f,l)=\mathcal A_0(D_Lf,D_Ll)$ and
$\mathcal B_{\mathbf T}(g,r)=\mathcal B_0(D_Rg,D_Rr)$.
Thus each deformed form $(f,g)$ satisfies
$\mathcal A_{\mathbf T}(f,l)-C_{\Sigma_{\mathbf T}}(l,g)=0$ and
$C_{\Sigma_{\mathbf T}}(f,r)+\mathcal B_{\mathbf T}(g,r)=0$
for the left and right labels in the preceding even flag space.
A density evolves as
$\varrho_\Sigma(\mathbf T;x)=D_L(\mathbf T;x)\varrho_\Sigma(0;x)D_R(\mathbf T;x)$.
Wherever these analytic factors are defined, they are invertible and
preserve its pointwise rank.

The geometric family of Section~\ref{subsec:skewcauchy} uses common
left times and their negatives on the right, so its cross pairing is
fixed. In its biorthonormal coordinates the first flow is congruence by
$\diag(\ee^{t\mathsf S},\ee^{-t\mathsf S^{\trans}})$; its Stein sources
and spectral pencil satisfy \eqref{pbf:eq:deformedstein} and
Proposition~\ref{pbf:thm:pencil}. These component times are distinct
from the opposite Laurent times of Section~\ref{subsec:opposite}.

All equations are formal coefficientwise in the times, or analytic on domains of convergent moments and nonzero normalizing Pfaffians. The generators $E_{a,k}=\Pi_aX^k$ commute, and $\partial_{a,k}\Omega=E_{a,k}\Omega+\Omega E_{a,k}^{\trans}$. For a generator $E$, set $\widehat E\coloneq SES^{-1}$ and $\mathsf Y\coloneq(\partial S)S^{-1}$. Differentiating \eqref{eq:factor}, with $D_i=\mathfrak h_iJ$, gives
\begin{align}
\partial H&=(\mathsf Y+\widehat E)H+H(\mathsf Y+\widehat E)^{\trans},\\
\mathsf Y_{i,j}&=-\widehat E_{i,j}-D_i\widehat E_{j,i}^{\trans}D_j^{-1}\quad(i>j),
\qquad \partial \mathfrak h_i=\mathfrak h_i\tr \widehat E_{i,i}.\label{eq:monicflow}
\end{align}
Here $\mathsf Y$ is strictly lower block triangular, since $S$ has diagonal blocks $I_2$.

Locally over $\CC$, choose roots of the nonzero $\mathfrak h_i$ and define $\mathsf D_{\mathfrak h}\coloneq\diag(\mathfrak h_0^{-1/2}I_2,\mathfrak h_1^{-1/2}I_2,\ldots)$, $\mathcal Q\coloneq\mathsf D_{\mathfrak h} S$ and $\mathbb J\coloneq\diag(J,J,\ldots)$. Then $\mathcal Q\Omega\mathcal Q^{\trans}=\mathbb J$. Let $\mathfrak k$ be the Lie algebra of lower block triangular matrices with scalar diagonal blocks, and let $\mathfrak{sp}(\mathbb J)\coloneq\{Y:Y\mathbb J+\mathbb JY^{\trans}=0\}$. The Pfaff splitting \cite{AHvM} is $\mathfrak g=\mathfrak k\oplus\mathfrak{sp}(\mathbb J)$, with
\begin{equation}\label{eq:projection}
(\pi_{\mathfrak k}Y)_{ij}=
\begin{cases}0,&i<j,\\\frac12\tr(Y_{i,i})I_2,&i=j,\\Y_{i,j}-JY_{j,i}^{\trans}J,&i>j,
\end{cases}
\qquad \pi_{\mathfrak{sp}}=I-\pi_{\mathfrak k}.
\end{equation}
Products are taken in the algebra of matrices of finite upper bandwidth, or coefficientwise in formal series.

Define
\begin{equation}\label{eq:dressed}
\mathscr L\coloneq\mathcal QX\mathcal Q^{-1},\quad
\mathscr C_a\coloneq\mathcal Q\Pi_a\mathcal Q^{-1},\quad
Y_{a,k}\coloneq\mathscr C_a\mathscr L^k,\quad
\mathscr B_{a,k}\coloneq\pi_{\mathfrak{sp}}Y_{a,k}.
\end{equation}
The dressed projectors satisfy $[\mathscr C_a,\mathscr L]=0$, $\mathscr C_a\mathscr C_b=\delta_{a,b}\mathscr C_a$ and $\sum_a\mathscr C_a=I$.
The Pfaff splitting of Adler, Horozov and van Moerbeke
\cite{AHvM} gives, on the normality domain,
\begin{align}
\partial_{a,k}\mathcal Q&=-\pi_{\mathfrak k}(Y_{a,k})\mathcal Q,\label{eq:Sato}\\
\partial_{a,k}\mathscr L&=[\mathscr B_{a,k},\mathscr L],\qquad
\partial_{a,k}\mathscr C_b=[\mathscr B_{a,k},\mathscr C_b].\label{eq:Lax}
\end{align}
The time connections have zero curvature:
\begin{equation}\label{eq:zero}
\partial_{a,k}\mathscr B_{b,l}-\partial_{b,l}\mathscr B_{a,k}
-[\mathscr B_{a,k},\mathscr B_{b,l}]=0.
\end{equation}

Summing the component times gives the ordinary Pfaff equation $\partial_k\mathscr L=[-\pi_{\mathfrak k}(\mathscr L^k),\mathscr L]$. Finite-dimensional reductions are obtained on matrix families invariant under these vector fields.

The common spectral variable in the matrix-measure pairing \eqref{eq:C} supplies an additional condition. Let $\Pi_L=\sum_{a=1}^p\Pi_a$, $\Pi_R=I-\Pi_L$, $\mathscr C_L=\mathcal Q\Pi_L\mathcal Q^{-1}$ and $\mathscr C_R=\mathcal Q\Pi_R\mathcal Q^{-1}$. In grouped order write $X=\diag(X_L,X_R)$. Multiplication in either argument of $C$ is multiplication by the same variable, so
\begin{equation}\label{eq:crossHankel}
X_LM=MX_R^{\trans},\qquad
M_{(a,i+1),(b,j)}=M_{(a,i),(b,j+1)}.
\end{equation}
These identities hold for the infinite moment arrays; truncating the shifts introduces boundary terms. Their dressed form is the following constraint.

\begin{proposition}[The matrix-measure constraint in dressed coordinates]\label{thm:mixedconstraint}
On the normality domain, the cross-block Hankel condition \eqref{eq:crossHankel} is equivalent to
\begin{equation}\label{eq:mixedconstraint}
\boxed{\quad
\mathscr C_L\big(\mathscr L\mathbb J-\mathbb J\mathscr L^{\trans}\big)
\mathscr C_R^{\trans}=0.
\quad}
\end{equation}
Every component flow $\partial_{a,k}$ preserves this condition. More precisely, with $\widehat D=\mathscr L\mathbb J-\mathbb J\mathscr L^{\trans}$ and $\widehat D_{LR}=\mathscr C_L\widehat D\mathscr C_R^{\trans}$, one has
\begin{equation}\label{eq:constrainttransport}
\partial_{a,k}\widehat D
=\mathscr B_{a,k}\widehat D+\widehat D\mathscr B_{a,k}^{\trans},
\qquad
\partial_{a,k}\widehat D_{LR}=\mathscr B_{a,k}\widehat D_{LR}+\widehat D_{LR}\mathscr B_{a,k}^{\trans}.
\end{equation}
\end{proposition}
\begin{proof}
Set $D\coloneq X\Omega-\Omega X^{\trans}$. The normalized factorization gives $\widehat D=\mathcal QD\mathcal Q^{\trans}$ and $\widehat D_{LR}=\mathcal Q\Pi_LD\Pi_R^{\trans}\mathcal Q^{\trans}$. The left--right block of $D$ is $X_LM-MX_R^{\trans}$, proving the equivalence. Since $\Omega^{\trans}=-\Omega$, $D^{\trans}=D$, so the other cross block vanishes as well.

For a fixed flow, write $\mathscr B=\mathscr B_{a,k}$. The Lax equation and
$\mathscr B\mathbb J+\mathbb J\mathscr B^{\trans}=0$ give
$\partial\widehat D=[\mathscr B,\mathscr L]\mathbb J -\mathbb J[\mathscr B,\mathscr L]^{\trans} =\mathscr B\widehat D+\widehat D\mathscr B^{\trans}$.
Differentiate $\widehat D_{LR}$, use $\partial\mathscr C_{L,R}=[\mathscr B,\mathscr C_{L,R}]$, and cancel the two internal commutators. This gives the second equation in \eqref{eq:constrainttransport}. Its formal solution with zero initial value is zero; the same conclusion holds analytically on the factorization domain. Equivalently, the bare commuting generator $E_{a,k}$ satisfies $\partial D=E_{a,k}D+DE_{a,k}^{\trans}$ and preserves its vanishing cross blocks.
\end{proof}

The matrix measure realizes the cross-block condition, while the internal alternating forms remain independent data.

Subtracting the collective right flow from the collective left flow yields a constraint on the balanced tau functions.

\begin{corollary}[Collective-time constraint]\label{cor:collectivetimes}
For $k\ge1$ define $\mathcal V_k=\sum_{a=1}^p\partial_{a,k} -\sum_{b=p+1}^{p+q}\partial_{b,k}$. Then $\mathcal V_kM=0$. If $A=0$ or $B=0$, every balanced grouped tau function satisfies
\begin{equation}\label{eq:collectivetau}
\mathcal V_k\tau_{\boldsymbol n,\boldsymbol m}=0,
\qquad |\boldsymbol n|=|\boldsymbol m|.
\end{equation}
On a normal balanced flag this also gives $\mathcal V_k\mathfrak h_N=0$.
\end{corollary}
\begin{proof}
The cross-moment evolution gives $\mathcal V_kM=X_L^kM-M(X_R^{\trans})^k=0$ by \eqref{eq:crossHankel}. If either internal block vanishes, the balanced Pfaffian is $(-1)^{m(m-1)/2}\det M$, where $m=|\boldsymbol n|=|\boldsymbol m|$. Differentiating proves \eqref{eq:collectivetau}; the assertion about $\mathfrak h_N$ follows by taking ratios in flag order.
\end{proof}
The internal blocks satisfy $\mathcal V_kA=X_L^kA+A(X_L^{\trans})^k$ and $\mathcal V_kB=-X_R^kB-B(X_R^{\trans})^k$; their evolution remains in the unbalanced Pfaffians. When both blocks are present, \eqref{eq:four} contains $A_{0,1}B_{0,1}$.

Finite-rank multiplication differences give a further invariant
condition inside the mixed-type hierarchy. Low-rank moment relations also
appear in the C-Toda and B-Toda reductions of Li and Yu \cite{LY}.
Their Bures relation in that work involves the skew-symmetric sum
$X\Omega+\Omega X^{\trans}$. In their study of Christoffel
transformations \cite[arXiv:2008.00273v1, Eq.~(4.20)]{LYPSOP}, Li and Yu also impose
$\mu_{i,j+1}-\mu_{i+1,j}=2\beta_i\beta_j$.
With the shift convention used here, this is precisely the scalar
rank-one difference $\mathcal D=-2\beta\beta^{\trans}$.
For an arbitrary sequence $\beta$, the alternating entries in
\eqref{eq:dividedmoments}, with $\mu_i=\beta_i$ and $c=-2$, give
this relation. If $\beta_i=\int x^i\dd\nu(x)$ for a positive measure
$\nu$ with finite moments, \eqref{eq:dividedform} gives its integral
realization. This includes the semicircle case in
\eqref{eq:semicircleinternal}. The mixed-type
construction permits finite families of generators on both modules
and combines them with the rectangular cross-block Hankel relation.

The commuting moment flows transport a finite family of generators
for this difference and give their time equations in the dressed basis.

\begin{proposition}[Invariant finite-rank condition]\label{thm:rankflows}
Suppose $\mathcal D_0=U_0G U_0^{\trans}$ has rank $r_0$, where
$U_0$ has $r_0$ independent columns and $G$ is an invertible symmetric
$r_0\times r_0$ matrix. In the formal setting of \eqref{eq:flow},
or on an analytic domain where the indicated operators are defined
and invertible, set $U(\mathbf T)\coloneq W(\mathbf T)U_0$ and $V(\mathbf T)\coloneq\mathcal Q(\mathbf T)U(\mathbf T)$. Then the rank remains $r_0$, and on the normality domain
\begin{align}
\mathcal D(\mathbf T)&=W(\mathbf T)\mathcal D_0
 W(\mathbf T)^{\trans}=UGU^{\trans},\label{eq:ranktransport}\\
\mathscr L\mathbb J-\mathbb J\mathscr L^{\trans}
 &=VGV^{\trans},\label{eq:rankconstraint}\\
\partial_{a,k}V&=\mathscr B_{a,k}V.
\label{eq:rankauxiliary}
\end{align}
Equations \eqref{eq:Lax}, \eqref{eq:rankconstraint} and
\eqref{eq:rankauxiliary} define a compatible restriction of the
component Pfaff flows. The coefficient rank in
\eqref{eq:CD} is at most $r_0+2b$ throughout this domain.
\end{proposition}
\begin{proof}
Every generator $E_{a,k}=\Pi_aX^k$ commutes with $X$.
Consequently $W$ commutes with $X$, and substitution in
$X\Omega-\Omega X^{\trans}$ proves \eqref{eq:ranktransport}.
Invertibility of $W$ preserves the rank. Equivalently, $\partial_{a,k}\mathcal D =E_{a,k}\mathcal D+\mathcal D E_{a,k}^{\trans}$ and $\partial_{a,k}U=E_{a,k}U$. Congruence by $\mathcal Q$ proves \eqref{eq:rankconstraint}.
The Sato equation gives $\partial_{a,k}V =-\pi_{\mathfrak k}(Y_{a,k})V+Y_{a,k}V =\mathscr B_{a,k}V$. Thus $F\coloneq VGV^{\trans}$ satisfies
$\partial_{a,k}F=\mathscr B_{a,k}F+F\mathscr B_{a,k}^{\trans}$.
Differentiating the left side of \eqref{eq:rankconstraint} with
\eqref{eq:Lax} gives the same equation, since
$\mathscr B_{a,k}\mathbb J+\mathbb J\mathscr B_{a,k}^{\trans}=0$.
The zero-curvature identity \eqref{eq:zero} gives compatibility of
all auxiliary time equations. The final assertion follows from
Theorem~\ref{thm:CD} and invariance of rank under the dressing.
\end{proof}

The columns of $V$ therefore obey the time part of the Baker system.
They arise from the chosen moment functionals. A column also obeys
the spectral equation at $z$ whenever its bare generator satisfies
$XU_{\cdot,\rho}=zU_{\cdot,\rho}$. In particular, a point-evaluation
generator $\boldsymbol\chi(z)c$, with the monomial matrix of
Section~\ref{subsec:waves}, gives $V=\boldsymbol\Psi(z)c$ after
transport by $W$ and dressing by $\mathcal Q$.

Atomic divided differences make this spectral property explicit.
In \eqref{eq:dividedform}, take $\Xi_L=0$ and
$\nu_\rho=\delta_{z_\rho}$, with distinct component--point pairs
$(a_\rho,z_\rho)$. The internal form is $\mathcal A(f,g)=\sum_{\rho=1}^{r_L}\frac{c_\rho}{2} \bigl[f_{a_\rho}'(z_\rho)g_{a_\rho}(z_\rho) -f_{a_\rho}(z_\rho)g_{a_\rho}'(z_\rho)\bigr]$. For $\mathcal B=0$, its generators are
$V_{\cdot,\rho}=\boldsymbol\Psi(\mathbf T,z_\rho)e_{a_\rho}$.
Consequently the invariant constraint becomes
\begin{equation}\label{eq:atomicBakerconstraint}
\begin{gathered}
\mathscr L\mathbb J-\mathbb J\mathscr L^{\trans}
=\sum_{\rho=1}^{r_L}c_\rho
\boldsymbol\Psi(\mathbf T,z_\rho)e_{a_\rho}e_{a_\rho}^{\trans}
\boldsymbol\Psi(\mathbf T,z_\rho)^{\trans},\\
\mathscr L V=V\mathsf Z_{\mathrm{ev}},
\end{gathered}
\end{equation}
where $\mathsf Z_{\mathrm{ev}}\coloneq\diag(z_1,\ldots,z_{r_L})$.
The spectral equation follows from $XU_0=U_0\mathsf Z_{\mathrm{ev}}$ and $[X,W]=0$.
Its compatibility with \eqref{eq:rankauxiliary} follows by
differentiating $\mathscr L V-V\mathsf Z_{\mathrm{ev}}$ and using the Lax equation.
Thus a finite set of Baker evaluations generates this restriction.
For any initially normal mixed-type pairing, the balanced extension with
$\mathcal B=0$ is normal; the time-dependent statements hold on
its normality domain.

The same generators determine all recurrence blocks sufficiently
far below the diagonal.

\begin{corollary}[Recurrence tails]\label{cor:ranktails}
Suppose $\mathscr L$ has upper block bandwidth $\beta$, in the
order of its $2\times2$ pairs. Let $V_i$ denote the two rows of $V$
in pair $i$. Then
\begin{equation}\label{eq:ranktail}
\mathscr L_{i,j}=-V_iGV_j^{\trans}J
\qquad(i>j+\beta).
\end{equation}
Every finite rectangle of blocks entirely in this region has rank
at most $r_0$. For $r_0=0$, the recurrence has lower block bandwidth
at most $\beta$, and both band bounds persist under the component
flows on the normality domain.
\end{corollary}
\begin{proof}
The $(i,j)$ block of \eqref{eq:rankconstraint} reads
$\mathscr L_{i,j}J-J\mathscr L_{j,i}^{\trans}=V_iGV_j^{\trans}$.
If $i>j+\beta$, the upper block $\mathscr L_{j,i}$ vanishes.
Multiplication by $J^{-1}=-J$ proves \eqref{eq:ranktail} and the
rectangle rank bound. Lower triangular dressing preserves the
fixed upper block bandwidth of $X$ at each time. The case $r_0=0$
then supplies the lower bound at each time as well.
\end{proof}

Pfaffian differentiation and \eqref{eq:monicflow} give
$\partial\log\tau_N
=\frac12\tr(\Omega_{[2N]}^{-1}\partial\Omega_{[2N]})
=\sum_{n<N}\tr\widehat E_{n,n}$, retaining the boundary entries
of $\partial\Omega_{[2N]}$.
For $p=q=1$, let $t=T_{L,1}$, $s=T_{R,1}$, $u=M_{0,0}$, $a=A_{0,1}$ and $b=B_{0,1}$. Equation \eqref{eq:four} and the moment flows give the concrete differential relation $u\,u_{ts}-u_tu_s=\tau_2+ab$. Thus the product of the two internal tau functions contributes to the first mixed-type equation.

The subspace $A=B=0$ is invariant. Its factorization is $M=W_LM_0W_R^{\trans}$ and $S_LMS_R^{\trans}=H_{\mathrm{mix}}$, the mixed-type multicomponent 2D Toda factorization of \cite{AFM}, with reversal of the right times if the negative-right-time convention is used. In an alternating flag, $S$ interlaces $S_L,S_R$ and $\tau_N=\Delta_N$. For scalar row and column shifts,
\begin{equation}\label{eq:Toda}
\Delta_N\partial_t\partial_s\Delta_N
-(\partial_t\Delta_N)(\partial_s\Delta_N)
=\Delta_{N+1}\Delta_{N-1},\qquad \Delta_0=1.
\end{equation}
Equation \eqref{eq:Toda} follows from Desnanot--Jacobi on $M_{(N+1)}$. With $B=0$ and $A\ne0$, balanced tau functions remain determinants, while the unbalanced Pfaffians retain the internal form.

Section~\ref{subsec:opposite} extends these zero-right-charge,
zero-opposite-time equations to the two charge vectors of
multicomponent Pfaff--Toda. Its components remain the original
$r=p+q$ polynomial labels.

\subsection{Baker functions and bilinear identities}\label{subsec:waves}\label{subsec:transforms}
Let $c(i)$ and $d(i)$ be the component and degree of the flag label $\chi_i=x^{d(i)}e_{c(i)}$. Define the semiinfinite by $r$ monomial matrix and its exponential factor by $\boldsymbol\chi(z)_{i,a}\coloneq\delta_{c(i),a}z^{d(i)}$ and $\mathcal E(\mathbf T,z)\coloneq\diag[\ee^{\xi_1(z)},\ldots,\ee^{\xi_r(z)}]$. They satisfy $X\boldsymbol\chi=z\boldsymbol\chi$, $\Pi_a\boldsymbol\chi=\boldsymbol\chi E_{a,a}$, and $W\boldsymbol\chi=\boldsymbol\chi\mathcal E$. Here $E_{a,a}$ denotes the elementary $r\times r$ diagonal projector. Define
\begin{equation}\label{eq:Baker}
\boldsymbol\Psi(\mathbf T,z)\coloneq\mathcal Q(\mathbf T)\boldsymbol\chi(z)\mathcal E(\mathbf T,z).
\end{equation}
These formal Baker functions satisfy the dressed spectral and time
equations \cite{AHvM,SZDKP}:
\begin{equation}\label{eq:Bakerlinear}
\mathscr L\boldsymbol\Psi=z\boldsymbol\Psi,\qquad
\mathscr C_a\boldsymbol\Psi=\boldsymbol\Psi E_{a,a},\qquad
\partial_{a,k}\boldsymbol\Psi=\mathscr B_{a,k}\boldsymbol\Psi.
\end{equation}
These follow from $X\boldsymbol\chi=z\boldsymbol\chi$ and
\eqref{eq:Sato}. If
$P_{i,a}(z)\coloneq\sum_{j:c(j)=a}S_{i,j}z^{d(j)}$, then
\begin{equation}\label{eq:Bakercomponents}
\Psi_{i,a}(\mathbf T,z)=\mathfrak h_{\lfloor i/2\rfloor}^{-1/2}
P_{i,a}(\mathbf T,z)\ee^{\xi_a(z)}.
\end{equation}
Thus the polynomial components of the mixed-type skew forms are the
exponential-free parts of the Baker rows. The leading component and
degree are fixed by the flag; the remaining components have their
earlier degree bounds. In \eqref{eq:scalarweights}, multiplying by
the initial weights and summing separately over the left and right
components gives the two weighted evaluations.

The moment reductions also identify the familiar wave systems.
Removing the right module and taking $p=1$ gives the scalar
skew-polynomial construction of \cite{AHvM}. With one common internal
kernel and $p=2$, the two time sequences and the weighted row sum
give the multiple skew system of \cite{Li}. With both modules present,
$A=B=0$ and an alternating flag, Proposition~\ref{prop:reductions}
splits the polynomial parts into the two biorthogonal families;
\eqref{eq:flow} then gives the mixed-type Toda evolution
\cite{AFM,TakebeZabrodin}. For $B=0$ and $A\ne0$, the residual
Pfaffians of Section~\ref{subsec:factorization} retain the internal
skew data.

The cofactor formulas express the polynomial components of these waves through shifted Pfaffians.

Write $\boldsymbol\nu=(\boldsymbol n,\boldsymbol m)\in\NN^r$ and use component order, left before right. Let $I_{\boldsymbol\nu}$ be its complete ordered monomial list. For even total size set $\tau_{\boldsymbol\nu}\coloneq\Pf K_{\boldsymbol\nu}$, including $\tau_{\boldsymbol0}=1$. For odd $|\boldsymbol\nu|$, define the unnormalized cofactor form
\begin{equation}\label{eq:Uodd}
U_{\boldsymbol\nu}(x;\mathbf T)\coloneq
\sum_{a=1}^r P_{\boldsymbol\nu,a}(x;\mathbf T)e_a
=\sum_{j=0}^{|\boldsymbol\nu|-1}(-1)^j
\Pf K_{I_{\boldsymbol\nu}\setminus i_j}(\mathbf T)\,\chi_{i_j}(x).
\end{equation}
It is orthogonal to the whole odd space indexed by $\boldsymbol\nu$. Put $\eps_a(\boldsymbol\nu)\coloneq(-1)^{\sum_{b>a}\nu_b}$ and $[z^{-1}]\coloneq[z^{-1},z^{-2}/2,z^{-3}/3,\ldots]$. The notation $\mathbf T\pm[z^{-1}]_a$ shifts only the times of component $a$.

A shift in one time sequence computes the polynomial component attached to that label.

\begin{theorem}\label{thm:Miwa}
For odd $|\boldsymbol\nu|$ and $\nu_a\ge1$,
\begin{equation}\label{eq:Miwa}
P_{\boldsymbol\nu,a}(z;\mathbf T)
=\eps_a(\boldsymbol\nu)z^{\nu_a-1}
\tau_{\boldsymbol\nu-e_a}(\mathbf T-[z^{-1}]_a).
\end{equation}
For $\nu_a=0$ the component is zero. The identity holds for the full mixed-type skew form with independent $\mathcal A,C,\mathcal B$.
\end{theorem}
\begin{proof}
A negative Miwa shift changes the exponential in component $a$ by $\exp\left(-\sum_{k\ge1}\frac{x^k}{kz^k}\right)=1-\frac{x}{z}$. It therefore replaces each of the $\nu_a-1$ component-$a$
vectors in $I_{\boldsymbol\nu-e_a}$ by
$x^je_a-z^{-1}x^{j+1}e_a$,
$j\in\{0,\ldots,\nu_a-2\}$.
Every other component is unchanged. The shifted even Gram matrix
is the congruence of $K_{I_{\boldsymbol\nu}}$ by the resulting
even-by-odd coefficient matrix.

The rectangular Pfaffian congruence expansion selects an even
subset of the odd list. A nonzero coefficient must retain every
label outside component $a$, so it deletes exactly one label
$(a,j)$. In the component-$a$ coefficient matrix, deleting column
$j$ leaves a triangular bidiagonal minor. Its determinant is
$(-z^{-1})^{\nu_a-1-j}$. Consequently
$z^{\nu_a-1} \tau_{\boldsymbol\nu-e_a}(\mathbf T-[z^{-1}]_a) =\sum_{j=0}^{\nu_a-1} (-1)^{\nu_a-1-j}z^j \operatorname{Pf}K_{I_{\boldsymbol\nu}\setminus(a,j)}$.
In the cofactor form \eqref{eq:Uodd}, the position of $(a,j)$
is $\sum_{b<a}\nu_b+j$. The ratio of its cofactor sign to the
sign just calculated is $(-1)^{\sum_{b<a}\nu_b+j-(\nu_a-1-j)} =(-1)^{\sum_{b>a}\nu_b} =\eps_a(\boldsymbol\nu)$, because $|\boldsymbol\nu|$ is odd. This proves the formula.
If $\nu_a=0$, the odd list contains no vector in component $a$,
so its polynomial component vanishes. The argument uses only
the component congruence of the full alternating form and
therefore applies to all three mixed-type blocks.
\end{proof}
A normalized flag row is obtained by dividing by its leading cofactor and applying the flag permutation. A partner with a gap uses the cofactor formula of that precise list.

For a single component, \eqref{eq:Miwa} gives the scalar wave
formula of \cite{AHvM}. For two components its signs are
$(-1)^{\nu_1-1}$ and $1$; the common-kernel weighted sum is the
component expansion of \cite[Proposition~4.1]{Li}.

Two successive degrees in one component are connected by its first time derivative.
Let $\nu_a\ge1$. Form $I_{\boldsymbol\nu}^{(a)}$ by replacing its label $(a,\nu_a-1)$ by $(a,\nu_a)$ in the same position, and let $U_{\boldsymbol\nu}^{(a)}$ be its cofactor form. The common even subspace is indexed by $\boldsymbol\nu-e_a$.
Differentiation gives both the next cofactor form and its pairing with the original one.

\begin{theorem}\label{thm:directional}
With $\Pi_a$ acting on the polynomial components,
\begin{equation}\label{eq:oddderivative}
U_{\boldsymbol\nu}^{(a)}=(\partial_{a,1}+x\Pi_a)U_{\boldsymbol\nu}.
\end{equation}
If $\tau_{\boldsymbol\nu-e_a}\tau_{\boldsymbol\nu+e_a}\ne0$, both forms are orthogonal to the common even subspace and
\begin{equation}\label{eq:directionnorm}
\omega_{\mathbf T}(U_{\boldsymbol\nu},U_{\boldsymbol\nu}^{(a)})
=\tau_{\boldsymbol\nu-e_a}\tau_{\boldsymbol\nu+e_a}.
\end{equation}
Choose $d_{\boldsymbol\nu,a}=\sqrt{\tau_{\boldsymbol\nu-e_a}\tau_{\boldsymbol\nu+e_a}}$. The component row $\boldsymbol\phi_{\boldsymbol\nu}^{[a]}= d_{\boldsymbol\nu,a}^{-1} [P_{\boldsymbol\nu,1}\ee^{\xi_1},\ldots,P_{\boldsymbol\nu,r}\ee^{\xi_r}]$ and the corresponding row $\widetilde{\boldsymbol\phi}_{\boldsymbol\nu}^{[a]}$ from $U_{\boldsymbol\nu}^{(a)}$ obey
\begin{equation}\label{eq:oddwave}
\widetilde{\boldsymbol\phi}_{\boldsymbol\nu}^{[a]}
=\partial_{a,1}\boldsymbol\phi_{\boldsymbol\nu}^{[a]}
+\frac{\partial_{a,1}d_{\boldsymbol\nu,a}}{d_{\boldsymbol\nu,a}}
\boldsymbol\phi_{\boldsymbol\nu}^{[a]}.
\end{equation}
\end{theorem}
\begin{proof}
Express $U_{\boldsymbol\nu}$ as the Pfaffian bordered by its monomial evaluations. Differentiation of a moment in component time $T_{a,1}$ increments by one each component-$a$ degree in turn. Adding $x\Pi_a U_{\boldsymbol\nu}$ supplies the same increment for the evaluation entries. All increments except that of the highest component-$a$ degree create a repeated label and vanish. The surviving term is the gapped-list Pfaffian, proving \eqref{eq:oddderivative}.

Let $A_0=I_{\boldsymbol\nu}\setminus(a,\nu_a-1)$, $u=(a,\nu_a-1)$ and $v=(a,\nu_a)$. Each cofactor form is orthogonal to $A_0$. Their leading coefficients on $u,v$ are both $\eps_a(\boldsymbol\nu)\tau_{\boldsymbol\nu-e_a}$. The complete list for $\boldsymbol\nu+e_a$ is a permutation of $(A_0,u,v)$ with sign one, since the pair passes an even number of labels. Skew elimination therefore gives pairing $\tau_{\boldsymbol\nu+e_a}/\tau_{\boldsymbol\nu-e_a}$ for the two monic corrections. Restoring their leading coefficients proves \eqref{eq:directionnorm}. Finally, differentiation of the exponential factors in $\boldsymbol\phi$ supplies $z\Pi_a$, and differentiating $d^{-1}$ gives \eqref{eq:oddwave}.
\end{proof}
For one component, \eqref{eq:oddderivative} is the scalar even--odd
relation of Adler, Horozov and van Moerbeke \cite[Lemma 3.6]{AHvM};
Li and Yu extend it to adjacent families \cite[arXiv:2008.00273v1, Proposition~3.1]{LYPSOP}. For several components it applies when a pair extends the common even space by two successive degrees in the same component. The next theorem treats flag pairs in different components.

Let $\boldsymbol\eta\in\NN^r$ have even total size, and let $a\ne b$. Put
\[
u=(a,\eta_a),\qquad v=(b,\eta_b),\qquad
s_c(\boldsymbol\eta)=(-1)^{\sum_{d>c}\eta_d},\qquad
\sigma_{a,b}=\begin{cases}1,&a<b,\\-1,&a>b.\end{cases}
\]
Both $I_{\boldsymbol\eta+e_a}$ and $I_{\boldsymbol\eta+e_b}$ are complete lists. Their cofactor forms give the two corrections of the common even space.

The two appended labels give the skew pair for the mixed-type biorthogonal reduction.

\begin{theorem}[Cross-component pair]\label{thm:crosspair}
For the cofactor convention \eqref{eq:Uodd},
\begin{equation}\label{eq:crosspair}
\omega_{\mathbf T}\big(U_{\boldsymbol\eta+e_a},U_{\boldsymbol\eta+e_b}\big)
=\sigma_{a,b}\tau_{\boldsymbol\eta}\tau_{\boldsymbol\eta+e_a+e_b}.
\end{equation}
If the two tau factors on the right are nonzero, the forms
\begin{equation}\label{eq:crossmonic}
\varphi^{[a]}=\frac{U_{\boldsymbol\eta+e_a}}{s_a(\boldsymbol\eta)\tau_{\boldsymbol\eta}},
\qquad
\varphi^{[b]}=\frac{U_{\boldsymbol\eta+e_b}}{s_b(\boldsymbol\eta)\tau_{\boldsymbol\eta}}
\end{equation}
are the monic skew corrections of $x^{\eta_a}e_a,x^{\eta_b}e_b$ against the common even space. Their pairing is
\begin{equation}\label{eq:crossh}
\mathfrak h^{[a,b]}=\sigma_{a,b}s_a(\boldsymbol\eta)s_b(\boldsymbol\eta)
\frac{\tau_{\boldsymbol\eta+e_a+e_b}}{\tau_{\boldsymbol\eta}}.
\end{equation}
If a normal flag has this even space as prefix and then adds $u,v$ in that order, these are its next two forms. Its two Baker rows are obtained from their component evaluations by multiplying component $c$ by $\ee^{\xi_c(z)}$ and both rows by $(\mathfrak h^{[a,b]})^{-1/2}$.
\end{theorem}
\begin{proof}
Both cofactor forms are orthogonal to the common space. Their designated leading coefficients are respectively $s_a(\boldsymbol\eta)\tau_{\boldsymbol\eta}$ and $s_b(\boldsymbol\eta)\tau_{\boldsymbol\eta}$: the cofactor positions give these signs since $|\boldsymbol\eta|$ is even. With $I=I_{\boldsymbol\eta}$, skew elimination on the appended list $(I,u,v)$ gives $\omega(\varphi^{[a]},\varphi^{[b]})=\frac{\Pf K_{(I,u,v)}}{\tau_{\boldsymbol\eta}}$. Moving the two appended labels to component order has sign
$\sigma_{a,b}s_a(\boldsymbol\eta)s_b(\boldsymbol\eta)$. This proves \eqref{eq:crossh}, and restoring the leading coefficients proves \eqref{eq:crosspair}. The latter is a polynomial identity in the finite Gram entries, so it extends to degenerate matrices as well. Uniqueness of the monic corrections proves the flag assertion, and \eqref{eq:Bakercomponents} gives the wave normalization.
\end{proof}

For $p=q=1$, $A=B=0$ and $\boldsymbol\eta=(n,n)$, the two required complete lists have indices $(n+1,n)$ and $(n,n+1)$. In grouped order, $\tau_{n,n}=(-1)^{n(n-1)/2}\Delta_n$, $s_L=(-1)^n$ and $s_R=1$. Equation \eqref{eq:crossh} therefore gives $\mathfrak h^{[L,R]}=\Delta_{n+1}/\Delta_n$, and \eqref{eq:crossmonic} gives $P_n,\widetilde P_n$. Both Baker rows have the Miwa representations of Theorem~\ref{thm:Miwa}.

In this reduction, $\tau_{n+2,n}=0$; for $n\ge1$, also $\tau_{n+1,n-1}=0$, since the cross-block matchings use equal numbers of left and right labels. Thus the same-component directional pairings based on $(n+1,n)$ vanish, and the cross-component pair is normal whenever $\Delta_n\Delta_{n+1}\ne0$. The cross-component construction therefore gives the mixed-type Toda wave pair.

For the evolved alternating form $\omega_{\mathbf T}$ and a polynomial form $U$, define the second-kind component
\begin{equation}\label{eq:Cauchydef}
\mathcal C_{a,\mathbf T}U(z)
\coloneq\omega_{\mathbf T}\left(\frac{e_a}{z-x},U\right)
=\sum_{j\ge0}z^{-j-1}\omega_{\mathbf T}(x^je_a,U).
\end{equation}
The equality is an identity of formal Laurent series. For an integral
realization admitting resolvent arguments, the corresponding integrals
define analytic second-kind functions on domains of locally uniform
integrable domination. For compactly supported measure kernels the
geometric expansion recovers this series outside the support radius.
For $U=(f,g)$, the mixed-type structure is
\begin{align}
\mathcal C_{L,a,\mathbf T}U(z)
&=\mathcal A_{\mathbf T}\left(\frac{e_a^L}{z-x},f\right)
+\sum_{b=1}^q\int\frac{g_b(x)}{z-x}\dd\Sigma_{a,b}(\mathbf T;x),\label{eq:mixedCleft}\\
\mathcal C_{R,b,\mathbf T}U(z)
&=-\sum_{a=1}^p\int\frac{f_a(x)}{z-x}\dd\Sigma_{a,b}(\mathbf T;x)
+\mathcal B_{\mathbf T}\left(\frac{e_b^R}{z-x},g\right).\label{eq:mixedCright}
\end{align}
These component sums retain the complete matrix measure. In the factorized case \eqref{eq:scalarweights}, they reduce to the weighted scalar Cauchy integrals involving $w_aG$ and $Fv_b$.

Positive Miwa shifts express these second-kind components by Pfaffians with one appended label.

\begin{theorem}\label{thm:Cauchy}
For odd $|\boldsymbol\nu|$ and every component $a$, including $\nu_a=0$,
\begin{equation}\label{eq:CauchyMiwa}
\mathcal C_{a,\mathbf T}U_{\boldsymbol\nu}(z)
=-\eps_a(\boldsymbol\nu)z^{-\nu_a-1}
\tau_{\boldsymbol\nu+e_a}(\mathbf T+[z^{-1}]_a).
\end{equation}
\end{theorem}
\begin{proof}
Expansion of an even Pfaffian in its last column, followed by the
definition of the cofactor form, gives $\omega_{\mathbf T}(x^je_a,U_{\boldsymbol\nu}) =-\operatorname{Pf}K_{(I_{\boldsymbol\nu},(a,j))}$. The sign is fixed by putting $x^je_a$ in the first argument of
the alternating form. For $j<\nu_a$, the appended label already
occurs in the list and the Pfaffian has a repeated row and column;
it is therefore zero. For $j\ge\nu_a$, moving the appended label
past the later components contributes
$(-1)^{\sum_{b>a}\nu_b}=\eps_a(\boldsymbol\nu)$.

A positive Miwa shift multiplies component $a$ by
$(1-x/z)^{-1}$. Its vectors are $R_j=\sum_{k\ge0}z^{-k}x^{j+k}e_a$ for $j\in\{0,\ldots,\nu_a\}$. In their coefficient matrix, simultaneously replace
$R_j$ by $R_j-z^{-1}R_{j+1}$ for
$j\in\{0,\ldots,\nu_a-1\}$, retaining the last row.
This operation is unit upper triangular and has determinant one.
Applying it to both arguments of the Gram matrix preserves its
Pfaffian. The first $\nu_a$ rows become the unshifted monomials;
only $R_{\nu_a}$ remains a series. Multilinearity in that row
and its paired column gives
$\tau_{\boldsymbol\nu+e_a}(\mathbf T+[z^{-1}]_a) =\sum_{k\ge0}z^{-k} \operatorname{Pf}K_{I_{\boldsymbol\nu} \text{ with }(a,\nu_a+k)\text{ inserted}}$.
Finally, the Cauchy expansion is the sum of the first displayed
pairings with coefficients $z^{-j-1}$. Starting at $j=\nu_a$,
putting $j=\nu_a+k$, and using the insertion sign gives
$-\eps_a(\boldsymbol\nu)z^{-\nu_a-1}$ times this shifted
Pfaffian. This is \eqref{eq:CauchyMiwa}, also when $\nu_a=0$.
\end{proof}

Write $\res_z$ for extraction of the coefficient of $z^{-1}$. This fixes the sign convention for the residue formulas. Products involving exponentials are interpreted coefficientwise in the times, so that each coefficient uses finitely many moments. Let $\mathbf T,\mathbf T'$ be independent time sets and put $\eta_a(z)=\xi_a(\mathbf T,z)-\xi_a(\mathbf T',z)$. The alternating pairing of the two cofactor forms gives the following residue identity.

\begin{proposition}[Multicomponent DKP identity in moment coordinates]\label{thm:bilinear}
For odd $|\boldsymbol\nu|$ and $|\boldsymbol\rho|$, the mixed-type skew tau functions satisfy
\begin{equation}\label{eq:bilinear}
\begin{split}
0=\sum_{a=1}^r\eps_a(\boldsymbol\nu)\eps_a(\boldsymbol\rho)\res_z\big[&
z^{\nu_a-\rho_a-2}\ee^{\eta_a(z)}
\tau_{\boldsymbol\nu-e_a}(\mathbf T-[z^{-1}]_a)
\tau_{\boldsymbol\rho+e_a}(\mathbf T'+[z^{-1}]_a)\\
&+z^{\rho_a-\nu_a-2}\ee^{-\eta_a(z)}
\tau_{\boldsymbol\rho-e_a}(\mathbf T'-[z^{-1}]_a)
\tau_{\boldsymbol\nu+e_a}(\mathbf T+[z^{-1}]_a)\big].
\end{split}
\end{equation}
A term containing a negative multi-index entry is defined as zero.
\end{proposition}
\begin{proof}
Let $D_{\mathbf T}$ multiply component $a$ by
$\mathrm e^{\xi_a(\mathbf T,x)}$. The evolved alternating form
satisfies
$\omega_{\mathbf T}(f,g)=
 \omega_0(D_{\mathbf T}f,D_{\mathbf T}g)$.
For a polynomial vector $f=\sum_a f_a e_a$, expansion of
$1/(z-x)$ gives the coefficient identity $\omega_{\mathbf T'}(f,U) =\sum_a\res_z\bigl[f_a(z)\mathcal C_{a,\mathbf T'}U(z)\bigr]$. Indeed, a monomial $z^j$ selects the coefficient
$\omega_{\mathbf T'}(x^je_a,U)$ of $z^{-j-1}$ in the Cauchy
series. Linearity proves the identity for every polynomial.
It also holds for a time-formal exponential times a polynomial:
each fixed coefficient in the times is a finite polynomial and
uses only finitely many of these pairings.

Apply this identity with
$f=D_{\mathbf T'}^{-1}D_{\mathbf T}
     U_{\boldsymbol\nu}(\mathbf T)$ and
$U=U_{\boldsymbol\rho}(\mathbf T')$.
Its component $a$ is
$P_{\boldsymbol\nu,a}(z;\mathbf T)\mathrm e^{\eta_a(z)}$.
The result is
\begin{align*}
&\omega_0(D_{\mathbf T}U_{\boldsymbol\nu}(\mathbf T),
          D_{\mathbf T'}U_{\boldsymbol\rho}(\mathbf T'))\\
&\qquad=\sum_a\res_z\bigl[
P_{\boldsymbol\nu,a}(z;\mathbf T)\mathrm e^{\eta_a(z)}
\mathcal C_{a,\mathbf T'}U_{\boldsymbol\rho}(z)\bigr].
\end{align*}
Interchanging the two forms gives the same expression with
$\boldsymbol\nu,\mathbf T$ and
$\boldsymbol\rho,\mathbf T'$ exchanged. Alternation says that
their sum is zero.

Insert the polynomial Miwa formula into the first factor of
each summand and the Cauchy Miwa formula into the last factor.
The powers of $z$ become
$z^{\nu_a-\rho_a-2}$ and $z^{\rho_a-\nu_a-2}$.
Both substitutions have the common coefficient
$-\eps_a(\boldsymbol\nu)\eps_a(\boldsymbol\rho)$.
Cancelling its common minus sign gives \eqref{eq:bilinear}.
When a component of an odd index is zero, its polynomial
component is zero; this agrees with the stated convention for
negative indices in the tau formula.
\end{proof}
Equation~\eqref{eq:bilinear} is the right-vacuum specialization of
Savchenko and Zabrodin's multicomponent Pfaff--Toda identity
\cite[arXiv version, Eqs.~(3.6) and~(3.9)]{SZPT}. In their notation take $N=r$,
$(\mathbf n,\mathbf n')=(\boldsymbol\nu,\boldsymbol\rho)$,
$(\mathbf t,\mathbf t')=(\mathbf T,\mathbf T')$ and set both barred
charges and both barred time sets to zero. Each integrand on their
right-hand side is then $z^{-2}$ times a series in $z^{-1}$, so its
residue vanishes. On the left, their sign
$\epsilon_a(\mathbf n)=(-1)^{\sum_{b>a}n_b}$ is the cofactor sign used
here. The measure $\mathrm dz/z^2$ gives the powers
$\nu_a-\rho_a-2$ and $\rho_a-\nu_a-2$. The first exponential is
$\ee^{\eta_a(z)}$ and its two time shifts are $-[z^{-1}]_a$ and
$+[z^{-1}]_a$. The second exponential and both shifts have opposite
signs. Dividing the contour integrals by $2\pi\mathrm i$ and exchanging
the order of the two scalar factors in the second product gives
\eqref{eq:bilinear} term by term.

In the matrix notation of their DKP paper \cite[arXiv version, Eqs.~(2.7)--(2.9)]{SZDKP},
the same terms have
$\boldsymbol\nu=2\mathbf m+e_\alpha$ and
$\boldsymbol\rho=2\mathbf m'-e_\beta$ on those charge sectors, with
$\tau_{\alpha\beta}(\mathbf m,\mathbf t)
=\tau_{2\mathbf m+e_\alpha-e_\beta}(\mathbf t)$ for the polynomial
state. The Pfaff--Toda comparison above covers all odd total charges
in the nonnegative polynomial sector. Its mixed-type moment data
satisfy the additional multiplication identity \eqref{eq:mixedconstraint}.

Polynomial multipliers give the Darboux transformations of these
moment data; Li and Yu \cite{LYPSOP} treat the one-module skew
Christoffel setting. Let $\mathcal R$ be a time-independent, row-finite operator on labelled monomials, preserving the two modules. Its action is defined by replacing the bare basis $\chi$ by $\mathcal R\chi$. Assume the products below are well-defined; finite degree shifts along a regular step-line flag are sufficient. Set
\begin{equation}\label{eq:Rcongruence}
\widehat\Omega\coloneq\mathcal R\Omega\mathcal R^{\trans},\qquad
\mathcal R=\diag(\mathcal R_L,\mathcal R_R).
\end{equation}
Thus all three moment blocks transform: $\widehat A=\mathcal R_LA\mathcal R_L^{\trans}$, $\widehat M=\mathcal R_LM\mathcal R_R^{\trans}$ and $\widehat B=\mathcal R_RB\mathcal R_R^{\trans}$. 
A transformation compatible with multiplication and the component labels transports the factorization and the wave equations.

\begin{proposition}[Mixed-type Darboux transformation]\label{thm:PBFdarboux}
If $[\mathcal R,X]=0$, transformation \eqref{eq:Rcongruence} preserves the cross-block Hankel relation. Suppose also $[\mathcal R,\Pi_a]=0$ for every component, and both moment systems admit the normalized factorizations of Section~\ref{subsec:flows}. Define $\mathscr D\coloneq\widehat{\mathcal Q}\mathcal R\mathcal Q^{-1}$. Then the transformed system has the same component moment flows and
\begin{align}
\mathscr D\mathbb J\mathscr D^{\trans}&=\mathbb J,
&
\widehat{\mathscr L}\mathscr D&=\mathscr D\mathscr L,
&
\widehat{\mathscr C}_a\mathscr D&=\mathscr D\mathscr C_a,
\label{eq:Darbouxintertwine}\\
\partial_{a,k}\mathscr D
&=\widehat{\mathscr B}_{a,k}\mathscr D
-\mathscr D\mathscr B_{a,k}.
\label{eq:Darbouxtime}
\end{align}
If $\mathcal R\chi(z)=\chi(z)\rho(z)$ with diagonal polynomial $\rho(z)$, the Baker matrices satisfy
\begin{equation}\label{eq:Darbouxwave}
\mathscr D\Psi(z)=\widehat\Psi(z)\rho(z).
\end{equation}
\end{proposition}
\begin{proof}
Commutation with multiplication gives $X_L\widehat M-\widehat M X_R^{\trans} =\mathcal R_L(X_LM-MX_R^{\trans})\mathcal R_R^{\trans}=0$. Commutation with every $\Pi_aX^k$ implies that \eqref{eq:Rcongruence} intertwines the component moment equations. Substitution of
$\Omega=\mathcal Q^{-1}\mathbb J\mathcal Q^{-\trans}$
and its hatted counterpart proves the congruence identity in \eqref{eq:Darbouxintertwine}. Commutation with $X,\Pi_a$ proves the two intertwining identities. It also yields
$\widehat Y_{a,k}\mathscr D=\mathscr D Y_{a,k}$.
Using the Sato equations,
$\partial_{a,k}\mathscr D =-\pi_{\mathfrak k}(\widehat Y_{a,k})\mathscr D +\mathscr D\pi_{\mathfrak k}(Y_{a,k}) =\widehat{\mathscr B}_{a,k}\mathscr D-\mathscr D\mathscr B_{a,k}$.
Finally, multiply $\mathcal R\chi=\chi\rho$ by $\widehat{\mathcal Q}$ and by the diagonal bare exponential in \eqref{eq:Baker}. Since that exponential commutes with $\rho$, equation \eqref{eq:Darbouxwave} follows.
\end{proof}

When $\mathcal R$ and $\mathscr D$ have two-sided inverses in the chosen completion, \eqref{eq:Darbouxintertwine} is a symplectic Darboux conjugacy on the common normality domain.

For componentwise polynomial multipliers $\rho_a(x)$, the mixed-type spectral measure changes by $\dd\widehat\Sigma_{a,b}(x) =\rho_{L,a}(x)\rho_{R,b}(x)\dd\Sigma_{a,b}(x)$. The internal alternating forms are pulled back by the same multipliers in both arguments. Thus $\mathcal B=0$ remains invariant. A single multiplier $x-c$ in component $a$ has an exact tau representation, for $c\ne0$:
\begin{equation}\label{eq:Christoffeltau}
\widehat\tau_{\boldsymbol\nu}(\mathbf T)
=(-c)^{\nu_a}\tau_{\boldsymbol\nu}(\mathbf T-[c^{-1}]_a).
\end{equation}
Indeed, a negative Miwa shift multiplies that component by $1-x/c$, and factoring $-c$ from each of its $\nu_a$ basis vectors gives the stated Pfaffian scaling. Here $|\boldsymbol\nu|$ is even, and $\tau_{\boldsymbol\nu}$ uses the complete grouped list of Section~\ref{subsec:waves}. Equation \eqref{eq:Christoffeltau} is polynomial in $c$, so its value at $c=0$ is determined by continuation. Its nonvanishing is the precise local normality test for this transformation.

In the scalar mixed-type case $C(f,g)=\int fg\dd\mu$ with an infinite-support positive measure on a compact real interval, take $\mathcal B=0$ and $c$ strictly below the interval. Multiplication of either component by $x-c$ preserves all balanced normality: the transformed mixed-type Hankel matrix is the Gram matrix of monomials for the positive measure $(x-c)\dd\mu$. Its quadratic form is strictly positive for every nonzero polynomial, proving all leading determinants positive. Hence Proposition~\ref{thm:PBFdarboux} acts on the full balanced flag in this case, for every initial $\mathcal A$. For a general rectangular matrix measure, the corresponding normality condition is the nonvanishing of the transformed mixed-type determinants.

The finite-rank generators transform by the same pullback:
\begin{equation}\label{eq:rankdarboux}
\mathcal D_{\mathcal R}=\mathcal R\mathcal D\mathcal R^{\trans},
\qquad \widehat U=\mathcal R U,\qquad \widehat V=\mathscr D V.
\end{equation}
The first identity follows from $[\mathcal R,X]=0$; substituting
$\mathcal D=UGU^{\trans}$ and the definition of $\mathscr D$ gives
the other two. The rank is at most $r_0$, with equality when
$\mathcal R$ is injective on the columns of $U$.
For every scalar $\sigma$, cancellation of the two terms $\sigma\Omega$ gives
$(X+\sigma I)\Omega-\Omega(X+\sigma I)^{\trans}=\mathcal D$.
Thus the shift used in a positive bidiagonal factorization preserves
the multiplication difference and its Christoffel--Darboux rank bound.

\subsection{Recurrence evolution and opposite times}\label{sec:banded}\label{subsec:charged}\label{subsec:opposite}
The triangular realization \eqref{eq:shearrec} evolves with the
prescribed mixed-type recurrence. The following equations hold in finite
dimension and for well-defined semi-infinite products, formally in the
times or on an analytic existence and normality domain. Grouped matrices
act on the direct sum of the two sequence spaces; the Pfaff projection
\eqref{eq:projection} is computed in interlaced pair order.
With the triangular-part notation of Section~\ref{sec:PBF}, put
$\mathscr S_+(Z)\coloneq Z_++Z_+^{\trans}+Z_0$ and
$\partial_k\coloneq\sum_a\partial_{a,k}$. The recurrence follows Toda
evolution and determines the linear equation for the skew field.

\begin{theorem}[Toda evolution with a triangular skew field]\label{thm:shearflows}
The family \eqref{eq:shearrec}, with $\Gamma$ strictly lower triangular, is preserved by the collective Pfaff flows. On a normalized mixed-type moment realization, its induced equations are
\begin{align}
\partial_kT&=[B_k,T],&
V_k&=T^k,& B_k&=(V_k)_+-(V_k)_-,\label{eq:shearToda}\\
\partial_k\Gamma&=B_k\Gamma+\Gamma B_k^{\trans}+C_k,&
Z_k&=\Gamma V_k^{\trans}-V_k\Gamma,&
C_k&=\mathscr S_+(Z_k).\label{eq:Gammaflow}
\end{align}
These equations conserve the strict lower triangularity of $\Gamma$ and both bandwidth bounds of $T$. The equation for $\Gamma$ is linear once $T$ is specified. The bandwidth of $\Gamma$ can grow along these flows, as the finite-dimensional example below shows.
\end{theorem}
\begin{proof}
The moment flow preserves $\mathcal B=0$ and the mixed-type Hankel relation. Proposition~\ref{prop:reductions}, in the paired normalization \eqref{eq:bandedbio}, therefore retains the triangular form of the skew basis, with a uniquely determined strictly lower triangular $\Gamma$. Powers and the interlaced Pfaff projection are
\begin{equation}\label{eq:shearprojection}
\mathcal T^k=
\begin{bmatrix}V_k&Z_k\\0&V_k^{\trans}\end{bmatrix},
\qquad
\pi_{\mathfrak{sp}}(\mathcal T^k)=
\begin{bmatrix}B_k&C_k\\0&-B_k^{\trans}\end{bmatrix}.
\end{equation}
For example, an upper pair block $[\,a\ \ b;\ 0\ \ d\,]$ contributes the lower block $[\,-d\ \ b;\ 0\ \ -a\,]$ under \eqref{eq:projection}; its diagonal block has only its upper-right entry after subtracting half its trace. This proves the projection formula.

The diagonal blocks of the Lax equation give \eqref{eq:shearToda}. To recover the equation of the actual skew basis, write its normalized dressing as $F_\Gamma\mathcal Q_0$, where $\mathcal Q_0$ is the block-diagonal normalized mixed-type dressing. Its collective wave connection is $\diag(B_k,-B_k^{\trans})$. The connection after this change of basis is
\[
(\partial_kF_\Gamma)F_\Gamma^{-1}
+F_\Gamma\begin{bmatrix}B_k&0\\0&-B_k^{\trans}\end{bmatrix}F_\Gamma^{-1}.
\]
Equating the upper-right block with $C_k$ proves \eqref{eq:Gammaflow}. This derivation fixes the evolution even if the Sylvester map
$\Gamma\mapsto\Gamma T^{\trans}-T\Gamma$ has a kernel. The commuting time evolutions are inherited from the normalized moment factorization.

For $i\le j$, strict lower triangularity implies
$(\Gamma B_k^{\trans})_{i,j}=-(\Gamma V_k^{\trans})_{i,j}$
and $(B_k\Gamma)_{i,j}=(V_k\Gamma)_{i,j}$.
Since $(C_k)_{i,j}=(Z_k)_{i,j}$ there, the right side of \eqref{eq:Gammaflow} vanishes.
Finally, $[V_k,T]=0$ gives $[B_k,T]=[2(V_k)_++(V_k)_0,T] =[-2(V_k)_--(V_k)_0,T]$. Below the lower band of $T$, every term in the products of the first triangular expression vanishes. The second expression gives the upper-band assertion in the same way.
\end{proof}

The internal form itself makes the linear transport explicit.
Writing $\mathcal A_u\coloneq\Gamma-\Gamma^{\trans}$, the symmetry of
$C_k$ gives $\partial_k\mathcal A_u=B_k\mathcal A_u+
\mathcal A_uB_k^{\trans}$. Thus, if $R(0)=I$ and
$\partial_kR=B_kR$, then
$\mathcal A_u=R\mathcal A_u(0)R^{\trans}$ and
$\Gamma=(R\mathcal A_u(0)R^{\trans})_-$.
The recurrence $T$ determines this linear evolution through $B_k$.

The growth of the skew band is already visible in a finite-dimensional flow. Take four-dimensional matrices
\[
T=\begin{bmatrix}10&1&0&0\\1&10&2&0\\0&2&10&4\\0&0&4&10\end{bmatrix},
\qquad
\Gamma=\begin{bmatrix}0&0&0&0\\1&0&0&0\\0&1&0&0\\0&0&1&0\end{bmatrix}.
\]
The symmetric matrix $T$ is strictly diagonally dominant and positive definite. Its $LDL^{\trans}$ factorization has positive diagonal and positive bidiagonal parameters, so it admits a PBF. With indices starting at zero, equations \eqref{eq:shearToda}--\eqref{eq:Gammaflow} give $(\partial_1\Gamma)_{2,0}=-1$, $Z_{3,0}=0$ and $(\partial_1Z)_{3,0}=2$. The skew recurrence therefore acquires a new lower pair diagonal even though $T$ remains tridiagonal. The calculation describes the tangent vector of this eight-dimensional skew flow.

These formulas concern collective flows generated by $\mathcal T^k$. Individual component flows have the generators $\mathscr C_a\mathcal T^k$ of \eqref{eq:dressed}, with the dressed projectors as part of the component data.

The Clifford realization of multicomponent Pfaff--Toda
\cite{KacVanDeLeur,SZPT} extends these moments to two charge vectors.
The conventions below specify its Laurent Gram matrix and recover the
polynomial data with their signs.

Put $r\coloneq p+q$, write $t_{a,k}=T_{a,k}$ and introduce opposite
times $\bar t_{a,k}$. The fermions satisfy
$\{\psi_i^{(a)},\psi_j^{*(b)}\}=\delta_{a,b}\delta_{i,j}$, with all
other anticommutators zero, where $i,j\in\mathbb Z$ and
$a,b\in\{1,\ldots,r\}$. The vacuum conditions are
$\psi_j^{*(a)}|0\rangle=0$ for $j\ge0$ and
$\psi_j^{(a)}|0\rangle=0$ for $j<0$; the dual conditions are
complementary and $\langle0|0\rangle=1$. The normally ordered currents
$J_k^{(a)}\coloneq\sum_{j\in\mathbb Z}:\psi_j^{(a)}\psi_{j+k}^{*(a)}:$,
$k\ne0$, obey
$[J_k^{(a)},J_l^{(b)}]=k\delta_{a,b}\delta_{k,-l}I$,
$[J_k^{(a)},\psi_j^{(b)}]=\delta_{a,b}\psi_{j-k}^{(a)}$ and
$[J_k^{(a)},\psi_j^{*(b)}]=-\delta_{a,b}\psi_{j+k}^{*(a)}$.
Normal ordering subtracts the vacuum expectation.

For $j\in\NN$, write
$(a_{a,+,j},b_{a,+,j})=(\psi_j^{*(a)},\psi_j^{(a)})$ and
$(a_{a,-,j},b_{a,-,j})=(\psi_{-j-1}^{(a)},\psi_{-j-1}^{*(a)})$.
Thus $\{a_i,b_j\}=\delta_{i,j}$, $a_i|0\rangle=0$ and
$\langle0|b_i=0$. Assign energy $j+\tfrac12$ to $b_{a,\pm,j}$.
Each occupation space $\mathcal F_E$ is finite dimensional; use
$\widehat{\mathcal F}\coloneq\prod_{E\in\frac12\NN}\mathcal F_E$
with the product topology of the discrete energy spaces, and complete the time ring with
$\deg t_{a,k}=\deg\bar t_{a,k}=k$. Currents act by finite sums
on occupation vectors: $J_k$ lowers energy by $k$ for $k>0$,
and $J_{-k}$ raises it by $k$.
Their exponentials are continuous coefficientwise in this completion.
The central term is fixed by finite cutoffs: on modes
$\{-N,\ldots,N-1\}$, $N\ge k>0$, and with
$\mathsf n_j\coloneq\psi_j\psi_j^*$, one has
$[J_k^{[N]},J_{-k}^{[N]}]=
\sum_{j=-N}^{-N+k-1}\mathsf n_j-\sum_{j=N-k}^{N-1}\mathsf n_j$.
For sufficiently large $N$ on any fixed energy space, the two sums
contain occupied and empty vacuum modes, respectively, and give $kI$.

Order labels by component, branch $+,-$ and degree. Let
$I(\boldsymbol\lambda)$, $\boldsymbol\lambda\in\mathbb Z^r$,
select the first $|\lambda_a|$ labels of
branch $\operatorname{sgn}(\lambda_a)$ in component $a$, omitting zero
components. For $\boldsymbol\nu,\boldsymbol\kappa\in\mathbb Z^r$, set
$\langle\boldsymbol\nu|\coloneq
\langle0|\prod_{i\in I(\boldsymbol\nu)}^{\longrightarrow}a_i$ and
$|-\boldsymbol\kappa\rangle\coloneq
\prod_{j\in I(-\boldsymbol\kappa)}^{\longleftarrow}b_j|0\rangle$.
The ket reverses the entire list, as in
\cite[Eq.~(1.5)]{SZPT}, with
$(N,\mathbf n,\bar{\mathbf n})=(r,\boldsymbol\nu,\boldsymbol\kappa)$.

Extend $\Omega_0$ by zero to hole modes, obtaining $\widehat\Omega_0$,
and take $g_0\coloneq\ee^{-\frac12 b^{\trans}\widehat\Omega_0b}$,
$J_+\coloneq\sum_{a=1}^r\sum_{k\ge1}t_{a,k}J_k^{(a)}$ and
$J_-\coloneq\sum_{a=1}^r\sum_{k\ge1}\bar t_{a,k}J_{-k}^{(a)}$.
The quadratic terms raise
energy, so $g_0$ and its inverse are continuous coefficientwise.
Put $\mathcal G\coloneq\ee^{J_+}g_0\ee^{-J_-}$,
$\zeta\coloneq\langle0|\mathcal G|0\rangle$ and
$\tau^{\mathrm{PT}}_{\boldsymbol\nu,\boldsymbol\kappa}\coloneq
\langle\boldsymbol\nu|\mathcal G|-\boldsymbol\kappa\rangle$.

The generalized Wick formula \cite{BB1969,MOCS2013} uses the contractions
$\mathsf A_{i,j}\coloneq\zeta^{-1}\langle0|a_i a_j\mathcal G|0\rangle$,
$\mathsf C_{i,j}\coloneq\zeta^{-1}\langle0|a_i\mathcal G b_j|0\rangle$
and $\mathsf B_{i,j}\coloneq\zeta^{-1}\langle0|\mathcal G b_i b_j|0\rangle$.
If conjugation by $\mathcal G$ on $[a^{\trans},b^{\trans}]^{\trans}$
has blocks $\left[\begin{smallmatrix}P&Q\\R&S\end{smallmatrix}\right]$, then
$\mathsf A=P^{-1}Q$, $\mathsf C=P^{-1}$ and $\mathsf B=RP^{-1}$.
Here $P$ has constant term $I$: transformed annihilators give
$\mathsf A P^{\trans}+Q^{\trans}=0$, and the canonical relations
$PQ^{\trans}+QP^{\trans}=0$, $PS^{\trans}+QR^{\trans}=I$
give the three formulas by vacuum contraction.

Let $\mathsf K\coloneq
\left[\begin{smallmatrix}\mathsf A&\mathsf C\\-\mathsf C^{\trans}&\mathsf B\end{smallmatrix}\right]$,
with all $r$ components in each copy. In the list
$\mathcal I_{\boldsymbol\nu,\boldsymbol\kappa}$, place
$I(\boldsymbol\nu)$ in the first copy before $I(-\boldsymbol\kappa)$
in the second. Put $s\coloneq\sum_a|\kappa_a|$. For an even selected
list, Wick's formula is
\begin{equation}\label{eq:charged-tau}
 \tau^{\mathrm{PT}}_{\boldsymbol\nu,\boldsymbol\kappa}
 =(-1)^{s(s-1)/2}\zeta\,
 \operatorname{Pf}\mathsf K_{\mathcal I_{\boldsymbol\nu,\boldsymbol\kappa}}.
\end{equation}
Odd matrix elements vanish. The sign counts the $s(s-1)/2$
transpositions reversing the second list. At zero times,
$(\mathsf A,\mathsf C,\mathsf B)=(\widehat\Omega_0,I,0)$ and
$\zeta=1$; Lemma~\ref{lem:canonicalPT} identifies the polynomial
sector for both time sets.

Attach $x^je_a$ and $x^{-j-1}e_a$ to the particle and hole labels
in each copy of $\bigoplus_{a=1}^r\CC[x,x^{-1}]e_a$.
The matrix $\mathsf K$ defines their alternating form $\omega$.
For an ordered even Laurent list $S$ with $\Pf\mathsf K_S\ne0$, let $\mathbf e_S$
be its monomial column and set
$k_\rho\coloneq[\omega(e_\rho,e_i)]_{i\in S}$.
For two additional labels $\rho,\sigma$, Lemma~\ref{thm:factor}
gives the unique monic corrections
\begin{equation}\label{eq:charged-projection}
 \varphi_\rho\coloneq e_\rho-k_\rho\mathsf K_S^{-1}\mathbf e_S,
 \qquad \varphi_\sigma\coloneq e_\sigma-k_\sigma\mathsf K_S^{-1}\mathbf e_S,
\end{equation}
whose pair norm is
\begin{equation}\label{eq:charged-norm}
 \mathfrak h_S=\mathsf K_{\rho,\sigma}
 +k_\rho\mathsf K_S^{-1}k_\sigma^{\trans}
 =\frac{\operatorname{Pf}\mathsf K_{(S,\rho,\sigma)}}
 {\operatorname{Pf}\mathsf K_S}.
\end{equation}
Indeed, their equations are $k_\rho-c\mathsf K_S=0$, and the
unit triangular correction gives Gram matrix
$\diag(\mathsf K_S,\mathfrak h_SJ)$. The charge signs remain those
of \eqref{eq:charged-tau}.

For the explicit first-time calculation below, the current $J_1^{(a)}$
acts on the annihilator and creator columns by
$[J_1^{(a)},a]=u_a a$ and
$[J_1^{(a)},b]=w_a a-u_a^{\trans}b$, where
$u_a\coloneq\left[\begin{smallmatrix}-\Lambda&0\\0&\Lambda\end{smallmatrix}\right]$ in its particle and hole branches,
$w_a\coloneq e_{a,+,0}e_{a,-,0}^{\trans}-e_{a,-,0}e_{a,+,0}^{\trans}$,
and both matrices are zero on other components. These identities follow
from the current commutators above.

A mixed-type example shows how a nonzero second charge uses the same
matrix measure and internal form as the polynomial problem. Take
$p=2$, $q=1$, and on $[0,1]$ set
\begin{equation}\label{eq:chargedexampledata}
\dd\Sigma(x)=
\begin{bmatrix}1\\ \sqrt{x}\end{bmatrix}\dd x,\qquad
\mathcal A(f,g)=\frac12\int_0^1
       \bigl(F(x)G'(x)-F'(x)G(x)\bigr)\dd x,\qquad
\mathcal B=0,
\end{equation}
This example uses the opposite orientation to \eqref{eq:WronskianData}, with $F=f_1+\sqrt{x}f_2$ and $G=g_1+\sqrt{x}g_2$.
The derivatives at zero are interpreted in the integrable improper
sense. These data have moments
\begin{align*}
\mathcal A(x^ie_1^L,x^je_1^L)&=\frac{j-i}{2(i+j)}
       &&(i+j>0),\\
\mathcal A(x^ie_1^L,e_2^L)&=\frac{1-2i}{2(2i+1)},&
C(x^ie_1^L,e_1^R)&=\frac1{i+1},&
C(e_2^L,e_1^R)&=\frac23.
\end{align*}
The remaining diagonal entry with $i=j=0$ is zero.
Use the canonical initial operator and only the positive time
$t=t_{1,1}$. Choose
$\boldsymbol\nu=(0,1,1)$ and $\boldsymbol\kappa=(2,0,0)$.
The selected vectors in the first copy are $\ell=e_2^L$ and $r=e_1^R$;
the selected vectors in the second copy are
$z_0=x^{-1}e_1$ and $z_1=x^{-2}e_1$.

Define the entire functions and their pairings by
\begin{gather}
\eta_j(x,t)\coloneq\frac{(-1)^j}{j!}
                \int_0^t u^j\mathrm e^{ux}\dd u,\qquad j\in\NN,
                                                        \label{eq:etacharged}\\
c_j\coloneq\mathcal A(\eta_j e_1^L,e_2^L),\qquad
d_j\coloneq\int_0^1\eta_j(x,t)\dd x,\qquad
b\coloneq\mathcal A(\eta_0e_1^L,\eta_1e_1^L),\qquad a=\frac23.
                                                        \notag
\end{gather}
The contraction formula gives, in the order
$(\ell,r,z_0,z_1)$,
\begin{equation}\label{eq:chargedexamplegram}
\mathsf K_{\boldsymbol\nu,\boldsymbol\kappa}
=\begin{bmatrix}
0&a&c_0&c_1\\
-a&0&d_0&d_1\\
-c_0&-d_0&0&b\\
-c_1&-d_1&-b&0
\end{bmatrix}.
\end{equation}
Here $\zeta=1$. To verify the functions in this formula, let $u_1,w_1$
be the matrices for the first current displayed above and put $\mathsf R(t)\coloneq \int_0^t\mathrm e^{-u u_1^{\trans}}w_1 \mathrm e^{-u u_1}\dd u$. Its particle--hole entries in component one are $\mathsf R(t)_{(+,i),(-,j)} =\frac{(-1)^j t^{i+j+1}}{i!\,j!\,(i+j+1)}$. Summation in $i$ gives exactly $\eta_j(x,t)$.
The Bogoliubov blocks for the product of the positive current and
$g_0$ give $\mathsf C=\mathrm e^{-t u_1} (I-\widehat\Omega_0\mathsf R(t))$ and $\mathsf B=\mathsf R(t) -\mathsf R(t)\widehat\Omega_0\mathsf R(t)$. Indeed, $\widehat\Omega_0$ is supported on particle modes and
$\mathsf R(t)$ pairs particle and hole modes, so
$(\widehat\Omega_0\mathsf R(t))^2=0$.
The two labels in the first copy belong to the untimed components.
The selected entries of $\mathsf C$ are therefore $c_j,d_j$, and
the hole--hole entries of $\mathsf B$ give $b$. This proves
\eqref{eq:chargedexamplegram} from the original mixed-type moments.

Since the second list has length two, the charge reversal sign is
negative. Its tau function and the monic projected pair are
\begin{align}
\tau^{\mathrm{PT}}_{(0,1,1),(2,0,0)}
   &=c_0d_1-c_1d_0-ab,                                  \label{eq:chargedexampletau}\\*
\varphi_j&=z_j+\frac{d_j}{a}\ell-\frac{c_j}{a}r,
       \qquad j\in\{0,1\},\notag\\*
\omega(\varphi_0,\varphi_1)&=b-\frac{c_0d_1-c_1d_0}{a}
               =-\frac1a\tau^{\mathrm{PT}}_{(0,1,1),(2,0,0)}.
                                                               \notag
\end{align}
The two orthogonality equations can also be read directly from
\eqref{eq:chargedexamplegram}:
$\omega(\varphi_j,\ell)=-c_j+c_j=0$ and
$\omega(\varphi_j,r)=-d_j+d_j=0$.
Expansion of \eqref{eq:etacharged} gives $b=-\frac{t^4}{24}+\mathrm O(t^5)$, $c_0d_1-c_1d_0=-\frac{5t^4}{144}+\mathrm O(t^5)$ as $t\longrightarrow0$. Consequently $\tau^{\mathrm{PT}}_{(0,1,1),(2,0,0)} =-\frac{t^4}{144}+\mathrm O(t^5)$, $\omega(\varphi_0,\varphi_1)=\frac{t^4}{96}+\mathrm O(t^5)$ as $t\longrightarrow0$. The prefix $(\ell,r)$ has positive norm $a$, and the enlarged flag
is normal for all sufficiently small nonzero real $t$. Both the
mixed-type block and the internal Wronskian form contribute to this
charged normality.

The same functions exhibit the effect of multiplication. Integration
by parts in $u$ gives $x\eta_{j+1}(x,t) =\eta_j(x,t)+\frac{(-t)^{j+1}}{(j+1)!}\mathrm e^{tx}$. Thus the scalar moment array
$m^\eta_{i,j}\coloneq\int_0^1x^i\eta_j(x,t)\dd x$ satisfies $m^\eta_{i+1,j+1}-m^\eta_{i,j} =\frac{(-t)^{j+1}}{(j+1)!} \int_0^1x^i\mathrm e^{tx}\dd x$. Its difference factors as a column times a row and has rank at most
one. This calculation relates the Laurent labels introduced by the
charge to a finite-rank multiplication difference using the same
spectral measure.

On the polynomial module, opposite times act through $X^{\trans}$.
The degree-zero columns give the resulting finite-rank correction.
Use the component degree coordinates, with
$\mathsf E\coloneq[e_{(a,0)}]_{a\in\{1,\ldots,r\}}$ and
$D_a=E_{a,a}$ on $\CC^r$. Then $XX^{\trans}=I$,
$X^{\trans}X=I-\mathsf E\mathsf E^{\trans}$, $X\mathsf E=0$ and
$\Pi_a\mathsf E=\mathsf E D_a$; the same coordinate permutation
transfers these identities to the chosen flag.

Define the Toeplitz factors
$W_+\coloneq\ee^{\sum_{a=1}^r\sum_{k\ge1}t_{a,k}\Pi_aX^k}$ and
$V_-\coloneq\ee^{\sum_{a=1}^r\sum_{k\ge1}\bar t_{a,k}\Pi_a(X^{\trans})^k}$,
and put $\Omega_*\coloneq W_+V_-\Omega_0V_-^{\trans}W_+^{\trans}$.
Their order is determined by the canonical Clifford realization.
All products below are coefficientwise in the times, with skew
factorization on a normal flag.

\begin{lemma}[Canonical Pfaff--Toda extension]\label{lem:canonicalPT}
The matrix elements of $g_{\Omega_0}\coloneq g_0$ defined above satisfy
the multicomponent Pfaff--Toda bilinear identity. For
$\boldsymbol\nu\in\NN^r$ of even total degree and
$\boldsymbol\kappa=0$, they satisfy
$\tau^{\mathrm{PT}}_{\boldsymbol\nu,0}
=\ee^{-c(\mathbf t,\bar{\mathbf t})}\Pf[\Omega_*]_{I_{\boldsymbol\nu}}$,
where $c\coloneq\sum_{a=1}^r\sum_{k\ge1}k\,t_{a,k}\bar t_{a,k}$.
The slice $\bar{\mathbf t}=0$ gives the original moment tau functions.
\end{lemma}

\begin{proof}
For charge energies $E_{\boldsymbol\nu},E_{-\boldsymbol\kappa}$ and
time weights $u,v$, the right current coefficient has energy
$E_{-\boldsymbol\kappa}+v$, whereas the left coefficient selects
$E_{\boldsymbol\nu}+u$. Since $g_{\Omega_0}$ only raises energy,
the matrix coefficient is zero if
$E_{\boldsymbol\nu}+u<E_{-\boldsymbol\kappa}+v$; otherwise it uses
only the finite energy spaces up to $E_{\boldsymbol\nu}+u$ and
finitely many entries of $\Omega_0$. The even Clifford bilinear
identity therefore applies coefficientwise and, between charged
vacua, gives the hierarchy in \cite[Section~3]{SZPT}.
Its specialization to the prescribed moments follows directly.

The component commutators give
$[J_+(\mathbf t),J_-(\bar{\mathbf t})]=cI$.
Since this commutator is scalar, the exponential interchange formula
yields $\mathrm e^{J_+}g_{\Omega_0}\mathrm e^{-J_-} =\mathrm e^{-c}\mathrm e^{-J_-}\mathrm e^{J_+} \bigl(\mathrm e^{J_-}g_{\Omega_0}\mathrm e^{-J_-}\bigr)$. In component $a$, conjugation by $\mathrm e^{J_-}$ sends a
nonnegative mode $\psi_j^{(a)}$ to a linear combination of
$\psi_{j+h}^{(a)}$, $h\ge0$. Its coefficient matrix on the quadratic
form is the lower Toeplitz matrix $V_-$. Thus the quadratic
coefficient matrix becomes $V_-\Omega_0V_-^{\trans}$.
Conjugation by $\mathrm e^{J_+}$ next replaces it, on the nonnegative
modes, by
$W_+V_-\Omega_0V_-^{\trans}W_+^{\trans}$.
The remaining unstarred modes have negative indices. They annihilate
$|0\rangle$ and anticommute with every other unstarred mode, so every
term containing one of them vanishes upon application to the vacuum.

The charge bra is a current vacuum:
$\langle\boldsymbol\nu|J_{-k}^{(a)}=0$ for $k\ge1$.
This follows because $J_{-k}^{(a)}$ attempts to move an occupied mode
to another occupied position in that component of the filled charge
state. Consequently
$\langle\boldsymbol\nu|\mathrm e^{-J_-}
=\langle\boldsymbol\nu|$.
The desired matrix element is therefore $\mathrm e^{-c}$ times the
coefficient of the selected creation modes in the quadratic
exponential with matrix $\Omega_*$. Expanding that exponential pairs
the labels of $I_{\boldsymbol\nu}$ in all possible ways. The signed
sum is $\operatorname{Pf}[\Omega_*]_{I_{\boldsymbol\nu}}$.
For two selected labels, the minus sign in the exponential is
cancelled by
$\langle0|a_i a_j b_i b_j|0\rangle=-1$; the Pfaffian expansion
fixes the same convention for every even list.

For the empty list only the constant term survives, so
$\zeta=\mathrm e^{-c}$. At $\bar{\mathbf t}=0$, $V_-=I$ and
$c=0$, giving exactly the original positive-time mixed-type moments.
\end{proof}

Normalize $\Omega_*$ by
$\mathcal Q\Omega_*\mathcal Q^{\trans}=\mathbb J$ using the same
skew factorization and Lie algebra splitting as in the polynomial
construction. Set $\mathscr L\coloneq\mathcal QX\mathcal Q^{-1}$,
$\overline{\mathscr L}\coloneq\mathcal QW_+X^{\trans}W_+^{-1}\mathcal Q^{-1}$
and $\mathscr C_a\coloneq\mathcal Q\Pi_a\mathcal Q^{-1}$.
The endpoint matrices are $F\coloneq\mathcal Q\mathsf E$,
$G\coloneq\mathsf E^{\trans}W_+^{-1}\mathcal Q^{-1}$ and
$U\coloneq\mathcal QW_+XV_-\mathsf E$.

Thus $F$ and $U$ have $r$ columns and $G$ has $r$ rows. Define $Y^+_{a,k}\coloneq \mathscr C_a\mathscr L^k$, $Y^-_{a,k}\coloneq \mathscr C_a\overline{\mathscr L}^k$ and $\mathscr B^{\pm}_{a,k}\coloneq\pi_{\mathfrak{sp}}(Y^{\pm}_{a,k})$. Write $\partial_{a,k}\coloneq\partial/\partial t_{a,k}$ and
$\bar\partial_{a,k}\coloneq\partial/\partial\bar t_{a,k}$.

The endpoint identities for $X$ express both the source terms and
their algebraic constraints using these variables.

\begin{proposition}[Multiplication and the endpoint columns]\label{prop:oppositeflows}
The operators and boundary matrices satisfy
\begin{gather*}
 \mathscr L\overline{\mathscr L}=I,\qquad \overline{\mathscr L}\mathscr L=I-FG,\qquad GF=I_r,
 \qquad \mathscr L F=0,\qquad G\overline{\mathscr L}=0,\\
 \mathscr C_aF=FD_a,\qquad G\mathscr C_a=D_aG,\qquad \mathscr C_aU=UD_a,
 \qquad GU=\operatorname{diag}(\bar t_{1,1},\ldots,\bar t_{r,1}).
\end{gather*}
Their positive-time equations are
\begin{align*}
 \partial_{a,k}\mathscr L&=[\mathscr B^+_{a,k},\mathscr L],&
 \partial_{a,k}\overline{\mathscr L}&=[\mathscr B^+_{a,k},\overline{\mathscr L}],&
 \partial_{a,k}\mathscr C_b&=[\mathscr B^+_{a,k},\mathscr C_b],\\
 \partial_{a,k}U&=\mathscr B^+_{a,k}U,&
 \partial_{a,k}F&=\mathscr B^+_{a,k}F,&
 \partial_{a,k}G&=-G\mathscr B^+_{a,k}.
\end{align*}
Their opposite-time equations are
\begin{align*}
 \bar\partial_{a,k}\mathscr L
   &=[\mathscr B^-_{a,k},\mathscr L]+\overline{\mathscr L}^{k-1}FD_aG,\\
 \bar\partial_{a,k}\overline{\mathscr L}&=[\mathscr B^-_{a,k},\overline{\mathscr L}],\qquad
 \bar\partial_{a,k}\mathscr C_b=[\mathscr B^-_{a,k},\mathscr C_b],\\
 \bar\partial_{a,k}U&=\mathscr B^-_{a,k}U+\overline{\mathscr L}^{k-1}FD_a,\\
 \bar\partial_{a,k}F&=\mathscr B^-_{a,k}F-\overline{\mathscr L}^kFD_a,\qquad
 \bar\partial_{a,k}G=-G\mathscr B^-_{a,k}.
\end{align*}
All time connections have zero curvature. Each source in the evolution
of $\mathscr L$ has rank at most one. At $\bar{\mathbf t}=0$, $U=0$.
\end{proposition}

\begin{proof}
Put $\mathcal Y\coloneq W_+X^{\trans}W_+^{-1}$. Differentiation of the two
Toeplitz factors gives $\partial_{a,k}\Omega_*=\Pi_aX^k\Omega_*+ \Omega_*(\Pi_aX^k)^{\trans}$ and $\bar\partial_{a,k}\Omega_*=\Pi_a\mathcal Y^k\Omega_*+ \Omega_*(\Pi_a\mathcal Y^k)^{\trans}$. The factorization equation~\eqref{eq:Sato} therefore yields $(\partial_{a,k}\mathcal Q)\mathcal Q^{-1} =\mathscr B^+_{a,k}-Y^+_{a,k}$ and $(\bar\partial_{a,k}\mathcal Q)\mathcal Q^{-1} =\mathscr B^-_{a,k}-Y^-_{a,k}$. These equations will be used separately for the operators and the
degree-zero columns.

The identities $W_+\mathsf E=\mathsf E$ and
$\mathsf E^{\trans}V_-^{-1}=\mathsf E^{\trans}$ follow because the
positive powers of $X$ kill $\mathsf E$, and the positive powers of
$X^{\trans}$ have zero degree-zero row. Since $W_+$ commutes with $X$, $X\mathcal Y=I$ and $\mathcal YX=I-\mathsf E\mathsf E^{\trans}W_+^{-1}$. Conjugating proves
$\mathscr L\overline{\mathscr L}=I$ and
$\overline{\mathscr L}\mathscr L=I-FG$.
The definitions also give
$GF=I_r$, $\mathscr L F=0$ and $G\overline{\mathscr L}=0$.
Component projectors commute with $W_+$ and $V_-$ and satisfy
$\Pi_a\mathsf E=\mathsf E D_a$; this proves the three component
relations. Finally,
$GU=\mathsf E^{\trans}XV_-\mathsf E$ is the degree-one coefficient
of each component of $V_-$, namely $\bar t_{a,1}$.

For a positive time, $\partial_{a,k}\mathcal Y=[\Pi_aX^k,\mathcal Y]$.
The derivative of its dressed matrix is consequently
$\partial_{a,k}\overline{\mathscr L} =[\mathscr B^+_{a,k}-Y^+_{a,k},\overline{\mathscr L}] +[Y^+_{a,k},\overline{\mathscr L}] =[\mathscr B^+_{a,k},\overline{\mathscr L}]$.
The bare $X$ and $\Pi_b$ are constant and commute with $\Pi_aX^k$,
so the equations for $\mathscr L$ and $\mathscr C_b$ follow in
the same differentiation. For an opposite time, $\mathcal Y$ is constant.
The matrices $Y^-_{a,k}=\mathscr C_a\overline{\mathscr L}^{\,k}$
commute with $\overline{\mathscr L}$ and every $\mathscr C_b$,
which proves their homogeneous equations.

The equation for $\mathscr L$ contains the commutator of the two
shifts. The identities already proved imply
$[\mathscr L,\overline{\mathscr L}^{\,k}] =\sum_{j=0}^{k-1}\overline{\mathscr L}^{\,j} FG\overline{\mathscr L}^{\,k-1-j} =\overline{\mathscr L}^{\,k-1}FG$.
Only the last summand survives, since $G\overline{\mathscr L}=0$.
It follows that $\bar\partial_{a,k}\mathscr L =[\mathscr B^-_{a,k},\mathscr L] +\overline{\mathscr L}^{\,k-1}FD_aG$. The fixed matrix $D_a$ has rank one, proving the source rank bound.

For $F=\mathcal Q\mathsf E$, the factorization equations give
$\partial F=(\mathscr B^+-Y^+)F$ and
$\bar\partial F=(\mathscr B^--Y^-)F$.
The relation $\mathscr L^kF=0$ gives the positive equation, while
$Y^-_{a,k}F=\overline{\mathscr L}^{\,k}FD_a$ gives the opposite
one. Differentiating $G$ includes the derivative of $W_+^{-1}$ for
positive times; it cancels the term $GY^+$. For opposite times
$GY^-=0$. Both calculations give the stated equations for $G$.

It remains to differentiate $U$. In positive times the derivative
of $W_+$ contributes $Y^+U$ and cancels the term $-Y^+U$ from
$\partial\mathcal Q$, leaving $\partial U=\mathscr B^+U$.
For an opposite time, use
$X(X^{\trans})^k=(X^{\trans})^{k-1}$ and $\mathcal QW_+V_-\mathsf E=F+\overline{\mathscr L}U$. The latter identity is obtained by inserting
$X^{\trans}X=I-\mathsf E\mathsf E^{\trans}$ in
$\overline{\mathscr L}U$ and using
$\mathsf E^{\trans}V_-\mathsf E=I_r$.
Thus
\begin{align*}
\bar\partial_{a,k}U
&=(\mathscr B^-_{a,k}-Y^-_{a,k})U
  +\overline{\mathscr L}^{\,k-1}
       (F+\overline{\mathscr L}U)D_a\\
&=\mathscr B^-_{a,k}U
  +\overline{\mathscr L}^{\,k-1}FD_a,
\end{align*}
where $\mathscr C_aU=UD_a$ cancels the two remaining terms.
At zero opposite times, $V_-=I$ and $X\mathsf E=0$, hence $U=0$.

Finally let $\Phi\coloneq\mathcal QW_+V_-$. The two differentiated
factorizations give
$\partial_{a,k}\Phi=\mathscr B^+_{a,k}\Phi$ and
$\bar\partial_{a,k}\Phi=\mathscr B^-_{a,k}\Phi$.
Commuting any two independent derivatives and multiplying by
$\Phi^{-1}$ proves all zero-curvature identities. In particular, $\partial_{a,k}\mathscr B^-_{b,l} -\bar\partial_{b,l}\mathscr B^+_{a,k} -[\mathscr B^+_{a,k},\mathscr B^-_{b,l}]=0$. Every derivative in the proposition is now expressed through the
listed matrices and the fixed Pfaff splitting.
\end{proof}

The same boundary columns also identify the transported multiplication
operator. This restores a homogeneous mixed-type constraint throughout the
two-time evolution, while the original multiplication operator retains
the explicitly generated cross difference.

\begin{corollary}[Boundary correction and rank of the mixed-type multiplication difference]\label{cor:oppositeconstraint}
Define $\Phi\coloneq\mathcal QW_+V_-$ and $\widehat{\mathscr L}\coloneq \mathscr L-UG$. Then $\widehat{\mathscr L}=\Phi X\Phi^{-1}$, $\partial_{a,k}\widehat{\mathscr L}=[\mathscr B^+_{a,k},\widehat{\mathscr L}]$ and $\bar\partial_{a,k}\widehat{\mathscr L}=[\mathscr B^-_{a,k},\widehat{\mathscr L}]$. Let $\mathscr C_L\coloneq\sum_{a=1}^{p}\mathscr C_a$ and $\mathscr C_R\coloneq I-\mathscr C_L$.
If the initial mixed-type block satisfies $X_LM_0=M_0X_R^{\trans}$, then $\mathscr C_L(\widehat{\mathscr L}\mathbb J-\mathbb J\widehat{\mathscr L}^{\trans}) \mathscr C_R^{\trans}=0$ for both sets of continuous times. Equivalently,
\begin{align*}
 \mathscr C_L(\mathscr L\mathbb J-\mathbb J\mathscr L^{\trans})\mathscr C_R^{\trans}
 &=\mathscr C_L\bigl(UG\mathbb J-\mathbb JG^{\trans}U^{\trans}\bigr)
      \mathscr C_R^{\trans},\\
 \operatorname{rank}\!\left[
 \mathscr C_L(\mathscr L\mathbb J-\mathbb J\mathscr L^{\trans})\mathscr C_R^{\trans}\right]
 &\le p+q.
\end{align*}
\end{corollary}

\begin{proof}
For one component, write the lower Toeplitz matrix as
$[V_a]_{i,j}=\vartheta_{i-j}$, with $\vartheta_0=1$ and $\vartheta_n=0$ for $n<0$.
At columns $j\ge1$, the entries of $\Lambda V_a$ and $V_a\Lambda$
are both $\vartheta_{i+1-j}$. At column zero their difference is $\vartheta_{i+1}$.
Consequently $[\Lambda,V_a]=[\vartheta_{i+1}]_{i\in\NN}e_0^{\trans}$ and $[X,V_-]=XV_-\mathsf E\mathsf E^{\trans}$. Solving the second identity for $V_-XV_-^{-1}$ and using
$\mathsf E^{\trans}V_-^{-1}=\mathsf E^{\trans}$ gives $V_-XV_-^{-1}=X-XV_-\mathsf E\mathsf E^{\trans}$. Conjugation by $\mathcal QW_+$ proves
$\Phi X\Phi^{-1}=\mathscr L-UG$.
The equations for $\Phi$ then give both homogeneous Lax equations
by differentiating this conjugation.

The same $\Phi$ satisfies
$\mathbb J=\Phi\Omega_0\Phi^{\trans}$ and
$\mathscr C_a=\Phi\Pi_a\Phi^{-1}$, since the Toeplitz factors
commute with the component projectors. Therefore
\begin{align*}
&\mathscr C_L
  (\widehat{\mathscr L}\mathbb J
       -\mathbb J\widehat{\mathscr L}^{\trans})
       \mathscr C_R^{\trans}\\
&\hspace{1cm}
=\Phi\Pi_L(X\Omega_0-\Omega_0X^{\trans})
       \Pi_R^{\trans}\Phi^{\trans}=0.
\end{align*}
The last equality is exactly the initial mixed-type Hankel relation.
Substituting $\widehat{\mathscr L}=\mathscr L-UG$ gives the displayed
cross difference for $\mathscr L$.

To obtain its rank bound, put
$D_L\coloneq\sum_{a=1}^pD_a$ and $D_R\coloneq I_r-D_L$.
The component equations give
$\mathscr C_LU=UD_L$ and $\mathscr C_RU=UD_R$.
The first term of the cross difference consequently has rank at most
$p$, and the second has rank at most $q$. Their sum has rank at most
$p+q$, as asserted.
\end{proof}

At $\mathbf t=0$, the rows of $V_-$ selected by
$I_{\boldsymbol\nu}$ involve only that list, and its restriction
is unit lower triangular. Hence
$\tau^{\mathrm{PT}}_{\boldsymbol\nu,0}(0,\bar{\mathbf t})
=\Pf[\Omega_0]_{I_{\boldsymbol\nu}}$:
every initially normal index remains normal on this slice.
Initial nonzero Pfaffians are units in the formal two-time expansion;
for convergent deformations, each finite normal flag persists locally.
The positive initial data constructed above therefore supply regular
polynomial sectors of this extension.

The endpoint columns thus describe the canonical multicomponent
Pfaff--Toda hierarchy through the prescribed mixed-type moments:
$\mathscr L$ has explicit finite-rank opposite-time sources, while
$\widehat{\mathscr L}$ evolves homogeneously and retains the mixed-type
constraint. The component currents select the commuting hierarchy of
\cite{SZPT}; the matrix dressing of \cite{CD} also includes
noncommuting matrix directions.

\section{Conclusions}

The normality results have three complementary scopes. A fixed sign
form gives normality for every admissible component multi-index in
the explicit Jacobi family, with independent left and right
component counts. For real or complex matrix measures
with zero left polynomial
radical, a one-parameter family of integral forms gives simultaneous
normality exactly at admissible pairs of full cross column rank, outside a countable
exceptional set. On compact supports the kernel is rational and uses
all columns of the measure. The Bessel contour application has a density
of generic rank $\min\{p,q\}$; rational reconstruction proves the rank
condition for near-diagonal left and arbitrary right multi-indices.
Applied to the spectral data of \cite{BFM}, the weighted construction
supplies integral forms with explicit strict Pfaffian bounds, monotone
finite-section approximations and tail estimates along fixed step-lines.
The spectral Favard theorem of BFM also gives the triangular skew
realization with arbitrary finite bands, including the truncation-dependent
shifts of the unbounded theorem. For the shifted Cauchy form, the first
nonzero asymptotic coefficient gives simultaneous generic normality
exactly at admissible multi-index pairs of full cross column rank,
under absolute moment assumptions on nonnegative supports. For Jacobi
data throughout the positive region of the prescribed cyclic chain,
strict total positivity of the moment matrix supplies this rank for
every admissible pair. The form can use all right components. Its Sylvester relation yields a finite-band
operator with opposite spectral signs and recovers its bounded
triangular coupling for a fixed recurrence. Residual reduction
links these results to the alternating form on the kernel of the cross
pairing.

The scalar Wronskian class yields positive two-species laws and their
Pfaffian correlations. Its residual Pfaffian recovers the Gaussian
normalization of \cite{Forrester1995,KNPP}, and its position law belongs to the known
Bose--Fermi Calogero state of \cite{PiguetWangGruber}.
The integrable deformations realize multicomponent Pfaff--Toda on the
mixed-type data. Collective flows transport the triangular skew field
linearly over a Toda recurrence with both bandwidths preserved;
opposite times give the explicit multiplication boundary correction.

Further questions concern conditions ensuring full cross column rank
for arbitrary component multi-indices, explicit parameter values giving
simultaneous normality at all such pairs, and normality in charged
Laurent spaces. The Cauchy construction also leads
to inverse spectral questions for unbounded operators with specified
domains, analytic two-time evolutions and Riemann--Hilbert formulations.

\paragraph{Supplementary material.}
S1 contains the atomic sign-form and bilinear residue checks. S2 gives
the factorial kernel identities, signed-resolvent example and quadratic
Toda reduction \cite{AvM,KP}. The accompanying programs reproduce the
spectral and matrix-ensemble calculations, including the $2\times3$
realization, finite sections, all-multi-index sign normality, exceptional
spectral weights, geometric rescaling, the full-rank density and
Gaussian Calogero normalization. The programs also verify the
Cauchy Sylvester relations, the even and bordered odd spectral formulas,
the all-component extension and the finite bands of the operator with
opposite spectral signs. The checks for this revision include the Jacobi
weight identities, off-step-line sign Pfaffians, selected Jacobi moment
minors and Bessel reconstruction ranks.
All analytical proofs of the main results are included in the article.

\section*{Funding}
The author was supported by the research project PID2024-155133NB-I00,
\emph{Ortogonalidad, aproximación e integrabilidad: aplicaciones en procesos estocásticos clásicos y cuánticos}.

\paragraph{Competing interests.}
The author declares no competing interests.

\paragraph{Data and code availability.}
The verification programs and generated tables are supplied with the
article as supplementary material. The accompanying instructions specify
the exact and numerical checks and their dependencies.

\paragraph{Declaration of AI use.}
ChatGPT and Codex (OpenAI) assisted with mathematics, writing, computation, notation and references. Claude (Anthropic) provided independent audits and suggested revisions.

\end{document}